%% file: main.tex
\documentclass[final]{amsart}
\usepackage[utf8]{inputenc}

\usepackage{amsmath,amsthm,amssymb}
\usepackage{mathtools}
\usepackage{url,enumerate,epsfig,color,graphicx,epstopdf,mathrsfs}
\usepackage{hyperref}
\usepackage{enumitem}
\usepackage{subcaption}
\usepackage{orcidlink}
\usepackage{ifdraft}

\usepackage[backend=biber, style=alphabetic, isbn=false, url=false, sorting=nyt, giveninits=true, maxbibnames=99]{biblatex}
\renewbibmacro{in:}{}
\AtEveryBibitem{\clearlist{language}}

\usepackage[a4paper, top=3cm, bottom=3cm, left=3cm, right=3cm]{geometry}
\usepackage[colorinlistoftodos,textsize=tiny,loadshadowlibrary,shadow]{todonotes}
\usepackage{import}

\usepackage{array}
\usepackage{tikz-cd}

\newtheorem{theorem}[equation]{Theorem}
\newtheorem{proposition}[equation]{Proposition}
\newtheorem{lemma}[equation]{Lemma}

\newtheorem{corollary}[equation]{Corollary}

\theoremstyle{definition}
\newtheorem{definition}[equation]{Definition}
\newtheorem{example}[equation]{Example}

\theoremstyle{remark}

\newtheorem{remark}[equation]{Remark}

\makeatletter
\DeclareFontEncoding{LS1}{}{}
\DeclareFontSubstitution{LS1}{stix}{m}{n}
\DeclareMathAlphabet{\mathscr}{LS1}{stixscr}{m}{n}
\makeatother

\numberwithin{equation}{subsection}

\newcommand{\Z}{\mathbb{Z}}

\newcommand{\Q}{\mathbb{Q}}

\newcommand{\F}{\mathbb{F}}

\newcommand{\AlgConcGp}{\mathscr{C}^{\mathrm{alg}}}

\newcommand{\ZZ}[1]{\Z/#1\Z}
\newcommand{\adic}[2]{\widehat{#1}_{#2}}
\newcommand{\ZZZ}[1]{\adic{\Z}{#1}}
\newcommand{\QQQ}[1]{\adic{\Q}{#1}}

\DeclareMathOperator{\coker}{coker}
\DeclareMathOperator{\tr}{tr}
\DeclareMathOperator{\Hom}{Hom}

\DeclareMathOperator{\End}{End}
\DeclareMathOperator{\Rad}{Rad}
\DeclareMathOperator{\id}{id}

\DeclareMathOperator{\Zparam}{\widehat{\mathcal{Z}}^{1}}
\DeclareMathOperator{\Ind}{Ind}

\newcommand{\cat}[1]{\mathfrak{#1}}
\newcommand{\ddual}[1]{{#1}^{\vee}}

\DeclareMathOperator{\Tors}{Tors}

\DeclareMathOperator{\sign}{sign}

\DeclareMathOperator{\WQ}{WQ}

\DeclareMathOperator{\WH}{WH}
\DeclareMathOperator{\hypWH}{\widehat{WH}}

\DeclareMathOperator{\Sym}{Sym}
\DeclareMathOperator{\Arf}{Arf}

\DeclareMathOperator{\GW}{GW}
\DeclareMathOperator{\Herm}{\mathfrak{H}\mathrm{erm}}
\DeclareMathOperator{\Quad}{\mathfrak{Q}\mathrm{uad}}

\DeclareMathOperator{\Hyp}{\mathbb{H}}
\DeclareMathOperator{\TTors}{\cat{T}ors}
\DeclareMathOperator{\op}{op}
\DeclareMathOperator{\Lmin}{\Lambda^{\min}}
\DeclareMathOperator{\Lmax}{\Lambda^{\max}}
\DeclareMathOperator{\Proj}{\mathscr{P}\mathrm{roj}}
\DeclareMathOperator{\LinkForm}{\ell}

\title{Rigidity of linking forms of higher branched covers}
\author[W. Politarczyk]{Wojciech Politarczyk\\ \orcidlinkc{0000-0002-4844-4327}}
\email{wpolitarczyk@mimuw.edu.pl}
\address{Institute of Mathematics, Department of Mathematics, Informatics and Mechanics, University of Warsaw, ul. Banacha 2, 02-097 Warsaw, Poland.}
\date{\today}

\begin{document}

\begin{abstract}
    We prove an algebraic rigidity theorem for equivariant linking forms on finite cyclic-group modules: on any regular module, a nonsingular equivariant linking form is unique up to equivariant isometry whenever it exists, without any coprimality assumption between the group order and the order of the module.
    We also compute the ordinary equivariant Witt groups of these modules across all blocks (and describe the hyperbolic Witt groups on regular blocks), while clarifying the behavior of singular blocks and the special role of the nonseparable \(2\)-primary singular case.
    Applying these results to cyclic branched covers of knots, we show that in odd covering degree—and in even degree when the first homology is finite—higher-cover linking forms carry no additional information beyond the underlying homological invariants and the linking form of the double branched cover; by contrast, rigidity fails for links.
    In particular, for knots with cyclic Alexander module, higher-cover linking forms contain no more obstruction information for algebraic unknotting number one than Lickorish's double-cover condition, and the associated prime-power concordance invariants have infinite-rank free direct summands in their kernels.
\end{abstract}

\maketitle

\ifoptionfinal{}{
      \tableofcontents{}

      \makeatletter
      \providecommand\@dotsep{5}
      \makeatother
      \listoftodos\relax
}

\input{./content/intro.tex}

\input{./content/hermitian-categories.tex}

\input{./content/representation-theory.tex}

\input{./content/equivariant-linking-forms.tex}

\input{./content/top-applications.tex}

\appendix
\input{./content/appendix.tex}

\printbibliography

\end{document}

%% file: content/intro.tex
\section{Introduction}

\subsection{Main results}
\label{sec:equiv-link-forms}


The linking pairing is a classical invariant of closed, oriented odd-dimensional manifolds, dating back to the work of Seifert and Threlfall~\cite{seifertTextbookTopology1980,seifertVerschlingungsinvariantenZyklischenKnotenueberlagerungen1935}.
Given a closed, connected, oriented manifold \(Y\) of dimension \(2d+1\), we set \(T_d(Y)=\Tors H_d(Y;\Z)\).
Combining Poincar\'e duality with the Bockstein homomorphism associated with the coefficient sequence \(0\to\Z\to\Q\to\Q/\Z\to0\) defines a nonsingular pairing
\[
    \ell_Y\colon T_d(Y)\times T_d(Y)\longrightarrow\Q/\Z,
\]
which is \((-1)^{d+1}\)-symmetric.
Nonsingularity means that the adjoint map \(x\mapsto \ell_Y(x,-)\) is an isomorphism from \(T_d(Y)\) to its Pontryagin dual \(\Hom_{\Z}(T_d(Y),\Q/\Z)\).

The algebraic classification of linking forms on finite abelian groups is due to Wall~\cite{wallQuadraticFormsFinite1963a} and Kawauchi--Kojima~\cite{kawauchiAlgebraicClassificationLinking1980}. In knot theory, linking forms have found widespread use in establishing lower bounds for unknotting numbers~\cite{LickorishUnknotting,stoimenowPolynomialValuesLinking2004,borodzikUnknottingNumberClassical2015}, formulating Casson--Gordon sliceness obstructions~\cite{cassonCobordismKnotTheory1978,MR520521}, and constraining group actions and periodicity~\cite{borodzikHigherOrthogonalGps,naikNewInvariantsPeriodic1997}.

Because the construction of the linking forms is natural under orientation-preserving homeomorphisms, any orientation-preserving finite-group action preserves the pairing (see Section~\ref{sec:equivariant-linking-forms-topology}).
In particular, if \(K\) is a knot and~\(\Sigma_{m}(K)\) is the \(m\)-fold cyclic branched cover of~\(K\), the linking form of~\(\Sigma_{m}(K)\) is invariant under the deck transformation.

The main question addressed in this paper is how the presence of an action of a cyclic group on the underlying finite abelian group restricts the possible isometry classes of linking forms.

To formulate the main result, let \(M\) be a finite abelian group equipped with an automorphism~\(t\) of order dividing \(m\), making \(M\) into a finite \(\Z[C_m]\)-module.
For a sign \(\epsilon\in\{1,-1\}\), an \emph{equivariant \(\epsilon\)-linking form} on \(M\) is a nonsingular biadditive pairing \(\ell\colon M\times M\to\Q/\Z\) that satisfies the \(\epsilon\)-symmetry condition \(\ell(y,x)=\epsilon\ell(x,y)\) and is preserved by \(t\), meaning that \(\ell(tx,ty)=\ell(x,y)\) for all \(x,y\in M\).
We say that~\(M\) is \emph{regular} if both~\(t-1\) and~\(t+1\) act as automorphisms of~\(M\), or equivalently, if no simple composition factor of \(M\) has \(t\) acting as \(+1\) or \(-1\).
With this definition in hand, our main algebraic result can be stated as follows.

\begin{theorem}[Rigidity of equivariant linking forms]
    \label{thm:intro-regular-rigidity}
    Fix \(\epsilon=\pm1\). A regular finite \(\Z[C_m]\)-module admits an equivariant
    \(\epsilon\)-linking form if and only if it is isomorphic to its Pontryagin dual. When
    such a form exists, it is unique up to equivariant isometry.
\end{theorem}

Here the Pontryagin dual \(\ddual M = \Hom_{\Z}(M,\Q/\Z)\) is endowed with the contragredient \(\Z[C_m]\)-module structure \((t\varphi)(x)=\varphi(t^{-1}x)\).
The formal version of this statement is established in Theorem~\ref{thm:classification-regular-general}.
Note also that on a regular \(2\)-primary module, every equivariant linking form is automatically even in the sense of Kawauchi--Kojima~\cite{kawauchiAlgebraicClassificationLinking1980}, which eliminates the non-uniqueness phenomena associated with non-even \(2\)-primary forms.

Typically, when studying equivariant linking forms, one restricts attention to the \(p\)-torsion part of~\(M\) for primes~\(p\) not dividing~\(m\).
Crucially, Theorem~\ref{thm:intro-regular-rigidity} holds without any coprimality assumptions between the torsion prime~\(p\) and the covering degree~\(m\), classifying forms on a given module without requiring an explicit classification of the modules themselves.

\subsubsection*{Witt groups}
\label{sec:witt-groups-equiv}

As an immediate consequence of Theorem~\ref{thm:intro-regular-rigidity}, we are able to determine the Witt groups of equivariant linking forms.
Indeed, questions concerning equivariant forms and their Witt classes translate into questions about decompositions of the underlying cyclic-group modules.

Let \(\cat{C}_{m}\) denote the abelian category of finite \(\Z[C_{m}]\)-modules.
In this paper, we distinguish two flavors of Witt groups:
the ordinary Witt group \(\WH^{\epsilon}(\cat C_m)\), in which metabolic forms are declared to be zero, and the hyperbolic Witt group \(\hypWH^\epsilon(\cat C_m)\), in which only hyperbolic forms vanish.
Recall that an equivariant form is \emph{metabolic} if it admits an invariant submodule~\(L\) such that \(L=L^{\perp}\) (an \emph{invariant metabolizer}), and \emph{hyperbolic} if the underlying module decomposes as a direct sum of two invariant metabolizers.

The distinction between metabolic and hyperbolic forms in the presence of an automorphism has a rich history in knot theory and Hermitian \(K\)-theory.
In their work on knot cobordism and double null-concordance, Stoltzfus~\cite{StoltzfusDoubleNullConcordance} and Bayer-Fluckiger and Stoltzfus~\cite{bayerfluckigerStoltzfusStablyHyperbolic1986} recognized that slice knots give rise to algebraically metabolic Seifert forms, whereas doubly slice knots produce hyperbolic Seifert forms.
More recently, Bayer-Fluckiger and Taelman~\cite{bayerfluckigerAutomorphismsEvenUnimodular2020} studied equivariant Witt groups of bilinear forms over discretely valued fields.
By comparing them with Witt groups of torsion forms, they establish criteria for the existence of unimodular invariant lattices.
In the present paper, our focus is instead on the intrinsic classification of forms and the computation of the ordinary Witt group \(\WH^{\epsilon}(\cat C_m)\) directly within the category of finite \(\Z[C_m]\)-torsion modules (with a brief comparison to \(\hypWH^{\epsilon}\) in Remark~\ref{rem:regular-witt-vs-tate}).

Theorem~\ref{thm:intro-regular-rigidity} reduces the computation of the Witt groups in question to the Tate cohomology of the Grothendieck groups of the underlying module categories.
Recall that the category \(\cat{C}_m\) is abelian and has finite composition length, so its ordinary Grothendieck group \(K_0(\cat{C}_m)\) is free on the isomorphism classes of simple \(\Z[C_m]\)-modules, while its split Grothendieck group \(K_0^\oplus(\cat C_m)\) is free on the isomorphism classes of indecomposable \(\Z[C_m]\)-modules.
Pontryagin duality induces an involution on both groups, sending the class of an object \(M\) to that of its dual \(\ddual{M}\).
On the regular subcategory \(\cat{C}_{m}^{\mathrm{reg}}\), forgetting the form induces a canonical isomorphism
\[
    \WH^{\epsilon}(\cat C_{m}^{\mathrm{reg}}) \cong \widehat{H}^{0}(\Z_{2},K_{0}(\cat{C}_m^{\mathrm{reg}})),
\]
see Corollary~\ref{cor:witt-group-decomposition} and Lemma~\ref{lemma:witt-trivial-implies-metabolic} (and analogously \(\hypWH^{\epsilon}(\cat C_{m}^{\mathrm{reg}}) \cong \widehat{H}^{0}(\Z_{2},K_{0}^{\oplus}(\cat{C}_{m}^{\mathrm{reg}}))\); see Remark~\ref{rem:regular-witt-vs-tate}).

\begin{corollary}
    \label{cor:intro-determination-witt-classes}
    Let \(M\) be a regular finite \(\Z[C_m]\)-module admitting an equivariant \(\epsilon\)-linking form \(\ell\).
    The ordinary Witt class \([(M,\ell)] \in \WH^\epsilon(\cat C_m)\) is completely determined by the composition multiplicities of the self-dual simple factors of~\(M\); in particular, \((M,\ell)\) is metabolic if and only if every self-dual simple composition factor occurs in \(M\) with even multiplicity.
    (Analogously, the hyperbolic Witt class \([(M,\ell)] \in \hypWH^\epsilon(\cat C_m)\) is determined by the parities of the self-dual indecomposable summands in a Krull--Schmidt decomposition of~\(M\).)
\end{corollary}

Corollary~\ref{cor:intro-determination-witt-classes} reveals why \(\WH^\epsilon\) is completely computable even when \(\cat C_m\) has wild blocks: every simple module is annihilated by some prime~\(p\) and is determined by factoring \(t^m-1\) over~\(\F_p\) (Section~\ref{sec:simple-objects}), whereas in nonseparable wild blocks (\(p^2\mid m\), Proposition~\ref{prop:wild-representation-type}) the indecomposable summands entering \(\hypWH^\epsilon\) cannot be enumerated.\footnote{By a \emph{block} of~\(\cat{C}_m\) we mean one of the indecomposable direct-sum subcategories into which \(\cat{C}_m\) splits according to the \(p\)-primary decomposition and the local factors of the \(p\)-adic group ring \(\ZZZ{p}[C_m]\) (see Section~\ref{sec:regular-decomposition}).}

\subsection{Applications to knot theory}
\label{sec:appl-conc}

Equivariant linking forms arise naturally in knot theory as the linking pairings on the homology of cyclic branched covers.
For a knot \(K\subset S^3\), let \(\Sigma_m(K)\) denote its \(m\)-fold cyclic branched cover, and let~\(t\) act on the first homology as the deck transformation associated with a positively oriented meridian.
We write \(M_m(K)=\Tors H_1(\Sigma_m(K);\Z)\) and denote by \(\mathcal L_m(K)\) the equivariant linking form on \(M_m(K)\).

A well-known property of cyclic branched covers of knots is that \(t-1\) acts invertibly on the first homology \(H_1(\Sigma_m(K);\Z)\).
When the covering degree \(m\) is odd, this invertibility ensures that the module \(M_m(K)\) is regular.
When \(m\) is even, the only non-regular part comes from the action of \(t+1\), whose contribution is entirely controlled by the double branched cover \(\Sigma_2(K)\).
Applying our algebraic classification to this setting yields the following rigidity theorem (proved as Theorem~\ref{thm:plans-generalization} below):

\begin{theorem}[Rigidity for knot covers]
    \label{thm:main-result-classification-equivariant-linking-forms}
    Let \(K_0,K_1\subset S^3\) be knots and let \(m\geq2\).
    \begin{enumerate}
        \item If \(m\) is odd, then \(\mathcal L_m(K_0)\) and
        \(\mathcal L_m(K_1)\) are equivariantly isometric if and only if
        \(M_m(K_0)\cong M_m(K_1)\) as \(\Z[C_m]\)-modules.
        \item If \(m\) is even and both covers have finite first homology,
        then \(\mathcal L_m(K_0)\) and \(\mathcal L_m(K_1)\) are
        equivariantly isometric if and only if some \(\Z[C_m]\)-module
        isomorphism \(M_m(K_0)\to M_m(K_1)\) induces an isometry of
        the double-cover linking forms under the natural identifications
        \[
            M_m(K_i)/(t+1)M_m(K_i)\cong H_1(\Sigma_2(K_i);\Z).
        \]
    \end{enumerate}
\end{theorem}

In the case where \(m\) is an odd prime, the rigidity of equivariant linking forms in Theorem~\ref{thm:main-result-classification-equivariant-linking-forms}(1) was previously established by Feller and Lewark~\cite[Theorem~1.2]{fellerBalancedAlgebraicUnknotting2023}.
Theorem~\ref{thm:main-result-classification-equivariant-linking-forms} extends this rigidity phenomenon in two directions: it proves rigidity for all odd covering degrees \(m\) (including prime powers and composite integers), and it resolves the even-degree case with finite homology, showing that the only additional linking-form data reside on the double branched cover.
The finiteness hypothesis in part~(2) is essential, as shown by Example~\ref{ex:trefoil-infinite-homology}.

\subsubsection*{Unknotting}

As a first topological application, we examine the extent to which higher-cover linking forms can provide new obstructions to unknotting.
A celebrated theorem of Lickorish~\cite{LickorishUnknotting} states that if a knot \(K\) has unknotting number \(u(K)=1\), the linking form on its double branched cover \(\Sigma_2(K)\) must admit a generator \(x \in H_1(\Sigma_2(K);\Z)\) satisfying
\begin{equation}\label{eq:intro-lickorish-condition}
    \ell_{\Sigma_2(K)}(x,x) = \pm \frac{2}{\det(K)} \pmod\Z,
\end{equation}
where \(\det(K)=|\Delta_K(-1)|\).
Borodzik and Friedl~\cite{borodzikUnknottingNumberClassical2015} proved that Lickorish's condition obstructs not only geometric unknotting number one, but also algebraic unknotting number one, denoted \(u_a(K)\) (the minimal number of crossing changes needed to transform \(K\) into a knot with Alexander polynomial one).
Furthermore, they showed that any knot with \(u_a(K)=1\) has a cyclic integral Alexander module.
On the other hand, Kondo's classical realization theorem~\cite{kondoKnotsUnknottingNumber1979} guarantees that every symmetric polynomial \(\Delta(t)\in\Z[t^{\pm1}]\) with \(\Delta(1)=1\) is realized as the Alexander polynomial of a knot with unknotting number one.
Given these classical results, one might naturally expect that linking forms of higher cyclic branched covers \(\Sigma_m(K)\) for \(m\ge3\) would yield stronger obstructions to algebraic unknotting number one.

However, combining our rigidity theorem with Kondo's realization shows that for knots with cyclic Alexander module, higher-cover linking forms provide no additional obstruction beyond Lickorish's test on the double cover:

\begin{theorem}
    \label{thm:intro-unknotting-one}
    Let \(K\subset S^3\) be a knot whose integral Alexander module is cyclic and whose double-cover linking form satisfies Lickorish's condition~\eqref{eq:intro-lickorish-condition}.
    Then there exists a knot \(J\subset S^3\) with \(u(J)=1\) and \(\Delta_J=\Delta_K\) such that the equivariant linking forms \(\mathcal L_m(K)\) and \(\mathcal L_m(J)\) are equivariantly isometric for every odd degree \(m\ge3\) and every even degree \(m\ge2\) for which \(H_1(\Sigma_m(K);\Z)\) is finite.
    In particular, \(\mathcal L_m(K)\cong\mathcal L_m(J)\) simultaneously at every prime-power degree.
    If \(\Delta_K\ne1\), then \(u_a(J)=1\).
\end{theorem}

This is Corollary~\ref{cor:cyclic-alexander-unknotting-one} below.
The theorem shows that for knots with cyclic Alexander module, any obstruction to algebraic unknotting number one coming from the equivariant linking forms of higher cyclic branched covers is already detected at the level of the double cover.
Detecting algebraic unknotting number one knots requires the use of Blanchfield forms, see~\cite{borodzikUnknottingNumberClassical2015,borodzikNormGroupsOrders2026}.

\subsubsection*{Sliceness and concordance}

Our second application concerns sliceness and algebraic concordance.
If a knot \(K\) is smoothly or topologically slice, a slice disk supplies an invariant metabolizer for the linking form on every prime-power branched cover; see~\cite[Corollary~2.4]{friedlEtaInvariantsSliceness2004} and Remark~\ref{rem:slice-prime-power-metabolizer}.
(Similarly, hyperbolic Witt groups provide obstructions to double-null concordance; see Remark~\ref{rem:double-null-concordance-hyperbolic} and~\cite{SumnersDoublySlice,StoltzfusDoubleNullConcordance,orsonDoubleLGroups2017}.)

Our Witt-group computations make the ordinary sliceness obstructions completely explicit; see Corollary~\ref{cor:intro-determination-witt-classes} and Section~\ref{sec:fixed-prime-power-computation}.

Taking all prime-power covers together gives a homomorphism of groups; see Equation~\eqref{eq:prime-power-obstruction-map},
\[\Psi_{pp} \colon \AlgConcGp \to \prod_{p} \prod_{k \geq 1} \WH^{1}(\cat{C}_{p^{k}}),\]
where \(\AlgConcGp\) is Levine's algebraic concordance group.
We show that this invariant has a large kernel: it contains an infinite-rank free direct summand (Proposition~\ref{prop:prime-power-kernel-free-summand}).
Consequently, these linking-form invariants leave substantial concordance information undetected.

\subsubsection*{Higher branched covers and Plans' theorem}
\label{sec:branch-covers-knots}

For an oriented link \(L\subset S^3\), we consider the \(m\)-fold cyclic branched cover \(\Sigma_m(L)\) defined by sending every positively oriented meridian to a fixed generator \(t\in C_m\). In the case of a knot \(K\), the integral Alexander module \(\mathcal A_K = H_1(S^3\setminus K;\Z[t^{\pm1}])\) determines the homology of the cover as a \(\Z[C_m]\)-module via the isomorphism
\[
    H_1(\Sigma_m(K);\Z)\cong\mathcal A_K/(t^m-1)\mathcal A_K.
\]
In particular, this homology group is finite if and only if the Alexander polynomial \(\Delta_K(t)\) has no roots among the \(m\)-th roots of unity.
This finiteness is always guaranteed when \(m\) is a prime power (Lemma~\ref{lemma:prime-power-cover-rational-homology-sphere}).
The homological invariants of cyclic branched covers have been extensively investigated, including order formulas~\cite{hosokawa1960,mayberryTorsiongroupsAbelianCoverings1982a}, periodicity phenomena~\cite{gordonKnotsWhoseBranched1972}, asymptotic growth~\cite{rileyGrowthOrderHomology1989a}, and recurrence relations~\cite{stevensRECURSIONFORMULASABELIAN2000}.

An interesting structural result for cyclic branched covers of knots is Plans' theorem~\cite{plansHomologiaRecubrimientosCiclicos1953} (see also Gordon~\cite{gordonShortProofTheorem1971}), which asserts that for every knot \(K\) and every odd integer \(m\), the first homology decomposes as
\[
    H_1(\Sigma_m(K);\Z)\cong G\oplus G
\]
for some finitely generated abelian group \(G\). Our rigidity theorem can be understood as an equivariant linking-form counterpart to Plans' theorem: it shows that the linking form of an odd-degree branched cover is completely determined once the torsion homology and the deck action are known. In fact, regularity together with the existence of the equivariant linking form recovers the torsion part of Plans' theorem (Corollary~\ref{cor:plans-torsion}). It is important to emphasize the difference in the input: Plans' theorem concerns only the underlying abelian group, whereas our rigidity theorem utilizes the full \(\Z[C_m]\)-module structure. For cyclic branched covers of odd prime degree, this linking-form rigidity was proved by Feller and Lewark~\cite[Theorem~1.2]{fellerBalancedAlgebraicUnknotting2023}. Our results generalize this phenomenon to all odd covering degrees, and clarify the additional double-cover data required in even degree when the first homology is finite.

For links, both the homological statement and linking-form rigidity require appropriate qualifications, as shown by Przytycki~\cite{przytyckiPlansTheoremLinks1988} and del Val~\cite{delvalPlansTheoremLinks1990}. At an odd covering degree \(m\), our rigidity theorem applies to the \(p\)-primary torsion for every prime \(p\) not dividing \(m\). For primes dividing \(m\), it continues to hold provided \(t-1\) is invertible on the corresponding primary component; otherwise, additional singular linking-form data may be required (Remark~\ref{rem:links-rigidity-failure}).

\subsection{Strategy of the proof}
\label{sec:intro-algebraic-rigidity}

The strategy behind Theorem~\ref{thm:intro-regular-rigidity} is to reduce the classification of regular equivariant linking forms to Hermitian forms over finite fields equipped with a nontrivial involution, which are classified solely by their dimension.
For a torsion prime \(p\), the \(p\)-adic group ring \(\ZZZ{p}[C_m]\) splits into local blocks indexed by the irreducible factors of \(t^g-1\) over \(\F_p\) (where \(m=p^r g\) with \(p\nmid g\)).
Under the involution \(t\mapsto t^{-1}\), blocks paired with a distinct dual block support only hyperbolic forms, while on a duality-fixed regular block the involution induced on the residue field is nontrivial.
Using a central element \(\mu\) with \(\mu+\bar\mu=1\) (Lemma~\ref{lemma:tate-cohomology-regular-decomposition}), we identify \(\epsilon\)-Hermitian forms with quadratic forms even at \(p=2\), decompose orthogonally by duality orbits of indecomposables, and apply the Reduction Theorem (Theorem~\ref{thm:reduction-thm}) to pass to the finite residue fields without needing to enumerate indecomposables in the wild regime \(p^2\mid m\); see the start of Section~\ref{sec:equivariant-linking-forms} for the detailed three-step roadmap.

For \(\WH^\epsilon(\cat C_m)\), sublagrangian reduction and Hermitian d\'evissage~\cite[Corollary~6.9 and Theorem~6.10]{quebbemannQuadraticHermitianForms1979} reduce every class to the simple composition factors of the module: each duality-fixed regular simple module contributes a single copy of \(\Z/2\Z\), while each singular simple module contributes \(W^\epsilon(\F_p)\).

\subsection{Organization of the paper}
\label{sec:structure-paper}

The paper is organized as follows.
In Section~\ref{sec:herm-forms-herm-categories}, we develop the categorical foundations of Hermitian and quadratic forms in additive categories with duality, discussing transfer, the Reduction Theorem, and the distinction between ordinary and hyperbolic Witt groups, and reviewing classical linking forms from this perspective.
Our goal was to make the paper self-contained; hence we decided to include a detailed discussion of Hermitian categories.
Section~\ref{sec:representation-theory} is devoted to the representation theory of finite cyclic groups over \(\Z\) and the \(p\)-adic integers, detailing the block decomposition, the structure of Grothendieck groups, and the representation type of the block rings.
In Section~\ref{sec:equivariant-linking-forms}, we prove the regular rigidity theorem, discuss the singular cases covered by our methods, and compute the ordinary Witt groups \(\WH^{\epsilon}(\cat C_m)\).
In Section~\ref{sec:topological-applications}, we apply these algebraic results to cyclic branched covers of knots, establish the limits of higher-cover linking forms for unknotting, and analyze the resulting algebraic concordance obstructions, concluding with a procedure for computing invariants at a fixed prime-power degree.
Finally, Appendices~\ref{app:non-separable-blocks} and~\ref{app:seifert-matrix-proofs} contain the representation-type proofs for the nonseparable block rings and the matrix proofs for Seifert-matrix specializations.

\subsection*{AI disclosure}
\label{sec:ai-disclosure}

ChatGPT was used to assist with exposition, literature searches, exploratory calculations, and the development and checking of selected arguments.
In particular, it helped locate the papers of Klingler and Levy~\cite{klinglerLevyLocalTameness2001,klinglerLevyLocalWildness2001} and Kond\^o~\cite{kondoKnotsUnknottingNumber1979}.
It also helped clarify the representation-type statements, develop the proof of Proposition~\ref{prop:wild-representation-type}, and simplify the proof of the rigidity theorem (Theorem~\ref{thm:plans-generalization}).
The author is fully responsible for all mathematical claims and references.

\subsection*{Acknowledgements}
\label{sec:acknowledgements}

I am grateful to Anthony Conway and Maciej Borodzik for many discussions about Blanchfield forms, linking forms, knot concordance, and Casson--Gordon invariants.
My interest in this project grew out of an attempt to better understand invariant metabolizers of linking forms on higher branched covers, which play a crucial role in Casson--Gordon theory.

I also thank Maciej Borodzik for encouraging me to finish this paper and for our recent conversations about unknotting number.
These conversations inspired me to investigate higher branched covers as a source of obstructions to algebraic unknotting number one.


%% file: content/hermitian-categories.tex
\section{Categorical Foundations and Classical Linking Forms}
\label{sec:herm-forms-herm-categories}

In this section, we review the theory of Hermitian categories, establishing the abstract framework used throughout the paper.
Our exposition follows~\cite[Chapter~VII]{scharlauQuadraticHermitianForms1985} and~\cite[Chapter~II]{knusQuadraticHermitianForms1991}, and is organized toward the main structural punchline in Subsection~\ref{sec:quadratic-forms-artinian-categories}: the classification of quadratic and Hermitian forms in Artinian categories (Theorem~\ref{thm:artinian-classification} and Remark~\ref{rem:classification-strategy}).
To reach that theorem, we first collect the minimal toolkit needed: involutions, Tate cohomology, and Grothendieck groups (Subsection~\ref{sec:Hermitian-preliminaries}), duality and Witt groups (Subsections~\ref{sec:Hermitian-categories}--\ref{sec:Hermitian-forms}), and quadratic form parameters, the Transfer Lemma, and the Reduction Theorem (Subsections~\ref{sec:quadr-forms-herm}--\ref{sec:reduction-theorem}).
Finally, we specialize this framework to finite abelian groups in Subsection~\ref{sec:linking-forms}, recovering the classical classification of linking forms~\cite{wallQuadraticFormsFinite1963a,kawauchiAlgebraicClassificationLinking1980} as a concrete model for the equivariant theory in Section~\ref{sec:equivariant-linking-forms}.

\subsection{Preliminaries}
\label{sec:Hermitian-preliminaries}

We begin with the algebraic notions needed throughout the paper: involutions, Tate cohomology (which will later compute Witt groups of regular modules), and the split and ordinary Grothendieck groups \(K_0^{\oplus}\) and \(K_0\).
Throughout this section we will denote by~\(R\) a commutative unital ring, and all categories will be assumed to be essentially small.
Given an arbitrary ring~\(A\), we will denote by~\(Z(A)\) the center of~\(A\) and by~\(A^{\bullet}\) the multiplicative group of units of~\(A\).
An \(R\)-algebra is a ring~\(A\) equipped with a specified unital homomorphism \(R\to Z(A)\), which need not be injective; we usually suppress this structure map.
In particular, every ring~\(A\) is a \(Z(A)\)-algebra.

\subsubsection{Involutions and Tate Cohomology}
\label{sec:involutions}

An \emph{involution} on a ring~\(A\) is an additive homomorphism \(I \colon A \to A\) such that \(I(ab) = I(b)I(a)\), \(I(1)=1\), and \(I^{2} = \id\). We write \(\bar{a} \coloneq I(a)\).
An involution converts a left \(A\)-module \(M\) into the right \emph{opposite module} \(M^{\op}\), with \(m\cdot a\coloneq\bar a m\), and conversely. When the commutative base ring \(R\) carries an involution, an additive map \(f\colon M\to N\) of \(R\)-modules is \emph{\(R\)-anti-linear} if
\[
    f(rm)=\bar r f(m)
    \qquad(r\in R,\ m\in M).
\]
An additive functor between \(R\)-linear categories is \(R\)-anti-linear if its maps on morphism groups are \(R\)-anti-linear.

Given a \(\Z[C_{2}]\)-module \(M\), equivalently an abelian group equipped with an involution \(\tau\), its \emph{Tate cohomology groups} are the cohomology groups of the two-periodic complex with differentials \(1-\tau\) and \(1+\tau\). Explicitly, for every \(j\in\Z\),
\[
    \widehat{H}^{2j}(\tau;M)
    =\frac{\ker(1-\tau)}{\operatorname{im}(1+\tau)},
    \qquad
    \widehat{H}^{2j+1}(\tau;M)
    =\frac{\ker(1+\tau)}{\operatorname{im}(1-\tau)}.
\]
We use the same notation for abelian groups written multiplicatively. In particular, \(\widehat{H}^i(I;A)\) and \(\widehat{H}^{i}(I;Z(A)^{\bullet})\) denote the Tate cohomology of the additive group \((A,+)\) and of the multiplicative group \(Z(A)^{\bullet}\), respectively.

\begin{lemma}[{\cite[Chapter~VI]{brownCohomologyGroups1982}}]\label{lemma:Tate-cohomology-props}
    Let \((A,I)\) be a ring with involution.
    \begin{enumerate}
        \item The Tate cohomology groups \(\widehat{H}^{\ast}(I;A)\) and \(\widehat{H}^{\ast}(I;Z(A)^{\bullet})\) are annihilated by~\(2\).
        \item If \(\widehat{H}^{\ast}(I;A)=0\), then there is \(\mu\in A\) such that \(\mu+\bar\mu=1\).
        \item Conversely, if there is a central element \(\mu\in Z(A)\) such that \(\mu+\bar\mu=1\), then \(\widehat{H}^{\ast}(I;A)=0\).
        \item Consequently, when \(A\) is commutative, \(\widehat{H}^{\ast}(I;A)=0\) if and only if such a \(\mu\) exists. In particular, the Tate cohomology vanishes if \(2\) is invertible in \(A\).
    \end{enumerate}
\end{lemma}
\begin{proof}
    Part~(1) is the standard cyclic norm calculation~\cite[Chapter~III and~VI]{brownCohomologyGroups1982}.
    If \(\widehat{H}^{0}(I;A)=0\), then \(1\in\operatorname{im}(1+I)\) gives \(\mu+\bar\mu=1\); conversely, when \(\mu\in Z(A)\) satisfies \(\mu+\bar\mu=1\), multiplying a cocycle \(x\) by \(\mu\) exhibits it as a coboundary in both parities.
    The final assertion follows by taking \(\mu=1/2\).
\end{proof}

\subsubsection{Grothendieck groups}
\label{sec:grothendieck-groups}

The basic construction underlying all Grothendieck groups is group completion. If \(V\) is a commutative monoid, its \emph{group completion} \(\operatorname{Gr}(V)\) is an abelian group equipped with a monoid homomorphism \(V\to\operatorname{Gr}(V)\) which is universal among monoid homomorphisms from \(V\) to abelian groups.

Let \((\cat{D},\boxplus,0)\) be a symmetric monoidal category. Its isomorphism classes form a commutative monoid under
\[
    [M]+[N]=[M\boxplus N].
\]
The Grothendieck group associated with this monoidal structure is the group completion of that monoid. Thus no additive structure on \(\cat{D}\) is required for this construction.

An additive category \(\cat{C}\) is canonically symmetric monoidal under its biproduct. Let \(V^{\oplus}(\cat{C})\) denote the commutative monoid of isomorphism classes of objects under \(\oplus\). Its \emph{split Grothendieck group} is
\[
    K_0^{\oplus}(\cat{C})
    \coloneq \operatorname{Gr}\bigl(V^{\oplus}(\cat{C})\bigr).
\]
Elements of this group are represented by formal differences \([M]-[N]\). Equivalently, \(K_0^{\oplus}(\cat{C})\) is the Grothendieck group obtained from the split exact structure on \(\cat{C}\).

If \(\cat{C}\) is abelian, its ordinary \emph{Grothendieck group} is obtained by imposing the additional relations coming from all short exact sequences:
\[
    K_0(\cat{C})
    \coloneq
    K_0^{\oplus}(\cat{C})
    \big/
    \left\langle [M]-[N]-[L]
    \mathrel{}\middle|\mathrel{}
    0\longrightarrow N\longrightarrow M\longrightarrow L\longrightarrow0
    \right\rangle.
\]
Consequently, there is a natural surjective homomorphism
\[
    K_0^{\oplus}(\cat{C})\longrightarrow K_0(\cat{C}).
\]
For background on these constructions, see Weibel's \emph{K-book}~\cite[Chapter~II]{weibelKbookIntroductionAlgebraic2013} and the book of Bass~\cite{bassAlgebraicKtheory1968}.

Recall that a non-zero object~\(M\) of an additive category~\(\cat{C}\) is \emph{indecomposable} if it cannot be written as a nontrivial direct sum.
Additionally, a non-zero object~\(M\) of an abelian category~\(\cat{C}\) is \emph{simple} if its only subobjects are the zero object \(\mathbf{0}\) and \(M\) itself.

To express structure theorems for Grothendieck groups, we introduce Artinian categories:

\begin{definition}\label{def:artinian-category}
    An additive category~\(\cat{C}\) is \emph{Artinian} if
    \begin{itemize}
          \item every idempotent in~\(\cat{C}\) splits (i.e., \(\cat{C}\) is \emph{Karoubi complete}),
          \item for every object \(M \in \cat{C}\), the ring~\(\End_{\cat{C}}(M)\) is an Artinian ring.
    \end{itemize}
\end{definition}

If a category~\(\cat{C}\) is abelian, Karoubi completeness is automatically satisfied, hence an abelian category is Artinian if all endomorphism rings are Artinian.
Artinian categories satisfy the Krull--Schmidt property, see~\cite[Chapter~7.10]{scharlauQuadraticHermitianForms1985}.

\begin{lemma}[Krull--Schmidt property]
    If \(\cat{C}\) is an Artinian category, then every object \(M\) can be written as a finite direct sum of indecomposable objects.
    Additionally, in this decomposition, the summands are determined up to isomorphism and order.
\end{lemma}

In abelian categories, we can consider the chain conditions.
We will refer to an abelian category in which every object satisfies both the ascending (ACC) and descending (DCC) chain conditions as a \emph{Jordan-H\"older} category.

\begin{corollary}\label{cor:Grothendieck-gps-nice-categories}
    Suppose that~\(\cat{C}\) is an additive category.
    \begin{itemize}
            \item If \(\cat{C}\) is an Artinian category, the split Grothendieck group~\(K_{0}^{\oplus}(\cat{C})\) is a free abelian group with a canonical basis given by isomorphism classes of indecomposable objects.
            \item If \(\cat{C}\) is a Jordan-H\"older abelian category, the ordinary Grothendieck group~\(K_{0}(\cat{C})\) is a free abelian group with a canonical basis given by isomorphism classes of simple objects.
    \end{itemize}
\end{corollary}

\subsection{Duality and Hermitian categories}
\label{sec:Hermitian-categories}

We next axiomatize categories equipped with an exact duality functor, packaging both projective modules over rings with involution and torsion modules with Pontryagin-type duality \(\Hom_R(-,K/R)\).
Fix a commutative ring~\((R,I)\) with involution.
A \emph{Hermitian category} is an \(R\)-linear additive category \(\cat{C}\) equipped with an \(R\)-anti-linear contravariant \emph{duality functor} \(\ddual{(-)} \colon \cat{C} \to \cat{C}\), meaning that
\[
    \ddual{(rf)}=\bar r\,\ddual f
\]
for every morphism \(f\) and every \(r\in R\), together with a natural isomorphism \(\varpi \colon \id_{\cat{C}} \xrightarrow{\cong} \ddual{\left(\ddual{(-)}\right)}\) such that \(\ddual{\varpi_M} \circ \varpi_{\ddual{M}} = \id_{\ddual{M}}\).
Throughout this paper, we suppress the isomorphism \(\varpi\) and identify \(M\) with \(\ddual{(\ddual{M})}\).

\begin{example}[Modules and Duality]\label{ex:herm-cat-projective}
    The primary examples of Hermitian categories are:
    \begin{enumerate}
          \item The category \(\Proj(A)\) of finitely generated projective left modules over an \(R\)-algebra \(A\) with involution, where the structure map \(\iota\colon R\to Z(A)\) satisfies \(\overline{\iota(r)}=\iota(\bar r)\) and the duality is \(\ddual{M} = \Hom_A(M, A)\). Our left-module convention is
        \[
            (a\phi)(x)=\phi(x)\bar a,
            \qquad
            \varpi_M(x)(\phi)=\overline{\phi(x)}.
        \]
        
          \item Suppose that \(R\) is a Dedekind domain with fraction field \(K\). For a group \(G\), equip \(\Lambda=R[G]\) with the involution \(\overline{rg}=\bar r g^{-1}\). Then the category \(\cat{Tors}_R(\Lambda)\) of \(\Lambda\)-modules that are finitely generated and torsion as \(R\)-modules has duality \(\ddual{M}=\Hom_R(M,K/R)\).
        In both cases, the left module structure on the dual is induced by the involution on the underlying ring (cf.~\cite[Chapter~7.1]{scharlauQuadraticHermitianForms1985}).
    \end{enumerate}
\end{example}

\begin{definition}\label{def:tate-cohomology-Grothendieck-gps}
    Let~\(\cat{C}\) be a Hermitian category. Its duality induces an involution
    \[
        \tau[M]=[\ddual M]
    \]
    on \(K_0^{\oplus}(\cat{C})\). For \(i\in\Z\), define
    \begin{equation}\label{eq:tate-cohomology-Grothendieck-gps-split}
        \widehat{H}^{i}_{\oplus}(\cat{C})
        \coloneq
        \widehat{H}^{i}\bigl(\tau;K_{0}^{\oplus}(\cat{C})\bigr).
    \end{equation}
    If \(\cat{C}\) is abelian, then the duality is exact, since it is a contravariant equivalence. It therefore also induces an involution on \(K_0(\cat{C})\), and we define
    \begin{equation}\label{eq:tate-cohomology-Grothendieck-gps}
        \widehat{H}^{i}(\cat{C})
        \coloneq
        \widehat{H}^{i}\bigl(\tau;K_{0}(\cat{C})\bigr).
    \end{equation}
    In the abelian case, the natural quotient \(K_0^{\oplus}(\cat{C})\to K_0(\cat{C})\) is \(\tau\)-equivariant and hence induces homomorphisms
    \[
        \widehat{H}^{i}_{\oplus}(\cat{C})
        \longrightarrow
        \widehat{H}^{i}(\cat{C}).
    \]
\end{definition}

\subsection{Hermitian Spaces and Witt Groups}
\label{sec:Hermitian-forms}

In this subsection, we define \(\epsilon\)-Hermitian spaces, isometries, and two distinct Witt groups: the hyperbolic Witt group \(\hypWH^\epsilon\) (modulo hyperbolic spaces) and the ordinary Witt group \(\WH^\epsilon\) (modulo metabolic spaces).
Distinguishing these two groups is essential in our setting because a metabolic linking form need not have a split metabolizer.
For the commutative ring \(R\) with involution, set
\[
    \Zparam(R)\coloneq\{u\in R^\bullet\mid u\bar u=1\},
\]
the group of norm-one units, which represents the Tate \(1\)-cocycles of the involution on the multiplicative group \(R^\bullet\).
Let \((\cat{C},\ddual{(-)})\) be an \(R\)-linear Hermitian category and fix \(\epsilon\in\Zparam(R)\).
An \emph{\(\epsilon\)-Hermitian space} is a pair \((M,h)\) where \(M \in \cat{C}\) and \(h \colon M \xrightarrow{\cong} \ddual{M}\) is an isomorphism satisfying \(h = \epsilon \ddual{h}\).
An \emph{isometry} \(f\colon(M,h)\xrightarrow{\cong}(N,k)\) is an isomorphism \(f\colon M\xrightarrow{\cong}N\) satisfying
\[
    h=\ddual f\circ k\circ f.
\]
Hermitian spaces and their isometries form a groupoid \(\Herm^{\epsilon}(\cat{C})\). Orthogonal direct sum \(\perp\) makes it a symmetric monoidal category.
When \(A\) is a ring with involution, we use \(\Herm^{\epsilon}(A)\) as an abbreviation for \(\Herm^{\epsilon}(\Proj(A))\), and adopt the analogous convention for quadratic spaces, Grothendieck--Witt groups, and Witt groups whenever they are defined.

We introduce three notions of trivial Hermitian spaces:
\begin{definition}[Triviality of spaces]\label{def:trivial-hermitian-spaces}
    \begin{enumerate}
        \item \textbf{Hyperbolic}: The \emph{hyperbolic space} on \(M \in \cat{C}\) is \(\Hyp(M) = (M \oplus \ddual{M}, \left(\begin{smallmatrix} 0 & 1 \\ \epsilon & 0 \end{smallmatrix}\right))\), where under the natural identification \(\ddual{(M \oplus \ddual M)} \cong \ddual M \oplus M\), the matrix entries \(1\) and \(\epsilon\) denote \(\id_{\ddual M}\) and \(\epsilon \varpi_M\), respectively.
        \item \textbf{Split metabolic}: A space \((M,h)\) is \emph{split metabolic} if it admits a decomposition \(M = L \oplus N\) such that \(h = \left(\begin{smallmatrix} 0 & \alpha \\ \epsilon \ddual{\alpha} & \beta \end{smallmatrix}\right)\) with \(\alpha \colon N \xrightarrow{\cong} \ddual{L}\) and \(\beta = \epsilon \ddual\beta \in \Hom_{\cat C}(N, \ddual N)\).
        \item \textbf{Metabolic} (only for abelian categories): A space \((M,h)\) is \emph{metabolic} if it contains a \emph{metabolizer}: a subobject \(i \colon L \hookrightarrow M\) which coincides with its orthogonal complement \(L^{\perp} = \ker(\ddual{i} h)\).
    \end{enumerate}
\end{definition}

When \(\cat{C}\) is abelian, the three notions satisfy
\[
    \text{hyperbolic} \implies \text{split metabolic} \implies \text{metabolic}.
\]
Neither converse holds in general.
For example, the symmetric form
\(\langle 1,1\rangle\)\footnote{Here \(\langle 1,1\rangle\) denotes the
bilinear form \(b(x,y)=x_1y_1+x_2y_2\) on \(\F_2^2\), whose Gram matrix
in the standard basis is \(\operatorname{diag}(1,1)\).}
over \(\F_2\) is split metabolic: the line generated by \((1,1)\) is a metabolizer and a direct summand. It is not hyperbolic, since it is not alternating, whereas the hyperbolic plane over \(\F_2\) is alternating.

Let \(V_{\mathrm{H}}^{\epsilon}(\cat{C})\) be the commutative monoid of isometry classes in \(\Herm^{\epsilon}(\cat{C})\) under orthogonal direct sum. Its group completion
\[
    \GW_{0}^{\epsilon,\oplus}(\cat{C})
    \coloneq
    \operatorname{Gr}\bigl(V_{\mathrm{H}}^{\epsilon}(\cat{C})\bigr)
\]
is called the \emph{split Grothendieck--Witt group}. This definition uses only the symmetric monoidal structure on the groupoid of Hermitian spaces; that groupoid need not itself be an additive category.

\begin{definition}[Witt groups]\label{def:hermitian-witt-groups}
    The \emph{hyperbolic Witt group} is
    \[
        \hypWH^{\epsilon}(\cat{C})
        \coloneq
        \GW_{0}^{\epsilon,\oplus}(\cat{C})
        \big/
        \left\langle[\Hyp(L)]\mathrel{}\middle|\mathrel{}L\in\cat{C}\right\rangle.
    \]
    If \(\cat{C}\) is abelian, its \emph{ordinary Witt group} is
    \[
        \WH^{\epsilon}(\cat{C})
        \coloneq
        \GW_{0}^{\epsilon,\oplus}(\cat{C})
        \big/
        \left\langle
            [(M,h)]
            \mathrel{}\middle|\mathrel{}
            (M,h)\text{ is metabolic}
        \right\rangle.
    \]
    Two spaces are \emph{strongly Witt equivalent}, respectively \emph{Witt equivalent}, if they have the same image in \(\hypWH^{\epsilon}(\cat{C})\), respectively \(\WH^{\epsilon}(\cat{C})\).
\end{definition}

\begin{remark}\label{rem:hyperbolic-vs-metabolic-context}
    In any additive Hermitian category~\(\cat{C}\), quotienting \(\GW_0^{\epsilon,\oplus}(\cat{C})\) by hyperbolic spaces yields the same group as quotienting by split metabolic spaces; see Knebusch~\cite[Chapter~7, Lemma~3.7]{scharlauQuadraticHermitianForms1985}. When~\(\cat{C}\) is abelian, the kernel of the natural projection \(\pi\colon\hypWH^{\epsilon}(\cat{C})\twoheadrightarrow\WH^{\epsilon}(\cat{C})\) is therefore generated by spaces with non-split metabolizers (Corollary~\ref{cor:hyp-to-witt-hom}).

    The distinction between metabolic and hyperbolic forms with group action has a classical topological background in knot cobordism. In the study of double null-cobordism of knots, Stoltzfus~\cite{StoltzfusDoubleNullConcordance} and Bayer-Fluckiger and Stoltzfus~\cite{bayerfluckigerStoltzfusStablyHyperbolic1986} examined the stable hyperbolicity and cancellation properties of \(\epsilon\)-Hermitian forms with an isometry, distinguishing algebraic sliceness (metabolicity) from algebraic double sliceness (hyperbolicity). General finiteness theorems for Hermitian forms in additive categories were obtained by Bayer-Fluckiger, Kearton, and Wilson~\cite{bayerfluckigerHermitianFormsAdditive1989}.
\end{remark}

\begin{lemma}[Sublagrangian Reduction, {\cite[Theorem~7.5.3]{scharlauQuadraticHermitianForms1985}}]\label{lemma:sublagrangian-reduction}
    Let \(\cat{C}\) be an abelian Hermitian category. Let \((M, h)\) be an \(\epsilon\)-Hermitian space in \(\cat{C}\) and let \(K \subseteq M\) be a \emph{sublagrangian}, i.e., a subobject satisfying \(K \subseteq K^\perp\).
    Then \((M, h)\) is Witt equivalent to a form defined on the quotient \(K^\perp/K\).
\end{lemma}

\begin{corollary}\label{cor:hyp-to-witt-hom}
    For any Hermitian abelian category~\(\cat{C}\), the identity on Hermitian spaces induces a natural surjective homomorphism
    \[
        \pi\colon \hypWH^{\epsilon}(\cat{C}) \longrightarrow \WH^{\epsilon}(\cat{C}).
    \]
    Its kernel is the subgroup generated by the strong Witt classes of all metabolic spaces:
    \[
        \ker(\pi)=\left\langle [(M,h)] \in \hypWH^{\epsilon}(\cat{C}) \mathrel{}\middle|\mathrel{} (M,h)\text{ is metabolic}\right\rangle.
    \]
\end{corollary}
\begin{proof}
    Every hyperbolic space is metabolic, so the quotient by hyperbolic spaces factors through the quotient by metabolic spaces. The resulting map is surjective, and the displayed description of its kernel follows directly from the two quotient definitions.
\end{proof}

\subsection{Quadratic forms in Hermitian categories}
\label{sec:quadr-forms-herm}

When \(2\) is not invertible—as in the \(2\)-primary part of linking forms—symmetric bilinear forms do not determine quadratic refinements, and one must keep track of additional diagonal data such as evenness and the Arf invariant.
Form parameters provide a uniform categorical language for interpolating between pure Hermitian forms and genuine quadratic forms.
Let \((\cat{C},\ddual{(-)})\) be an \(R\)-linear Hermitian category and let \(\epsilon \in \Zparam(R)\).
For every \(M\in\cat{C}\), define
\begin{align*}
    \Lmin(M,\epsilon)
        &\coloneq \{h-\epsilon\ddual h\mid h\in\Hom_{\cat{C}}(M,\ddual M)\},\\
    \Lmax(M,\epsilon)
        &\coloneq \{h\in\Hom_{\cat{C}}(M,\ddual M)\mid h+\epsilon\ddual h=0\}.
\end{align*}

\begin{definition}[Form parameter, {\cite[Chapter~II.2.4]{knusQuadraticHermitianForms1991}}]\label{def:form-parameter}
    An \emph{\(\epsilon\)-form parameter} on \(\cat{C}\) is a family \(\Lambda=\{\Lambda(M)\}_{M\in\cat{C}}\) of additive subgroups
    \[
        \Lambda(M)\subseteq\Hom_{\cat{C}}(M,\ddual M)
    \]
    satisfying the following conditions:
    \begin{enumerate}
        \item \(\Lmin(M,\epsilon)\subseteq\Lambda(M)\subseteq\Lmax(M,\epsilon)\) for every \(M\in\cat{C}\);
        \item for every morphism \(f\colon M\to N\) and every \(g\in\Lambda(N)\), one has
        \[
            \ddual f\circ g\circ f\in\Lambda(M).
        \]
    \end{enumerate}
\end{definition}

In particular, \(\Lmin(-,\epsilon)\) and \(\Lmax(-,\epsilon)\) are form parameters. The pullback condition also implies compatibility with orthogonal direct sums.

For comparison with the module-theoretic formulation, take \(R=Z(A)\) for a ring \(A\) with involution and let \(\epsilon\in Z(A)^{\bullet}\) satisfy \(\epsilon\bar\epsilon=1\), cf.~\cite[Chapter~7.3.5]{scharlauQuadraticHermitianForms1985}. Set
\[
    \Lmin(A,\epsilon)=\{a-\epsilon\bar a\mid a\in A\},
    \qquad
    \Lmax(A,\epsilon)=\{a\in A\mid a+\epsilon\bar a=0\}.
\]
A \emph{unitary ring} \((A,\epsilon,\Lambda_A)\) consists of such \(A\) and \(\epsilon\), together with an additive subgroup \(\Lambda_A\subseteq A\) satisfying
\[
    \Lmin(A,\epsilon)\subseteq\Lambda_A\subseteq\Lmax(A,\epsilon),
    \qquad
    a\Lambda_A\bar a\subseteq\Lambda_A\quad\text{for every }a\in A.
\]
It induces a form parameter on \(\Proj(A)\), denoted by the same symbol, by
\[
    \Lambda_A(M)=\{h\in\Hom_A(M,\ddual M)\mid h+\epsilon\ddual h=0
    \text{ and }\overline{h(x)(x)}\in\Lambda_A\text{ for every }x\in M\}.
\]
The conjugate in the diagonal condition is required by our convention of using left modules; with right modules, the customary formula has no conjugate.
A homomorphism of unitary rings is a unital ring homomorphism that commutes with the involutions, carries the symmetry parameter to the symmetry parameter, and carries the source form parameter into the target form parameter.

\begin{definition}\label{def:quadratic-space}
    Fix an \(\epsilon\)-form parameter \(\Lambda\). An \emph{\((\epsilon,\Lambda)\)-quadratic space} is a pair \((M,[q])\) where \([q] \in \Hom(M,\ddual{M}) / \Lambda(M)\) is an equivalence class such that its \emph{symmetrization} \(h_q \coloneq q + \epsilon \ddual{q}\) is an isomorphism.
    An \emph{isometry} \(f \colon (M,[q]) \xrightarrow{\cong} (N,[g])\) is an isomorphism in \(\cat{C}\) such that \(\ddual{f} g f - q \in \Lambda(M)\).
\end{definition}

We denote by \(\Quad^{\epsilon,\Lambda}(\cat{C})\) the groupoid of quadratic spaces and their isometries.
Similarly to the Hermitian case, orthogonal direct sum equips \(\Quad^{\epsilon,\Lambda}(\cat{C})\) with a symmetric monoidal structure.
The \emph{hyperbolic quadratic space} on \(M\in\cat{C}\) is
\[ \Hyp(M) = \left( M \oplus \ddual{M}, \left[ \begin{pmatrix} 0 & 1 \\ 0 & 0 \end{pmatrix} \right] \right). \]
Let \(V_{\mathrm{Q}}^{\epsilon,\Lambda}(\cat{C})\) be the commutative monoid of isometry classes of quadratic spaces under orthogonal direct sum. Its group completion is the split quadratic Grothendieck--Witt group
\[
    \GW_{0}^{\epsilon,\Lambda,\oplus}(\cat{C})
    \coloneq
    \operatorname{Gr}\bigl(V_{\mathrm{Q}}^{\epsilon,\Lambda}(\cat{C})\bigr).
\]
The \emph{quadratic Witt group} is
\[
    \WQ^{\epsilon,\Lambda}(\cat{C})
    \coloneq
    \GW_{0}^{\epsilon,\Lambda,\oplus}(\cat{C})
    \big/
    \left\langle[\Hyp(M)]\mathrel{}\middle|\mathrel{}M\in\cat{C}\right\rangle.
\]

The relationship between quadratic and Hermitian forms is governed by the symmetrization functor:
\[ \Sym \colon \Quad^{\epsilon,\Lambda}(\cat{C}) \to \Herm^{\epsilon}(\cat{C}), \quad (M,[q]) \mapsto (M, q + \epsilon \ddual{q}). \]

\begin{lemma}\label{lemma:symmetrization-homomorphism}
    If \(\widehat H^*(I;R)=0\), equivalently if there exists \(\mu\in R\) such that \(\mu+\bar\mu=1\) (in particular, if \(2\) is invertible in \(R\)), then:
    \begin{enumerate}
        \item There is a unique \(\epsilon\)-form parameter \(\Lambda=\Lmin(-,\epsilon)=\Lmax(-,\epsilon)\).
        \item The symmetrization functor \(\Sym\) is an equivalence of monoidal categories.
        \item The induced map on Witt groups \(\WQ^{\epsilon,\Lambda}(\cat{C}) \to \hypWH^{\epsilon}(\cat{C})\) is an isomorphism.
    \end{enumerate}
\end{lemma}
\begin{proof}
    By Lemma~\ref{lemma:Tate-cohomology-props}, there exists \(\mu\in R\) with \(\mu+\bar\mu=1\).
    For any \(g\in\Lmax(M,\epsilon)\), \(q=\mu g\) satisfies \(q-\epsilon\ddual q=(\mu+\bar\mu)g=g\), so \(\Lmax=\Lmin\); similarly, every \(\epsilon\)-Hermitian space \((M,h)\) is the symmetrization of \([\mu h]\).
    Finally, \(\ddual f\circ g\circ f-q\in\Lmax(M,\epsilon)\) is equivalent to \(\ddual f\circ h_g\circ f=h_q\), so \(\Sym\) is fully faithful and preserves orthogonal sums and hyperbolic spaces.
\end{proof}

\begin{remark}\label{rem:even-Hermitian-forms-quadratic}
    An important special case occurs when we consider the maximal form parameter \(\Lmax\).
    An \(\epsilon\)-Hermitian space~\((M,h)\) is called \emph{even} if it belongs to the essential image of the symmetrization functor
    \[
        \Sym\colon\Quad^{\epsilon,\Lmax}(\cat{C})
        \longrightarrow\Herm^\epsilon(\cat{C}).
    \]
    Let \(\Herm_{\mathrm{ev}}^\epsilon(\cat{C})\) be the full symmetric monoidal subgroupoid of even Hermitian spaces, and let \(V_{\mathrm{H,ev}}^\epsilon(\cat{C})\) be its monoid of isometry classes. Since every hyperbolic Hermitian space is even, we may define
    \[
        \hypWH_{\mathrm{ev}}^\epsilon(\cat{C})
        \coloneq
        \operatorname{Gr}\bigl(V_{\mathrm{H,ev}}^\epsilon(\cat{C})\bigr)
        \big/
        \left\langle[\Hyp(M)]\mathrel{}\middle|\mathrel{}M\in\cat{C}\right\rangle.
    \]
    For the maximal parameter, the isometry condition for the symmetrizations of \([q]\) and \([g]\) is exactly that \(\ddual f\circ g\circ f-q\in\Lmax(M,\epsilon)\). Thus symmetrization induces an equivalence
    \[
        \Quad^{\epsilon,\Lmax}(\cat{C})
        \xrightarrow{\ \simeq\ }
        \Herm_{\mathrm{ev}}^\epsilon(\cat{C}),
    \]
    and hence an isomorphism
    \[
        \WQ^{\epsilon,\Lmax}(\cat{C})
        \xrightarrow{\ \cong\ }
        \hypWH_{\mathrm{ev}}^\epsilon(\cat{C});
    \]
    see~\cite[Remark~7.3.4]{scharlauQuadraticHermitianForms1985}.
\end{remark}

\subsection{Functors and the Transfer Lemma}
\label{sec:functors-Hermitian-categories}

The Transfer Lemma translates Hermitian and quadratic forms on direct sums \(M^{\oplus r}\) of a single object \(M\) into forms over its endomorphism ring \(\End_{\cat C}(M)^{\op}\), reducing categorical classification to linear algebra over a ring.
Let \(\cat{C}\) and \(\cat{D}\) be \(R\)-linear Hermitian categories.
Although we usually suppress the double-dual isomorphisms, they are essential in the coherence condition for functors. Temporarily write \(\varpi^{\cat{C}}\) and \(\varpi^{\cat{D}}\) for those of \(\cat{C}\) and \(\cat{D}\), respectively.

\begin{definition}[Hermitian functor, {\cite[Chapter~II.2.6]{knusQuadraticHermitianForms1991}}]\label{def:hermitian-functor}
    Let \(\eta\in\Zparam(R)\). An \emph{\(\eta\)-Hermitian functor} from \(\cat{C}\) to \(\cat{D}\) is an additive \(R\)-linear functor \(F\colon\cat{C}\to\cat{D}\), together with a natural isomorphism
    \[
        \Phi_M\colon F(\ddual M)\xrightarrow{\cong}\ddual{F(M)},
    \]
    such that, for every \(M\in\cat{C}\),
    \begin{equation}\label{eq:hermitian-functor-coherence}
        \Phi_{\ddual M}\circ F(\varpi^{\cat{C}}_M)
        =\eta\,\ddual{\Phi_M}\circ\varpi^{\cat{D}}_{F(M)}.
    \end{equation}
    For a sesquilinear form \(q\colon M\to\ddual M\), put
    \[
        \widetilde F_M(q)\coloneq\Phi_M\circ F(q)
        \colon F(M)\longrightarrow\ddual{F(M)}.
    \]
\end{definition}

For any \(\epsilon\in\Zparam(R)\), with the double-dual identifications suppressed, naturality and Equation~\eqref{eq:hermitian-functor-coherence} give
\[
    \ddual{\widetilde F_M(q)}
    =\eta^{-1}\widetilde F_M(\ddual q).
\]
Consequently, \(\widetilde F_M(h)\) is \((\epsilon\eta)\)-Hermitian whenever \(h\) is \(\epsilon\)-Hermitian. Hence \((F,\Phi)\) induces a symmetric monoidal functor
\[
    \widetilde F\colon\Herm^{\epsilon}(\cat{C})\longrightarrow
    \Herm^{\epsilon\eta}(\cat{D}),
    \qquad (M,h)\longmapsto(F(M),\widetilde F_M(h)).
\]
It carries hyperbolic spaces to hyperbolic spaces and therefore induces a homomorphism between the corresponding hyperbolic Witt groups.

Let \(\Lambda\) be an \(\epsilon\)-form parameter on \(\cat{C}\) and let \(\Lambda'\) be an \((\epsilon\eta)\)-form parameter on \(\cat{D}\). We say that \((F,\Phi)\) is \emph{compatible with \(\Lambda\) and \(\Lambda'\)} if
\begin{equation}\label{eq:hermitian-functor-parameters}
    \widetilde F_M\bigl(\Lambda(M)\bigr)
    \subseteq\Lambda'\bigl(F(M)\bigr)
    \qquad\text{for every }M\in\cat{C}.
\end{equation}
Under this hypothesis the formula
\[
    (M,[q])\longmapsto\bigl(F(M),[\widetilde F_M(q)]\bigr)
\]
defines a symmetric monoidal functor
\[
    \widetilde F\colon\Quad^{\epsilon,\Lambda}(\cat{C})\longrightarrow
    \Quad^{\epsilon\eta,\Lambda'}(\cat{D})
\]
and an induced homomorphism of quadratic Witt groups. If equality holds in~\eqref{eq:hermitian-functor-parameters} for every \(M\), the functor is called \emph{strictly compatible}; in this case a fully faithful functor, respectively an equivalence, induces a fully faithful functor, respectively an equivalence, on quadratic spaces.

For example, if \(u\in R^{\bullet}\), the identity functor with \(\Phi_M=u\id_{\ddual M}\) is \(\eta\)-Hermitian for \(\eta=u\bar u^{-1}\). Define the form parameter \(u\Lambda\) by \((u\Lambda)(M)=u\Lambda(M)\). The functor is strictly compatible with \(\Lambda\) and \(u\Lambda\), and hence gives equivalences
\[
    \Herm^{\epsilon}(\cat{C})\simeq\Herm^{\epsilon\eta}(\cat{C}),
    \qquad
    \Quad^{\epsilon,\Lambda}(\cat{C})
    \simeq\Quad^{\epsilon\eta,u\Lambda}(\cat{C}).
\]

\begin{lemma}[Transfer Lemma, {\cite[Chapter~7.4]{scharlauQuadraticHermitianForms1985}}]\label{lemma:transfer}
    Let \(\cat{C}\) be an \(R\)-linear Hermitian category, let \(\epsilon,\eta\in\Zparam(R)\), let \(\Lambda\) be an \(\epsilon\)-form parameter on \(\cat{C}\), and let \((M,h)\in\Herm^{\eta}(\cat{C})\). Put \(E=\End_{\cat{C}}(M)\) and equip \(E\) with the adjoint involution
    \[
        \bar a=h^{-1}\circ\ddual a\circ h.
    \]
    Then
    \[
        \Lambda_E=\{h^{-1}\circ q\mid q\in\Lambda(M)\}
    \]
    is an \((\epsilon\eta^{-1})\)-form parameter for \(E^{\mathrm{op}}\). Let \(\cat{C}|_M\) be the full subcategory of direct summands of finite direct sums of copies of \(M\). Then
    \[
        F=\Hom_{\cat{C}}(M,-)\colon\cat{C}|_M\longrightarrow\Proj(E^{\mathrm{op}})
    \]
    is fully faithful. Here \(F(N)\) is viewed as a right \(E\)-module by precomposition, equivalently as a left \(E^{\mathrm{op}}\)-module. It carries the natural duality comparison
    \[
        \Phi_N(x)(y)
        =\eta\,h^{-1}\circ\ddual x\circ\varpi^{\cat{C}}_N\circ y,
        \qquad
        x\in F(\ddual N),\quad y\in F(N),
    \]
    which makes \((F,\Phi)\) an \(\eta^{-1}\)-Hermitian functor strictly compatible with \(\Lambda\) and the form parameter induced by \(\Lambda_E\). The factor \(\eta\) normalizes the natural comparison to match our convention \(h=\eta\ddual h\). If idempotents split in \(\cat{C}\) (as holds in any Artinian category), then \(\cat{C}|_M\) is an additive category with split idempotents; hence \(F\) is an equivalence and consequently induces equivalences
    \[
        \Herm^{\epsilon}(\cat{C}|_M)\simeq
        \Herm^{\epsilon\eta^{-1}}(\Proj(E^{\mathrm{op}})),
        \qquad
        \Quad^{\epsilon,\Lambda}(\cat{C}|_M)\simeq
        \Quad^{\epsilon\eta^{-1},\Lambda_E}(\Proj(E^{\mathrm{op}})).
    \]
\end{lemma}
\begin{proof}
    Full faithfulness of \(F\) and essential surjectivity when idempotents split follow from the standard Morita argument; strict compatibility with \(\Lambda\) and \(\Lambda_E\) is verified in~\cite[Chapter~7.4]{scharlauQuadraticHermitianForms1985} (see also~\cite[Chapter~II.2.6]{knusQuadraticHermitianForms1991}).
\end{proof}

\subsection{The Reduction Theorem}
\label{sec:reduction-theorem}

The final ingredient for the classification of quadratic forms is the Reduction Theorem. This result allows us to classify forms over an Artinian ring (or category) by reducing to its residue structure, typically a division ring or a field.
Our treatment follows~\cite[Chapter~7.4]{scharlauQuadraticHermitianForms1985} and the categorical formulation in~\cite[Chapter~II.4]{knusQuadraticHermitianForms1991}.

\begin{definition}\label{def:ideal-radical}
    Let \(\cat{C}\) be an \(R\)-linear Hermitian category.
    \begin{enumerate}
        \item An \emph{ideal} \(J\) in \(\cat{C}\) is a collection of \(R\)-submodules \(J(M,N) \subseteq \Hom_{\cat{C}}(M,N)\) for all objects \(M,N\), such that for any morphisms \(f \colon M' \to M\), \(g \in J(M,N)\), and \(h \colon N \to N'\), the composition \(h \circ g \circ f\) is in \(J(M',N')\).
        \item An ideal \(J\) is \emph{invariant} (or duality-preserving) if \(\ddual{J(M,N)} = J(\ddual{N}, \ddual{M})\) for all \(M,N\). In this case, the duality functor \(\ddual{(-)}\) descends to the quotient category \(\cat{C}/J\).
        \item The \emph{radical} \(\Rad(\cat{C})\) of \(\cat{C}\) is the ideal characterized by
        \[
            \Rad(\cat{C})(M,N)
            =\{f\colon M\to N\mid 1_M-gf\text{ is invertible for every }g\colon N\to M\}.
        \]
        In particular, \(\Rad(\cat{C})(M,M)\) is the Jacobson radical of \(\End_{\cat{C}}(M)\), see~\cite[Chapter~II, Proposition~4.3.1]{knusQuadraticHermitianForms1991}.
    \end{enumerate}
\end{definition}

\begin{definition}\label{def:induced-form-parameter}
    Let \(\cat{C}\) be a Hermitian category, let \(\epsilon\in\Zparam(R)\), let \(\Lambda\) be an \(\epsilon\)-form parameter on \(\cat{C}\), and let \(J\) be an invariant ideal. The \emph{induced form parameter} \(\bar{\Lambda}\) on the quotient category \(\bar{\cat{C}} = \cat{C}/J\) is defined for each object \(M\) as the image of \(\Lambda(M)\) under the canonical projection
    \[ \pi \colon \Hom_{\cat{C}}(M, \ddual{M}) \to \Hom_{\cat{C}}(M, \ddual{M}) / J(M, \ddual{M}). \]
\end{definition}

\begin{theorem}[Reduction Theorem, {\cite[Chapter~II, Theorem~4.6.1]{knusQuadraticHermitianForms1991}}]\label{thm:reduction-thm}
    Let \((\cat{C},\ddual{(-)})\) be an \(R\)-linear Hermitian category, fix \(\epsilon\in\Zparam(R)\) and an \(\epsilon\)-form parameter \(\Lambda\) on \(\cat{C}\), and let \(J \subseteq \Rad(\cat{C})\) be an invariant ideal. Let \(\bar{\Lambda}\) be the induced form parameter on \(\bar{\cat{C}} = \cat{C}/J\).
    The reduction functor \(\pi \colon \cat{C} \to \bar{\cat{C}}\) induces a functor \(\hat{\pi} \colon \Quad^{\epsilon, \Lambda}(\cat{C}) \to \Quad^{\epsilon, \bar{\Lambda}}(\bar{\cat{C}})\) such that:
    \begin{enumerate}
        \item \textbf{Essential surjectivity:} Every quadratic space in \(\bar{\cat{C}}\) is isometric to the reduction of a quadratic space in \(\cat{C}\).
        \item \textbf{Lifting of isometries:} If \(\End(M)\) is \(J(M,M)\)-adically complete for every \(M\), then every isometry between the reductions of two quadratic spaces lifts to an isometry of the original spaces whose reduction is the prescribed isometry. Consequently, under this completeness hypothesis, every orthogonal decomposition of \(\hat\pi(M,[q])\) lifts to an orthogonal decomposition of \((M,[q])\).
    \end{enumerate}
    The induced homomorphism on quadratic Witt groups is always surjective. Under the completeness assumption in the second item, \(\hat\pi\) induces a bijection on isometry classes and an isomorphism
    \[ \WQ^{\epsilon,\Lambda}(\cat{C}) \xrightarrow{\cong} \WQ^{\epsilon, \bar{\Lambda}}(\bar{\cat{C}}). \]
\end{theorem}

\begin{remark}\label{rem:reduction-quadratic-not-hermitian}
    Theorem~\ref{thm:reduction-thm} concerns quadratic spaces with the \emph{induced} form parameter \(\bar\Lambda\). It does not in general give surjectivity or isometry lifting for arbitrary Hermitian spaces. Nor may one replace \(\bar\Lambda\) by the maximal form parameter of the quotient without checking that the two parameters agree; see~\cite[Chapter~II, Remark~4.6.3]{knusQuadraticHermitianForms1991}.
\end{remark}

\subsection{Quadratic forms in Artinian categories}
\label{sec:quadratic-forms-artinian-categories}

All the preceding ingredients—form parameters, the Transfer Lemma, and the Reduction Theorem—now converge in the main structural result of this section: the classification of quadratic and Hermitian forms in any Artinian Hermitian category.
Let \(\cat{C}\) be an Artinian Hermitian category.
Its quotient \(\cat{C} / \Rad(\cat{C})\) is semisimple as an additive category: every object is a finite direct sum of indecomposable objects whose endomorphism rings in the quotient category are division rings.

Let \(\Ind(\cat{C})\) denote the set of isomorphism classes of indecomposable objects of \(\cat{C}\). Duality defines an involution on \(\Ind(\cat{C})\), and we write \(\Omega\) for the set of its orbits. For \(\omega \in \Omega\), let \(\cat{C}_{\omega}\) be the full subcategory of objects all of whose indecomposable summands have isomorphism class in \(\omega\). We call these objects \emph{of type \(\omega\)}.

\begin{theorem}[Classification in Artinian Categories, {\cite[Chapter~7.10,~7.11]{scharlauQuadraticHermitianForms1985}}]\label{thm:artinian-classification}
    Let \(\cat{C}\) be an Artinian \(R\)-linear Hermitian category, fix \(\epsilon\in\Zparam(R)\), and let \(\Lambda\) be an \(\epsilon\)-form parameter on \(\cat{C}\).
    \begin{enumerate}
        \item \textbf{Witt Cancellation:} The category \(\Quad^{\epsilon, \Lambda}(\cat{C})\) satisfies the Witt cancellation property: if \(X \perp Y \cong X \perp Z\), then \(Y \cong Z\).
        \item \textbf{Orthogonal Decomposition by Type:} Every \((\epsilon, \Lambda)\)-quadratic space \((M, [q])\) admits an orthogonal decomposition
        \[
            (M,[q]) \cong \underset{\omega \in \Omega}{\perp} (M_{\omega},[q_{\omega}]),
        \]
        where \(M_{\omega}\) is of type \(\omega\) and only finitely many summands are non-zero. The non-zero type components are unique up to isometry. This does not assert uniqueness of a further decomposition into orthogonally indecomposable quadratic spaces.
        \item \textbf{Self-dual and Non-self-dual Types:} If \(\omega=\{[N],[\ddual N]\}\) with \(N\not\cong\ddual N\), every quadratic space of type \(\omega\) is hyperbolic. Suppose that every self-dual orbit \(\alpha\) has an indecomposable representative \(M_\alpha\) admitting an \(\eta_\alpha\)-Hermitian reference form \(h_\alpha\), for some \(\eta_\alpha\in\Zparam(R)\). Put
        \[
            E_\alpha=\End_{\cat{C}}(M_\alpha),
            \qquad
            D_\alpha=E_\alpha/\Rad(E_\alpha).
        \]
        Transfer and reduction identify the isometry classes of quadratic spaces of type \(\alpha\) with quadratic spaces over \(D_\alpha^{\mathrm{op}}\), equipped with the adjoint involution determined by \(h_\alpha\), symmetry parameter \(\epsilon_\alpha=\epsilon\eta_\alpha^{-1}\), and the form parameter \(\Lambda_\alpha\) obtained by transferring \(\Lambda\) to \(E_\alpha^{\mathrm{op}}\) and then reducing it to \(D_\alpha^{\mathrm{op}}\).
        \item \textbf{Witt Group Structure:} Under the reference-form hypothesis in the preceding item, let \(A\) index the self-dual orbits in \(\Omega\), and make the indicated choices for every \(\alpha\in A\). These choices give an isomorphism
        \[ \WQ^{\epsilon, \Lambda}(\cat{C}) \cong \bigoplus_{\alpha \in A} \WQ^{\epsilon_{\alpha}, \Lambda_{\alpha}}(D_{\alpha}^{\mathrm{op}}), \]
        where \(\epsilon_{\alpha}\) and \(\Lambda_{\alpha}\) are the parameters produced by transfer. This isomorphism need not be canonical, since it depends on the choices of representatives and reference forms.
    \end{enumerate}
\end{theorem}

\begin{remark}[Classification Strategy]\label{rem:classification-strategy}
    The Reduction Theorem and the decomposition property suggest a three-step strategy for classifying quadratic spaces in an Artinian category \(\cat{C}\) (see~\cite[Chapter~7.11]{scharlauQuadraticHermitianForms1985}):
    \begin{enumerate}
        \item \textbf{Identify Indecomposables:} Determine the isomorphism classes of indecomposable objects in \(\cat{C}\).
        \item \textbf{Determine the Duality Orbits:} Group the indecomposable isomorphism classes into orbits under duality. A quadratic space decomposes orthogonally according to these orbits, and a non-self-dual orbit contributes only hyperbolic spaces.
        \item \textbf{Transfer and Reduce the Self-dual Types:} For each self-dual orbit, first verify the reference-form hypothesis in Theorem~\ref{thm:artinian-classification}. When it holds, choose an indecomposable representative \(M\) and an admissible Hermitian reference form. Transfer to \(E^{\mathrm{op}}\), where \(E=\End_{\cat{C}}(M)\), and then apply the Reduction Theorem over \((E/\Rad(E))^{\mathrm{op}}\) with the resulting parameters.
    \end{enumerate}
\end{remark}

\subsection{Classical Application: Linking Forms on Finite Abelian Groups}
\label{sec:linking-forms}

In this section, we specialize the general theory of Hermitian categories to the category of finite abelian groups. This serves to recall classical classification results and familiarize the reader with the abstract language of Hermitian categories.

\subsubsection{Definitions and Primary Decomposition}

Let \(\cat{A}=\cat{Tors}_{\Z}(\Z)\) be the Hermitian category of finite abelian groups, where \(\Z\) has the trivial involution and \(\ddual M=\Hom_\Z(M,\Q/\Z)\). Its only symmetry parameters are \(\epsilon=1\) and \(\epsilon=-1\), corresponding to symmetric and skew-symmetric forms, respectively.
Observe that every \(\epsilon\)-Hermitian space \((M,h) \in \Herm^{\epsilon}(\cat{A})\) defines an \(\epsilon\)-Hermitian linking form
\[\LinkForm \colon M \times M \to \Q / \Z,\]
where \(\LinkForm(x,y) = h(x)(y)\), i.e., \(h\) is the adjoint of~\(\LinkForm\).
Due to this fact we will use the terms \emph{linking form} and \emph{Hermitian space} in~\(\Herm^{\epsilon}(\cat{A})\) interchangeably.

The primary decomposition of finite abelian groups induces a decomposition of the category of \(\epsilon\)-Hermitian linking forms for any symmetry parameter \(\epsilon \in \{1, -1\}\).

\begin{proposition}[Primary Decomposition]\label{prop:primary-decomposition-linking}
Fix \(\epsilon \in \{1, -1\}\). The category of \(\epsilon\)-Hermitian linking forms admits a decomposition:
\[ \Herm^{\epsilon}(\cat{A}) \cong \bigoplus_{p} \Herm^{\epsilon}(\cat{A}_{p}), \]
where \(\cat{A}_{p}\) is the full subcategory of finite abelian \(p\)-groups.
\end{proposition}

Observe that for any prime~\(p\), \(\cat{A}_{p} = \cat{Tors}_{\ZZZ{p}}(\ZZZ{p})\), where \(\ZZZ{p}\) is the ring of \(p\)-adic integers.
Therefore, in this section, we will view \(\cat{A}_{p}\) as a \(\ZZZ{p}\)-linear category.

\subsubsection{The case \texorpdfstring{\(p\)}{p} odd: Reduction to Finite Fields}
\label{sec:linking-forms-odd-reduction}

For an odd prime \(p\), the classification of \(\epsilon\)-Hermitian forms is simplified because \(2\) is invertible in the ring of \(p\)-adic integers \(\ZZZ{p}\).
In particular, Lemma~\ref{lemma:symmetrization-homomorphism} implies that the symmetrization map induces an equivalence of the categories of Hermitian and quadratic spaces.

Therefore, to understand quadratic spaces, we classify the indecomposable objects in~\(\cat{A}_{p}\). It is well known that the indecomposable objects (up to isomorphism) are the cyclic groups \(\ZZ{p^{s}}\), for \(s \geq 1\).
Let \(\cat{A}_{p,s}\) be the full category of \((p,s)\)-homogeneous finite abelian groups, i.e., finite abelian groups which are direct sums of \(\ZZ{p^{s}}\), for a fixed \(s \geq 1\).

\begin{theorem}[\cite{wallQuadraticFormsFinite1963a,kawauchiAlgebraicClassificationLinking1980}]\label{thm:odd-prime-linking-equivalence}
    Fix an odd prime \(p\) and a symmetry parameter \(\epsilon \in \{1, -1\}\).
    \begin{enumerate}
          \item Every \(p\)-primary \(\epsilon\)-Hermitian linking form \((M,\LinkForm)\) decomposes into a finite orthogonal direct sum of \((p,s)\)-homogeneous linking forms, with \(s\) varying over the positive integers. The isometry type of each homogeneous summand is well-defined.
          \item For every \(s \geq 1\), transfer followed by reduction induces an isomorphism of commutative monoids
        \[
            V_{\mathrm H}^{\epsilon}(\cat{A}_{p,s})
            \xrightarrow{\ \cong\ }
            V_{\mathrm H}^{\epsilon}\bigl(\Proj(\F_p)\bigr).
        \]
    \end{enumerate}
\end{theorem}
\begin{proof}
The proof proceeds via decomposition, transfer, and reduction:
\begin{enumerate}
    \item \textbf{Decomposition:} The category \(\cat{A}_p\) is Artinian, and its indecomposable objects are the self-dual cyclic groups \(\Z/p^s\Z\), one for every \(s\ge1\). After using symmetrization, the orthogonal type decomposition in Theorem~\ref{thm:artinian-classification} gives the homogeneous decomposition and the uniqueness asserted in the first item.
    \item \textbf{Transfer:} Fix \(s\ge1\), put \(C_s=\Z/p^s\Z\), and equip it with the symmetric reference linking form
    \[
        h_s(x,y)=\frac{xy}{p^s}\pmod{\Z}.
    \]
    Its adjoint involution on \(R=\End(C_s)\cong\Z/p^s\Z\) is trivial. Since every object in \(\cat{A}_{p,s}\) is a direct sum of copies of \(C_s\), the Transfer Lemma gives an equivalence
    \[ \Herm^{\epsilon}(\cat{A}_{p,s}) \cong \Herm^{\epsilon}(\Proj(R)). \]
    \item \textbf{Reduction:} The ring \(R = \mathbb{Z}/p^s\mathbb{Z}\) is a finite local ring with residue field \(\F_p\). Since \(p\) is odd, the involution is trivial and \(2\) is invertible. Lemma~\ref{lemma:symmetrization-homomorphism} identifies Hermitian spaces over both \(R\) and \(\F_p\) with quadratic spaces for their unique form parameters. Applying the Reduction Theorem to those quadratic spaces and transporting its bijection across the symmetrization equivalences gives
    \[
        V_{\mathrm H}^{\epsilon}\bigl(\Proj(R)\bigr)
        \xrightarrow{\ \cong\ }
        V_{\mathrm H}^{\epsilon}\bigl(\Proj(\F_p)\bigr).
    \]
    Both constructions preserve orthogonal direct sums, so this is an
    isomorphism of commutative monoids.
\end{enumerate}
\end{proof}

\begin{corollary}
Fix an odd prime \(p\), an integer \(s\ge1\), and \(\epsilon\in\{1,-1\}\). The classification of isometry classes of \(\epsilon\)-Hermitian linking forms on \((p,s)\)-homogeneous groups is identical to the classification of forms over \(\F_p\):
\begin{itemize}
    \item For \(\epsilon = 1\), forms are symmetric and classified by rank and discriminant.
    \item For \(\epsilon = -1\), forms are alternating and classified uniquely by rank.
\end{itemize}
\end{corollary} 

\begin{corollary}[Odd-primary Witt groups]\label{cor:odd-prime-witt-groups}
    For every odd prime \(p\) and every \(\epsilon\in\{1,-1\}\), there are isomorphisms
    \[
        \hypWH^{\epsilon}(\cat{A}_{p})
        \cong \bigoplus_{s \geq 1}\hypWH^{\epsilon}(\cat{A}_{p,s})
        \cong \bigoplus_{s \geq 1}\WH^{\epsilon}(\F_{p}).
    \]
    On the other hand, using the identification
    \(\F_p\cong\tfrac1p\Z/\Z\), \(\bar a\mapsto a/p\), we regard forms over
    \(\F_p\) as exponent-\(p\) linking forms. The inclusion
    \(\cat{A}_{p,1}\hookrightarrow\cat{A}_{p}\) then induces an isomorphism
    \[
        \WH^{\epsilon}(\F_p)
        \xrightarrow{\ \cong\ }
        \WH^{\epsilon}(\cat{A}_{p}),
    \]
    where
    \[
        \WH^{\epsilon}(\F_{p}) =
        \begin{cases}
          \ZZ{2} \oplus \ZZ{2}, & \epsilon = 1 \text{ and } p \equiv 1 \pmod{4}, \\
          \ZZ{4}, & \epsilon = 1 \text{ and } p \equiv 3 \pmod{4}, \\
          0, & \epsilon = -1.
        \end{cases}
    \]
\end{corollary}
\begin{proof}
    The first pair of isomorphisms follows from the homogeneous decomposition and Theorem~\ref{thm:odd-prime-linking-equivalence}. Over \(\F_p\), split metabolic and hyperbolic forms agree because \(2\) is invertible.

    The assertion about ordinary Witt groups follows from \emph{Hermitian d\'evissage}, see~\cite[Corollary~6.9 and Theorem~6.10]{quebbemannQuadraticHermitianForms1979}, see also the proof of Corollary~\ref{cor:witt-group-decomposition}.
\end{proof}

\subsubsection{The case \texorpdfstring{\(p=2\)}{p=2}: Even Hermitian forms}
\label{sec:linking-forms-even-p2}

For the prime \(p=2\), the classification of linking forms is substantially more intricate because the symmetrization map is not an equivalence.
Here we restrict to the subcategory of \emph{even} forms, which can be treated by the reduction theorem. This is not a classification of all symmetric linking forms on \(2\)-groups: the full classification also contains the odd cyclic blocks \(A_s(n)\) and requires the characteristic and Gaussian-sum invariants of Kawauchi--Kojima~\cite{kawauchiAlgebraicClassificationLinking1980}.

\begin{definition}[Even linking forms]\label{def:even-linking-form}
    Let \(\epsilon\in\{1,-1\}\). An \(\epsilon\)-Hermitian linking form \((M, \LinkForm)\) on a \(2\)-primary group \(M\) is \emph{even} if there exists a bilinear form \(q \colon M \times M \to \mathbb{Q}/\mathbb{Z}\) such that \(\LinkForm(x,y) = q(x,y) + \epsilon q(y,x)\) for all \(x,y \in M\).
    If \(M\) is \((2,s)\)-homogeneous, this is equivalent to requiring
    \[
        \LinkForm(x,x)\in 2^{1-s}\Z/\Z
        \quad\text{for all }x\in M
    \]
    when \(\epsilon=1\), and to requiring \(\LinkForm(x,x)=0\) for all \(x\in M\) when \(\epsilon=-1\).
\end{definition}

For \(\epsilon\in\{1,-1\}\), let \(\Herm_{\mathrm{ev}}^{\epsilon}(\cat{A}_2)\) denote the full symmetric monoidal subgroupoid of \(\Herm^{\epsilon}(\cat{A}_2)\) consisting of even linking forms.

\begin{proposition}\label{prop:even-forms-Lmax-equivalence}
    For every \(\epsilon\in\{1,-1\}\), the symmetrization functor induces an equivalence of symmetric monoidal groupoids
    \[
        \Sym\colon
        \Quad^{\epsilon,\Lmax}(\cat{A}_2)
        \xrightarrow{\ \simeq\ }
        \Herm_{\mathrm{ev}}^{\epsilon}(\cat{A}_2).
    \]
\end{proposition}

Suppose \(M\cong(\Z/2^s\Z)^r\) and write \(R=\Z/2^s\Z\). If \(h\) is even and symmetric, transfer represents it by an invertible symmetric matrix \(B\in M_r(R)\) whose diagonal entries are even. Choose \(Q\in M_r(R)\) with \(B=Q+Q^{\mathsf T}\). When \(s\geq2\), the function
\[
    \bar q\colon M/2M\longrightarrow\F_2,
    \qquad
    \bar q(\bar x)=x^{\mathsf T}Qx\pmod 2,
\]
is independent of the choice of \(Q\). Its polar form is the nonsingular alternating form obtained by reducing \(B\) modulo \(2\). We define \(\Arf(h)\coloneq\Arf(\bar q)\).
If the chosen identification of \(M\) with \(R^r\) is changed by a matrix \(P\in GL_r(R)\), then the resulting reduced quadratic form is \(\bar q\circ\bar P\). Hence its Arf invariant is independent of the chosen identification and basis, so \(\Arf(h)\) is intrinsic to the isometry class of \(h\).

\begin{theorem}[Even homogeneous \(2\)-primary forms, {\cite{wallQuadraticFormsFinite1963a,kawauchiAlgebraicClassificationLinking1980}}]\label{thm:p2-linking-equivalence}
    Fix \(s \ge 1\) and \(\epsilon\in\{1,-1\}\), let \(\cat{A}_{2,s}\) be the category of \((2,s)\)-homogeneous finite abelian groups, and let \((M,h)\) be a nonsingular even \(\epsilon\)-Hermitian linking form in \(\cat{A}_{2,s}\).
    \begin{enumerate}
        \item If \(\epsilon=1\), then \(M\) has even rank. For \(s=1\), the isometry class of \((M,h)\) is determined by its rank. For \(s\geq2\), it is determined by its rank and \(\Arf(h)\in\F_2\).
        \item If \(\epsilon=-1\), then \(h\) is alternating and its isometry class is determined by the rank of \(M\), which is even.
    \end{enumerate}
\end{theorem}

\begin{proof}
    By Proposition~\ref{prop:even-forms-Lmax-equivalence}, it suffices to classify spaces in \(\Quad^{\epsilon, \Lmax}(\cat{A}_{2,s})\).
    \begin{enumerate}
        \item \textbf{Transfer:} Put \(C_s=\Z/2^s\Z\) and choose the symmetric reference linking form \(h_s(x,y)=xy/2^s\pmod\Z\). Its adjoint involution on \(R=\End(C_s)\cong\Z/2^s\Z\) is trivial, and the transferred maximal parameter is \(\Lmax(R,\epsilon)\). The Transfer Lemma therefore yields an equivalence with \(\Quad^{\epsilon, \Lmax}(\Proj(R))\).
        \item \textbf{Reduction:} The Reduction Theorem provides a bijection between the sets of isometry classes in \(\Quad^{\epsilon, \Lmax}(\Proj(R))\) and those in \(\Quad^{1, \bar{\Lambda}}(\mathbb{F}_2)\), where \(\bar{\Lambda} = \pi(\Lmax(R,\epsilon))\).
        \item \textbf{Form Parameters:} If \(\epsilon = 1\), then \(\Lmax(R,1) = \{0, 2^{s-1}\}\). Its image as a ring form parameter in \(\mathbb{F}_2\) is \(\{0\}\) if \(s \ge 2\) and \(\mathbb{F}_2\) if \(s=1\).
        For \(s=1\), the maximal parameter retains only the associated alternating bilinear form, so the rank is the only invariant. For \(s\ge2\), the zero ring parameter produces ordinary nonsingular quadratic forms over \(\F_2\), classified by their even dimension and Arf invariant.
        
        If \(\epsilon = -1\), then \(\Lmax(R,-1)=R\), yielding the maximal parameter over \(\mathbb{F}_2\). Thus the associated forms are alternating and are classified solely by their even rank.
    \end{enumerate}
\end{proof}

\begin{corollary}\label{cor:p2-invariants}
    For every \(s\ge1\), the isometry classes of even symmetric linking forms on \((2,s)\)-homogeneous groups are determined by their rank when \(s=1\), and by their rank and Arf invariant when \(s\ge2\). In terms of the Witt group, we have:
    \[ \WQ^{1, \Lmax}(\cat{A}_{2,s}) \cong 
    \begin{cases}
        0, & s = 1, \\
        \ZZ{2}, & s \ge 2.
    \end{cases}
    \]
    For \(\epsilon=-1\), one has \(\WQ^{-1,\Lmax}(\cat{A}_{2,s})=0\) for every \(s\ge1\).
\end{corollary}

\begin{theorem}[Even homogeneous blocks, {\cite{wallQuadraticFormsFinite1963a,kawauchiAlgebraicClassificationLinking1980}}]\label{thm:wall-indecomposables-p2}
    For every \(s\ge1\), each nonsingular even symmetric linking form on a \((2,s)\)-homogeneous group decomposes as an orthogonal direct sum of the following rank-two blocks:
    \begin{enumerate}
        \item \textbf{Type \(E_s^0\) (Hyperbolic Plane):} Defined on \((\Z/2^s\Z)^2\) and represented by the matrix
        \[ \begin{pmatrix} 0 & 2^{-s} \\ 2^{-s} & 0 \end{pmatrix}. \]
        For \(s\ge2\), its Arf invariant is \(0\).
        
        \item \textbf{Type \(E_s^1\) (Arf-one Plane):} Defined on \((\Z/2^s\Z)^2\) with Arf invariant \(1\). This type exists for \(s \ge 2\) and is represented by the matrix:
        \[ \begin{pmatrix} 2^{1-s} & 2^{-s} \\ 2^{-s} & 2^{1-s} \end{pmatrix}. \]
    \end{enumerate}
    For \(s=1\), every form of rank \(2r\) is isometric to \(rE_1^0\). For \(s\ge2\), a form of rank \(2r\) is isometric to \(rE_s^0\) when its Arf invariant is \(0\), and to \((r-1)E_s^0\perp E_s^1\) when its Arf invariant is \(1\). Equivalently, for \(s\ge2\),
    \[
        E_s^1\perp E_s^1\cong E_s^0\perp E_s^0.
    \]
    At \(s=1\), the same matrix formula would give \(E_1^0\), which is why there is no separate type \(E_1^1\).
\end{theorem}

\begin{remark}[Arf invariant via Gaussian sums]\label{rem:arf-gauss-sum-p2}
    For \(s\ge2\), let \((M,\LinkForm)\) be a nonsingular even symmetric linking form on a \((2,s)\)-homogeneous group, and let \(\bar q\colon M/2M\to\F_2\) be its reduced quadratic form constructed above.
    The Arf invariant \(\Arf(\LinkForm)=\Arf(\bar q)\) can be recovered from the Gaussian sum
    \[
        G(\bar q)
        =\sum_{\bar x\in M/2M}(-1)^{\bar q(\bar x)}
        =(-1)^{\Arf(\bar q)}\sqrt{|M/2M|}.
    \]
    This is a special case of the Gaussian-sum invariants introduced by Kawauchi--Kojima~\cite{kawauchiAlgebraicClassificationLinking1980}: for \(k=s-1\), their quadratic function \(q^{\mathrm{KK}}_{s-1}(\bar x)=2^{s-2}\LinkForm(x,x)=\bar q(\bar x)/2\in\Q/\Z\) yields \(GS_{s-1}(\LinkForm)=G(\bar q)\), and their \(\Z/8\Z\)-valued phase invariant satisfies \(\sigma_{s-1}(\LinkForm)=4\Arf(\bar q)\pmod 8\).
    For a general algebraic and topological treatment of Gauss sums of quadratic functions and their relation to the Arf invariant, see~\cite{taylorGaussSumsAlgebra2022}.
    We will use this Gaussian-sum characterization in Proposition~\ref{prop:identification-linking-form-even-p} to determine the Arf invariant of \(2\)-primary trace forms.
\end{remark}

\begin{remark}\label{rem:regular-p2-outlook}
    For the equivariant linking forms studied in this paper, the complications at the prime \(p=2\) do not arise on regular blocks; see Lemma~\ref{lemma:tate-cohomology-regular-decomposition} and Theorem~\ref{thm:classification-regular-general} (Section~\ref{sec:classification-regular}).
\end{remark}


%% file: content/representation-theory.tex
\section{The category of \texorpdfstring{\(\Z\)-torsion \(\Z[C_{m}]\)}{Z-torsion Z[Cm]}-modules}
\label{sec:representation-theory}

In this section, we study the abelian category \(\cat{C}_m\) of finite \(\Z[C_m]\)-modules, which models the homology \(H_1(\Sigma_m(K);\Z)\) of \(m\)-fold cyclic branched covers of knots.
We first decompose \(\cat{C}_m\) into \(p\)-primary subcategories and split each \(p\)-primary group ring into cyclotomic blocks, distinguishing the regular blocks from the singular blocks at \(\pm1\) (Subsections~\ref{sec:prim-decomp}--\ref{sec:regular-decomposition}).
We then classify simple objects and separable indecomposables, contrast this with the wild and tame nonseparable blocks, and compute the Grothendieck groups and their Tate cohomology in preparation for Section~\ref{sec:equivariant-linking-forms} (Subsection~\ref{sec:indec-simple-objects}).

\subsection{Primary decomposition}
\label{sec:prim-decomp}

We begin by setting up the \(p\)-adic group rings \(\Lambda(p,m)=\ZZZ{p}[C_m]\) and decomposing \(\cat{C}_m\) into \(p\)-primary components.
For \(m>1\), let \(C_{m}\) denote the cyclic group of order \(m\).
For a prime \(p\), let \(\Lambda(p,m) \coloneq \ZZZ{p}[C_{m}]\) be the group ring of \(C_{m}\) over the ring of \(p\)-adic integers.
For any \(s \geq 1\), we denote \(\Lambda_{s}(p,m) \coloneq \Lambda(p,m) / p^{s}\Lambda(p,m) \cong (\ZZ{p^{s}})[C_{m}]\).
Fixing a generator \(t \in C_{m}\), we identify:
\begin{equation}
    \label{eq:gp-ring-identification-quotient}
    \Lambda(p,m) \cong \ZZZ{p}[t]/(t^{m}-1) \quad \text{and} \quad \Lambda_{s}(p,m) \cong (\ZZ{p^{s}})[t]/(t^{m}-1).
\end{equation}
The ring \(\Lambda(p,m)\) admits an involution \(I\) defined by \(\bar{g} = g^{-1}\) for \(g \in C_{m}\), extending the identity on \(\ZZZ{p}\).
This involution descends to \(\Lambda_{s}(p,m)\) for any \(s \geq 1\).

Let \(\cat{C}_{m} \coloneq \TTors_{\Z}(\Z[C_{m}])\) be the category of finitely generated \(\Z\)-torsion \(\Z[C_{m}]\)-modules.
Objects are pairs \((M,t_{M})\), where \(M\) is a finite abelian group and \(t_{M}\) is an automorphism satisfying \(t_M^m=\id_M\).
Morphisms are \(t_{M}\)-equivariant homomorphisms.

Since any finite abelian group admits a unique primary decomposition, the category \(\cat{C}_{m}\) naturally splits into a direct sum of \(p\)-primary components:
\begin{equation}\label{eq:primary-decomposition-category}
    \cat{C}_{m} \cong \bigoplus_{p} \cat{C}_{m,p},
\end{equation}
where the full subcategory \(\cat{C}_{m,p}\) is identified with \(\TTors_{\ZZZ{p}}(\Lambda(p,m))\).
The category \(\cat C_m\) is abelian, and the endomorphism ring of every
object is finite. It is therefore an Artinian category.

\subsection{The regular decomposition}
\label{sec:regular-decomposition}

The structure of \(\cat{C}_{m,p}\) is governed by the factorization of \(t^m - 1\) in \(\ZZZ{p}[t]\).
This factorization separates the \emph{singular} blocks—where \(t\) acts unipotently up to sign, corresponding to the eigenvalues \(\pm1\)—from the \emph{regular} blocks, where \(t\pm1\) is invertible and the ring-theoretic involution behaves well.

\begin{definition}[Cyclotomic cosets]\label{def:cyclotomic-cosets}
    Let \(n \geq 1\) be coprime to the prime \(p\). Multiplication by \(p\) defines an action of the cyclic subgroup \(\langle p\bmod n\rangle\subseteq(\Z/n\Z)^\times\) on \(\Z/n\Z\); the orbits of this action are called the \emph{\(p\)-cyclotomic cosets modulo \(n\)}. We denote the orbit containing \(a \in \Z/n\Z\) by
    \[
        [a]_{n,p} \coloneq \{a p^k \bmod n \colon k \geq 0\},
    \]
    and the set of all such orbits by \(\mathcal{C}(n,p)\).
\end{definition}

By standard Galois theory over finite fields, the \(p\)-cyclotomic cosets \(\mathcal{C}(n,p)\) index the irreducible factors of \(t^n-1\) in \(\F_p[t]\). More precisely, after fixing a primitive \(n\)-th root of unity \(\xi \in \overline{\F}_p\), the polynomial
\[
    \bar{f}_{u}(t) \coloneq \prod_{a \in u} (t - \xi^a),
\]
where \(u \in \mathcal{C}(n,p)\), is irreducible over \(\F_p\), and
\[
    t^n-1 = \prod_{u \in \mathcal{C}(n,p)} \bar{f}_u(t).
\]

Write \(m=p^r g\), where \(\gcd(g,p)=1\). In \(\F_p[t]\), the Frobenius identity gives
\[
    t^m-1=(t^g-1)^{p^r}=\prod_{u\in\mathcal{C}(g,p)}\bar f_u(t)^{p^r}.
\]
The polynomials \(\bar f_u^{p^r}\), for \(u\in\mathcal C(g,p)\), are
pairwise coprime in \(\F_p[t]\). Since \(\ZZZ{p}\) is complete for the
\(p\)-adic topology, the factorization form of Hensel's lemma
\cite[Theorem~3.4.6]{gouveaPadicNumbers1997}, applied successively to
these factors, gives unique monic polynomials \(F_u\in\ZZZ{p}[t]\) such
that
\begin{equation}\label{eq:polynomial-factorization}
    t^{m}-1 = \prod_{u \in \mathcal{C}(g,p)} F_{u}(t),
\end{equation}
and \(F_{u}(t) \equiv \bar{f}_{u}(t)^{p^{r}} \pmod{p}\) for every
\(u\in\mathcal C(g,p)\). Moreover, the polynomials \(F_u\) are pairwise
comaximal.\footnote{Polynomials \(F,G\in\ZZZ{p}[t]\) are called
comaximal if \((F)+(G)=\ZZZ{p}[t]\), equivalently, if there are
\(A,B\in\ZZZ{p}[t]\) such that \(AF+BG=1\). Over \(\F_p[t]\), this is
equivalent to coprimeness. Over \(\ZZZ{p}[t]\), having no common nonunit
divisor is weaker: \(t\) and \(t+p\) have no such divisor, but
\((t,t+p)=(t,p)\ne\ZZZ{p}[t]\). The Chinese remainder theorem requires
comaximality. Here the resultant of
\(F_u\) and \(F_v\), for \(u\ne v\), reduces to the non-zero resultant
of the coprime polynomials \(\bar f_u^{p^r}\) and
\(\bar f_v^{p^r}\); it is therefore a unit in \(\ZZZ{p}\), and the
B\'ezout identity for the resultant gives the asserted comaximality.}

\begin{example}\label{ex:polynomial-decomposition-nonseparable-case}
    Let~\(m = 6\) and \(p=3\). Then \(g=2\), and the \(3\)-cyclotomic cosets modulo \(2\) are \(u_+\coloneq[0]_{2,3} = \{0\}\) and \(u_-\coloneq[1]_{2,3} = \{1\}\).
    Over~\(\Z\), the polynomial~\(t^{6}-1\) admits the following decomposition into irreducibles:
    \[t^{6}-1 = (t-1)(t+1)(t^{2}+t+1)(t^{2}-t+1).\]
    One checks easily that \(t^{2} \pm t + 1\) are irreducible in~\(\ZZZ{3}[t]\).
    However, observe that
    \begin{equation}
        \label{eq:congruences-cyclotomic-pol-nonseparable-case}
        t^{2} \pm t + 1 \equiv (t \mp 1)^{2} \pmod{3}.
    \end{equation}
    Consequently, the corresponding pairs \(t \mp 1\) and \(t^{2} \pm t + 1\) are not comaximal in~\(\ZZZ{3}[t]\).
    In the notation of Equation~\eqref{eq:polynomial-factorization}, the factors correspond to the cosets:
    \[F_{u_+}(t) = (t-1)(t^{2}+t+1), \quad F_{u_-}(t) = (t+1)(t^{2}-t+1).\]
\end{example}

The decomposition~\eqref{eq:polynomial-factorization} induces a decomposition of the group ring.
\begin{proposition}\label{prop:ring-decomposition}
    The ring \(\Lambda(p,m)\) decomposes as a product of finite local \(\ZZZ{p}\)-algebras indexed by cyclotomic cosets:
    \begin{equation}\label{eq:ring-decomposition}
        \Lambda(p,m) \cong \prod_{u \in \mathcal{C}(g,p)} \Lambda_{u}(p,m), \quad \text{where} \quad \Lambda_{u}(p,m) \cong \ZZZ{p}[t] / (F_{u}(t)).
    \end{equation}
\end{proposition}
\begin{proof}
    The product decomposition follows from the Chinese remainder theorem,
    since the polynomials \(F_u\) are pairwise comaximal. It remains to
    verify that each factor is local. Reduction modulo \(p\) gives
    \[
        \Lambda_u(p,m)/p\Lambda_u(p,m)
        \cong
        \F_p[t]/\bigl(\bar f_u(t)^{p^r}\bigr),
    \]
    and the ring on the right is local, with unique maximal ideal generated
    by the image of \(\bar f_u\). Since \(\Lambda_u(p,m)\) is finite, hence
    integral, over \(\ZZZ{p}\), every maximal ideal lies over
    \(p\ZZZ{p}\). Its maximal ideals therefore correspond to those of its
    reduction modulo~\(p\), proving that \(\Lambda_u(p,m)\) is local.
\end{proof}

\begin{corollary}\label{cor:separable-case-dvr}
    In the separable case (i.e., \(\gcd(m,p)=1\)), the ring \(\Lambda(p,m)\) is a product of discrete valuation rings.
    Specifically, each summand \(\Lambda_{u}(p,m)\) is the ring of integers of an unramified extension of the \(p\)-adic field~\(\QQQ{p}\).
\end{corollary}
\begin{proof}
    Suppose that \(p\nmid m\). Then \(r=0\), \(g=m\), and
    \[
        F_u(t)\equiv\bar f_u(t)\pmod p,
    \]
    where \(\bar f_u\) is irreducible over \(\F_p\). Since finite fields
    are perfect, \(\bar f_u\) is also separable. Applying
    \cite[Chapter~I, \S~6, Proposition~15 and
    Corollaries~1--2]{serreLocalFields1979} to the monic polynomial \(F_u\)
    shows that
    \[
        \Lambda_u(p,m)=\ZZZ{p}[t]/(F_u(t))
    \]
    is a discrete valuation ring with maximal ideal
    \(p\Lambda_u(p,m)\) and residue field
    \[
        \Lambda_u(p,m)/p\Lambda_u(p,m)
        \cong \F_p[t]/(\bar f_u(t)).
    \]
    Moreover, \(F_u\) is irreducible over \(\QQQ{p}\), and
    \(\Lambda_u(p,m)\) is the integral closure of \(\ZZZ{p}\) in
    \[
        K_u\coloneq\QQQ{p}[t]/(F_u(t)).
    \]
    The extension \(K_u/\QQQ{p}\) is unramified. Thus
    \(\Lambda_u(p,m)\) is the ring of integers of this unramified
    extension.
\end{proof}

For \(u\in\mathcal C(g,p)\), let \(e_u\in\Lambda(p,m)\) be the central
idempotent corresponding to the projection onto \(\Lambda_u(p,m)\), and
let \(\cat C_{m,p,u}\) be the full subcategory of modules \(M\) satisfying
\(e_uM=M\). The canonical decomposition \(M=\bigoplus_u e_uM\) gives
\[
    \cat C_{m,p}\cong
    \bigoplus_{u\in\mathcal C(g,p)}\cat C_{m,p,u}.
\]
We now group these components into ``regular'' and ``singular'' parts.

\begin{definition}\label{def:regular-decomposition-grouping}
    Let \(u_+\coloneq[0]_{g,p}=\{0\}\), the singleton cyclotomic coset corresponding to the root \(1\). If \(g\) is even, let \(u_-\coloneq[g/2]_{g,p}=\{g/2\}\), the singleton coset corresponding to the root \(-1\). Notice that \(g\) can be even only when \(p\) is odd. Define
    \[
        \mathcal I_{\mathrm{sing}}\coloneq
        \begin{cases}
            \{u_+\}, & g\text{ odd},\\
            \{u_+,u_-\}, & g\text{ even},
        \end{cases}
        \qquad
        \mathcal I_{\mathrm{reg}}\coloneq\mathcal C(g,p)\setminus\mathcal I_{\mathrm{sing}}.
    \]
    The \emph{singular} and \emph{regular} parts of the group ring are
    \[
        \Lambda_{\mathrm{sing}}(p,m)\coloneq
        \prod_{u\in\mathcal I_{\mathrm{sing}}}\Lambda_u(p,m),
        \qquad
        \Lambda_{\mathrm{reg}}(p,m)\coloneq
        \prod_{u\in\mathcal I_{\mathrm{reg}}}\Lambda_u(p,m).
    \]
    Thus the ring decomposition of Proposition~\ref{prop:ring-decomposition} groups as the canonical product decomposition
    \[
        \Lambda(p,m)\cong
        \Lambda_{\mathrm{sing}}(p,m)\times\Lambda_{\mathrm{reg}}(p,m).
    \]
    If \(g\) is even, then \(\Lambda_{\mathrm{sing}}(p,m)=\Lambda_{u_+}(p,m)\times\Lambda_{u_-}(p,m)\); if \(g\) is odd, it has only the factor \(\Lambda_{u_+}(p,m)\). In particular, when \(p=2\) and \(m\) is even, the characteristic-zero roots \(1\) and \(-1\) belong to the same local factor; when \(m\) is odd, \(-1\) is not a root of \(t^m-1\).
\end{definition}

For a cyclotomic coset \(u\in\mathcal C(g,p)\), set
\[
    -u\coloneq\{-a\bmod g\colon a\in u\}.
\]
This is again a \(p\)-cyclotomic coset. Since \(F_u(0)\) is a unit, the monic reciprocal polynomial
\[
    F_u^{\vee}(t)\coloneq F_u(0)^{-1}t^{\deg F_u}F_u(t^{-1})
\]
is defined over \(\ZZZ{p}\). It divides \(t^m-1\) and reduces modulo \(p\) to \(\bar f_{-u}^{p^r}\). The uniqueness in Hensel's lemma therefore gives \(F_u^{\vee}=F_{-u}\). Hence the involution \(I(t)=t^{-1}\) induces an isomorphism
\[
    I_u\colon\Lambda_u(p,m)\xrightarrow{\cong}\Lambda_{-u}(p,m).
\]
Consequently, a local factor is preserved precisely when \(u=-u\); otherwise the involution exchanges the factors indexed by \(u\) and \(-u\). Both \(\mathcal I_{\mathrm{sing}}\) and \(\mathcal I_{\mathrm{reg}}\) are closed under \(u\mapsto-u\), so the involution preserves the singular--regular product decomposition, although it need not preserve every regular local factor.
The following vanishing results are crucial for the classification.

\begin{lemma}\label{lemma:tate-cohomology-regular-decomposition}
    \begin{enumerate}
        \item If \(p\) is odd, \(\widehat{H}^*(I; \Lambda(p,m)) = 0\). In particular, the Tate cohomology of its singular and regular parts vanishes.
        \item If \(p=2\), \(\widehat{H}^*(I; \Lambda_{\mathrm{reg}}(2,m)) = 0\).
    \end{enumerate}
\end{lemma}
\begin{proof}
    If \(p\) is odd, \(2\) is invertible; set \(\mu = 1/2\).
    If \(p=2\), consider the regular part. For every \(u\in\mathcal I_{\mathrm{reg}}\), the image of \(t\) in the residue field of \(\Lambda_u(2,m)\) is not \(1\). Hence \(1-t\) (as well as \(1+t\), since \(1+t\equiv 1-t\pmod 2\)) is a unit in every regular local factor and therefore in \(\Lambda_{\mathrm{reg}}(2,m)\).
    Set \(\mu = (1-t)^{-1}\).
    Then \(\mu + \bar{\mu} = (1-t)^{-1} + (1-t^{-1})^{-1} = (1-t)^{-1} - t(1-t)^{-1} = 1\).
    By Lemma~\ref{lemma:Tate-cohomology-props}, the cohomology vanishes.
\end{proof}

\begin{lemma}\label{lemma:tate-cohomology-regular-units}
    For any \(p\) and \(m\), \(\widehat{H}^*(I; \Lambda_{\mathrm{reg}}(p,m)^{\bullet}) = 0\).
\end{lemma}
\begin{proof}
    Decompose \(\mathcal I_{\mathrm{reg}}\) into orbits under
    \(u\mapsto-u\). If an orbit has the form \(\{u,-u\}\), with
    \(u\ne-u\), then the involution exchanges the two corresponding
    factors. The group
    \[
        \Lambda_u(p,m)^\bullet\times\Lambda_{-u}(p,m)^\bullet
    \]
    is therefore an induced \(C_2\)-module, and its Tate cohomology
    vanishes.

    It remains to consider a regular coset \(u\) satisfying \(u=-u\). Put
    \[
        R\coloneq\Lambda_u(p,m),\qquad
        \mathfrak m\coloneq\operatorname{rad}(R),\qquad
        k\coloneq R/\mathfrak m.
    \]
    The involution preserves \(\mathfrak m\) and hence induces an
    involution on \(k\). This induced involution is nontrivial. Indeed,
    if it were trivial, then the image of \(t\) in \(k\) would satisfy
    \(t=t^{-1}\), so its irreducible polynomial \(\bar f_u\) would divide
    \(t^2-1\). The coset \(u\) would then be one of the singular cosets
    corresponding to \(1\) or \(-1\), contrary to the regularity of~\(u\).

    Let \(k_0=k^I\) be the fixed field of the involution.
    Thus \(k/k_0\) is a quadratic extension of finite fields.
    If \(\lvert k_0\rvert=q\), then \(\lvert k\rvert=q^2\) and the involution is \(x\mapsto x^q\). The norm
    \[
        N\colon k^\bullet\longrightarrow k_0^\bullet,
        \qquad N(x)=x\bar x=x^{q+1},
    \]
    is surjective: since \(k^\bullet\) is cyclic, its image has order
    \(q-1=\lvert k_0^\bullet\rvert\). Moreover, Hilbert's Theorem~90
    \cite[Chapter~X.1]{serreLocalFields1979} gives
    \[
        \ker N=\{x\in k^\bullet:x^{q+1}=1\}
        =\{x/\bar x:x\in k^\bullet\}.
    \]
    Thus norm surjectivity gives the vanishing of the even Tate cohomology
    of \(k^\bullet\), while Hilbert's Theorem~90 gives the vanishing of the
    odd Tate cohomology.

    Consider the group of principal units \(U_1=1+\mathfrak m\), and set
    \(U_j=1+\mathfrak m^j\) for \(j\ge1\). For every \(j\), the map
    \[
        U_j/U_{j+1}\longrightarrow
        \mathfrak m^j/\mathfrak m^{j+1},
        \qquad 1+x\longmapsto x,
    \]
    is an \(I\)-equivariant isomorphism of abelian groups. Put
    \(V_j\coloneq\mathfrak m^j/\mathfrak m^{j+1}\). Its \(R\)-module
    structure factors through~\(k\), so \(V_j\) is a \(k\)-vector space.
    If \(\sigma_j\) denotes the involution induced by~\(I\), then
    \[
        \sigma_j(av)=\bar a\,\sigma_j(v)
        \qquad(a\in k,\ v\in V_j);
    \]
    in this sense, \(\sigma_j\) is antilinear with respect to the
    involution of~\(k\).
    The trace \(k\to k_0\), \(a\mapsto a+\bar a\), is surjective, so
    choose \(\alpha\in k\) such that \(\alpha+\bar\alpha=1\). If
    \(v\in V_j\) satisfies \(\sigma_j(v)=v\), then
    \[
        v=(1+\sigma_j)(\alpha v);
    \]
    if \(\sigma_j(v)=-v\), then
    \[
        v=(1-\sigma_j)(\alpha v).
    \]
    Hence \(\widehat H^*(I;U_j/U_{j+1})=0\) for every \(j\). Successive
    use of the long exact sequence in Tate cohomology for
    \[
        1\longrightarrow U_{n-1}/U_n\longrightarrow U_1/U_n
        \longrightarrow U_1/U_{n-1}\longrightarrow1
    \]
    gives
    \[
        \widehat H^*(I;U_1/U_n)=0
    \]
    for every \(n\ge2\).

    We finally pass from these finite quotients to \(U_1\) using inverse
    limits. The ring \(R\) is finite free over \(\ZZZ{p}\), hence complete
    and separated for the \(p\)-adic topology. Moreover,
    \(pR\subseteq\mathfrak m\), while \(\mathfrak m/pR\) is generated by the image of \(\bar f_u(t)\) with \((\bar f_u(t))^{p^r}=0\) in \(R/pR\). Hence \(\mathfrak m^{p^r}\subseteq pR\), and the \(\mathfrak m\)-adic and \(p\)-adic topologies
    agree. Consequently, putting \(A_n=U_1/U_n\) for \(n\ge2\), we have
    \[
        U_1\cong\varprojlim_n A_n.
    \]
    Let \(T^\bullet(A_n)\) be the standard two-periodic Tate cochain
    complex computing \(\widehat H^*(I;A_n)\). The quotient maps
    \(A_{n+1}\twoheadrightarrow A_n\) induce maps of these complexes
    that are surjective in every degree. Thus the tower satisfies the
    degreewise Mittag--Leffler condition, and
    \[
        \varprojlim_n T^\bullet(A_n)\cong T^\bullet(U_1).
    \]
    Applying the cochain version of
    \cite[Theorem~3.5.8]{weibelIntroductionHomologicalAlgebra1994}
    gives, for every \(q\in\Z\), an exact sequence
    \[
        0\longrightarrow
        {\varprojlim}_n^1\widehat H^{q-1}(I;A_n)
        \longrightarrow\widehat H^q(I;U_1)
        \longrightarrow\varprojlim_n\widehat H^q(I;A_n)
        \longrightarrow0,
    \]
    where \({\varprojlim}^1\) denotes the first right derived functor
    of inverse limit. Both outer terms vanish because
    \(\widehat H^*(I;A_n)=0\) for every \(n\). Therefore
    \(\widehat H^*(I;U_1)=0\).

    Finally, reduction modulo \(\mathfrak m\) gives an exact sequence of
    \(I\)-modules
    \[
        1\longrightarrow U_1\longrightarrow R^\bullet
        \longrightarrow k^\bullet\longrightarrow1.
    \]
    Since the Tate cohomology of the two outer groups vanishes, the long
    exact sequence gives \(\widehat H^*(I;R^\bullet)=0\). Combining the
    fixed and exchanged orbits proves the assertion for
    \(\Lambda_{\mathrm{reg}}(p,m)^\bullet\).
\end{proof}

\begin{remark}\label{rem:unit-tate-cohomology-consequence}
    The vanishing of \(\widehat{H}^*(I; \Lambda_{\mathrm{reg}}(p,m)^\bullet)\) ensures that every norm-one unit in \(\Zparam(\Lambda_{\mathrm{reg}})\) is of the form \(u/\bar{u}\) (so all symmetry parameters reduce to \(1\) by scaling) and that the norm map onto invariant units is surjective. This ensures the isometric uniqueness of regular equivariant linking forms; see Theorem~\ref{thm:classification-regular-general}.
\end{remark}

\subsection{Classification and Grothendieck groups}
\label{sec:indec-simple-objects}

We have established that the category~\(\cat{C}_{m}\) is Artinian and admits a primary decomposition.
Furthermore, each primary component admits a block decomposition into subcategories \(\cat{C}_{m,p,u}\) determined by the cyclotomic cosets (Proposition~\ref{prop:ring-decomposition}).
Since every object has finite underlying abelian group, every object also has finite length; thus \(\cat C_m\) is a Jordan-H\"older category.
We now classify all simple objects and the indecomposable objects in the separable primary components.
We then explain why no comparable classification is available in general for the nonseparable components and record the resulting descriptions of the ordinary and split Grothendieck groups.

\subsubsection{Simple objects}
\label{sec:simple-objects}

The simple objects in the category \(\cat{C}_m\) are the foundational building blocks for the ordinary Grothendieck group \(K_0(\cat{C}_m)\).
Every simple object is annihilated by some prime \(p\) and is therefore a module over the group algebra \(\F_p[C_m]\).

\begin{proposition}\label{prop:simple-objects-Cm}
    Fix a prime~\(p\), and write \(m=p^r g\), where \(\gcd(g,p)=1\).
    The simple objects in \(\cat{C}_{m,p}\) are in one-to-one correspondence with the cosets \(u\in\mathcal C(g,p)\).
    More precisely, if \(\mathfrak m_{p,u}\) denotes the unique maximal ideal of \(\Lambda_u(p,m)\), the simple object belonging to~\(u\) is
    \[
        S_{p,u}
        \coloneq \Lambda_u(p,m)/\mathfrak m_{p,u}
        \cong \F_p[t]/(\bar f_u(t)).
    \]
\end{proposition}

\begin{proof}
    Let \(S\) be a non-zero simple object of \(\cat C_{m,p}\).
    The subgroup \(pS\) is a submodule of~\(S\).
    Since the underlying group of~\(S\) is a finite \(p\)-group, there is
    an integer \(n\) such that \(p^nS=0\). If \(pS=S\), iteration would
    give \(S=p^nS=0\), contrary to the choice of~\(S\).
    Hence \(pS=0\), and \(S\) is a simple module over
    \[
        \F_p[C_m]
        \cong \F_p[t]/(t^m-1)
        =\F_p[t]/\bigl((t^g-1)^{p^r}\bigr).
    \]
    Since this algebra is commutative, its simple modules are its residue fields.
    Its maximal ideals are indexed by the distinct irreducible factors \(\bar f_u\) of \(t^g-1\), and the corresponding residue field is \(\F_p[t]/(\bar f_u)\).
    Under the product decomposition in Proposition~\ref{prop:ring-decomposition}, this is precisely the residue field of the local factor \(\Lambda_u(p,m)\).
\end{proof}

\begin{remark}
    Equivalently, the \(p\)-Sylow subgroup \(C_{p^r}\subseteq C_m\) acts
    trivially on every simple object. Thus the simple objects of
    \(\cat C_{m,p}\) are precisely the inflations, along
    \(C_m\twoheadrightarrow C_g\), of the simple \(\F_p[C_g]\)-modules.
\end{remark}

\subsubsection{Separable case}
\label{sec:separable-case}

Fix an integer~\(m>1\) and a prime~\(p\) such that \(\gcd(m,p) = 1\).
Recall from Corollary~\ref{cor:separable-case-dvr} that the factors \(\Lambda_{u} \coloneq \Lambda_{u}(p,m)\) of the group ring are discrete valuation rings.
Crucially, because the extension is unramified, the uniformizer of each \(\Lambda_{u}\) is simply the prime~\(p\).

\begin{proposition}\label{prop:indecomposable-objects-separable}
    For every \(u\in\mathcal C(m,p)\) and \(n\geq1\), set
    \[
        M_{u,n}\coloneq \Lambda_u(p,m)/p^n\Lambda_u(p,m).
    \]
    The modules \(M_{u,n}\) form a complete and irredundant list of the indecomposable objects of \(\cat C_{m,p}\).
    Every object of \(\cat C_{m,p,u}\) is a finite direct sum of modules \(M_{u,n}\).
\end{proposition}

\begin{proof}
    An object of \(\cat C_{m,p,u}\) is a finitely generated torsion module over the DVR \(\Lambda_u(p,m)\), whose uniformizer is~\(p\).
    The structure theorem over a DVR therefore expresses it as a finite direct sum of modules \(\Lambda_u(p,m)/p^n\Lambda_u(p,m)\).
    Each such module is indecomposable because its endomorphism ring is the local ring \(\Lambda_u(p,m)/p^n\Lambda_u(p,m)\).
    The uniqueness assertion follows from the structure theorem, together with the block decomposition of \(\cat C_{m,p}\).
\end{proof}

\subsubsection{Nonseparable case}
\label{sec:non-separable-case}

In the nonseparable case, where \(p\mid m\), the rings \(\Lambda_u(p,m)\) are no longer DVRs and the preceding structure theorem does not apply.
Here the appropriate precise notion is \emph{finite-length wildness}.
Following Klingler and Levy~\cite{klinglerLevyLocalTameness2001,klinglerLevyLocalWildness2001}, a complete local commutative Noetherian ring~\(R\) with residue field~\(k\) is \emph{finite-length wild} if some full subcategory \(\cat W\) of the category of finite-length \(R\)-modules\footnote{An \(R\)-module \(M\) has finite length if it admits a finite composition series
\(0=M_0\subsetneq M_1\subsetneq\cdots\subsetneq M_n=M\)
whose successive quotients \(M_i/M_{i-1}\) are simple.
The number \(n\), independent of the chosen composition series by the
Jordan--H\"older theorem, is called the length of~\(M\).}
admits an additive representation equivalence
\[
    \Phi\colon\cat W\longrightarrow \mathrm{fdmod}\text{-}k\langle X,Y\rangle;
\]
that is, the functor is full and dense, and \(\Phi(M)\cong\Phi(N)\) if and only if \(M\cong N\).
A finite-dimensional \(k\langle X,Y\rangle\)-module is equivalently a pair of arbitrary square matrices, with no relation imposed between them, considered up to simultaneous similarity.
Thus finite-length wildness makes the classification problem at least as complicated as the arbitrary-pair matrix problem.
We say that an additive category is of \emph{finite-length wild
representation type} if it contains a full subcategory admitting such a
representation equivalence.

\begin{proposition}\label{prop:wild-representation-type}
    If \(p^2\mid m\), every block ring \(\Lambda_u(p,m)\) is finite-length wild.
    In particular, every block category \(\cat C_{m,p,u}\), and hence
    \(\cat C_{m,p}\), is of finite-length wild representation type.
\end{proposition}
The proof is given in Appendix~\ref{app:wild-blocks}.

\begin{proposition}[The tame nonseparable case]
    \label{prop:dedekind-like-squarefree-blocks}
    Suppose that \(m=pg\), where \(p\nmid g\).
    For every \(u\in\mathcal C(g,p)\), the block ring \(\Lambda_u(p,m)\) is a complete strictly split Dedekind-like ring.
    Consequently, its finitely generated (and in particular finite-length) modules admit the explicit tame classification of~\cite[Lemma~1.3 and Theorem~3.5]{klinglerLevyLocalTameness2001}.
\end{proposition}

The technical pullback description and proof are given in Appendix~\ref{app:tame-blocks}.

\begin{example}[Failure of finite representation type]
    Despite the tame classification in
    Proposition~\ref{prop:dedekind-like-squarefree-blocks}, the category of
    finite-length modules is not of finite representation type. Indeed, the
    modules \(\Z/p^n\Z\), for \(n\geq1\), with trivial \(C_m\)-action are
    pairwise non-isomorphic and indecomposable: their endomorphism rings
    are the local rings \(\Z/p^n\Z\).
\end{example}

\begin{example}[A non-homogeneous indecomposable]\label{ex:unipotent-part}
    Let \(K\) be a knot with Seifert matrix
    \[V =
    \begin{pmatrix}
      4 & 1 \\
      0 & 1 \\
    \end{pmatrix}.
    \]
    Let \(\Sigma_{6}(K)\) be the \(6\)-fold cyclic branched cover of \(K\).
    Denote the \(3\)-primary component of its first homology group by
    \(M\coloneq H_{1}(\Sigma_{6}(K))_{3}\).
    The calculation below shows that its underlying abelian group is not
    \((3,s)\)-homogeneous for any~\(s\):
    \[ H_{1}(\Sigma_{6}(K))_{3} \cong \Z/9\Z \oplus \Z/3\Z. \]
    Nevertheless, \(M\) is indecomposable as a module over~\(\Lambda(3,6)\).
\end{example}

\begin{lemma}\label{lemma:unipotent-module-dvr-quotient}
    Let~\(K\) be the knot from Example~\ref{ex:unipotent-part}.
    Let
    \[
        F\coloneq\QQQ{3}[u]/(4u^2-15u+15),
        \qquad
        \mathcal O_F\coloneq\ZZZ{3}[u]/(4u^2-15u+15),
    \]
    and let \(\pi\in\mathcal O_F\) be the image of~\(u\). There is an
    isomorphism of \(\Lambda(3,6)\)-modules
    \[
        M=H_1(\Sigma_6(K))_3\cong\mathcal O_F/(\pi^3),
    \]
    where the action on the right is induced by \(t\mapsto\pi-1\).
    Consequently, \(M\) is indecomposable, and its underlying abelian group
    is \(\Z/9\Z\oplus\Z/3\Z\).
\end{lemma}
\begin{proof}
    Work over the ring of \(3\)-adic integers, and put
    \(\mathcal R_3\coloneq\ZZZ{3}[t^{\pm1}]\).
    The \(3\)-adic Alexander module of \(K\) (where \(X(K) \coloneq S^3 \setminus \nu(K)\) is the knot exterior) has the presentation
    \[
        \mathcal A_{K,3}
        \coloneq H_1(X(K);\mathcal R_3)
        \cong \coker(tV-V^T)
        \cong \mathcal R_3/(\Delta_K(t)).
    \]
    Here the second isomorphism follows because the matrix \(tV-V^T\) has a unit entry, and
    \[
        \Delta_K(t)=\det(tV-V^T)=4t^2-7t+4.
    \]
    On writing \(u=t+1\), this becomes
    \begin{equation}\label{eq:Alexander-polynomial}
        \Delta_{K}(t) = 4(t+1)^{2} - 15(t+1) + 15.
    \end{equation}
    The polynomial \(4^{-1}(4u^2-15u+15)\) is monic and Eisenstein at~\(3\).
    It follows that
    \[
        F\coloneq\QQQ{3}[u]/(4u^2-15u+15)
    \]
    is a totally ramified quadratic extension, and its ring of integers is
    \[
        \mathcal O_F=\ZZZ{3}[u]/(4u^2-15u+15),
    \]
    with uniformizer \(\pi\) given by the image of~\(u\); see, for example,~\cite[Chapter~I, \S~6]{serreLocalFields1979}.
    Thus \(\mathcal A_{K,3}\cong\mathcal O_F\), with \(\pi=t+1\), and the normalized valuation satisfies \(v_\pi(3)=2\).

    Since \(\Delta_K\) and \(t^6-1\) are relatively prime over~\(\Q\), the cover \(\Sigma_6(K)\) is a rational homology sphere and
    \[
        M\cong H_1(\Sigma_6(K);\ZZZ{3}).
    \]
    The standard branched-cover presentation~\cite[Proposition~8.20(a)]{burdeKnots2003} gives
    \[
        H_1(\Sigma_6(K);\ZZZ{3})
        \cong \mathcal A_{K,3}/(t^6-1)\mathcal A_{K,3}.
    \]
    Since \(\Delta_K(1)=1\), multiplication by \(t-1\) is invertible on \(\mathcal A_{K,3}\).
    We may therefore replace \(t^6-1\) by
    \[
        \nu_6(t)\coloneq\frac{t^6-1}{t-1}
        =(t+1)(t^2+t+1)(t^2-t+1).
    \]
    In terms of \(\pi=t+1\), the middle factor is \(\pi^2-\pi+1\), hence a unit.
    For the last factor, Equation~\eqref{eq:Alexander-polynomial} gives the exact identity
    \[
        4(t^2-t+1)
        =4(\pi^2-3\pi+3)
        =3(\pi-1).
    \]
    Since both \(4\) and \(\pi-1\) are units, this factor has \(\pi\)-adic valuation~\(2\).
    It follows that \(v_\pi(\nu_6)=1+0+2=3\), and hence
    \begin{equation}\label{eq:unipotent-as-dvr-quotient}
        M\cong H_1(\Sigma_6(K);\ZZZ{3})
        \cong\mathcal O_F/(\pi^3).
    \end{equation}
    In particular, this group has \(3^3=27\) elements.

    Under this isomorphism, \(t\) acts as \(\pi-1\). Since
    \(\pi=t+1\), the action homomorphism
    \(\Lambda(3,6)\to\mathcal O_F/(\pi^3)\) is surjective. Thus \(M\) is a
    cyclic quotient of the commutative ring \(\Lambda(3,6)\), and
    \[
        \End_{\Lambda(3,6)}(M)\cong\mathcal O_F/(\pi^3).
    \]
    This endomorphism ring is local, so \(M\) is indecomposable.
    The group~\(M\) is annihilated by~\(9\), while the image of~\(1\) has
    order~\(9\) because \(v_\pi(3)=2<3\).
    Together with \(\lvert M\rvert=27\), this gives \(M\cong\Z/9\Z\oplus\Z/3\Z\) as an abelian group.
\end{proof}

\subsubsection{Grothendieck groups}
\label{sec:grothendieck-groups-Cm}

We now record explicit bases for the ordinary and split Grothendieck groups of \(\cat{C}_m\), together with the composition-multiplicity map between them.
For each prime~\(p\), put \(g_p\coloneq m/p^{v_p(m)}\), where \(v_p\) is the \(p\)-adic valuation.

\begin{proposition}\label{prop:grothendieck-groups-Cm}
    There are canonical isomorphisms
    \begin{align*}
        K_0(\cat C_m)
        &\cong
        \bigoplus_p\ \bigoplus_{u\in\mathcal C(g_p,p)}
        \Z\cdot[S_{p,u}],\\
        K_0^\oplus(\cat C_m)
        &\cong
        \bigoplus_p\ \bigoplus_{[N]\in\Ind(\cat C_{m,p})}
        \Z\cdot[N].
    \end{align*}
    On the class of an object \(N\in\cat C_{m,p}\), the natural quotient homomorphism is
    \[
        [N]\longmapsto
        \sum_{u\in\mathcal C(g_p,p)}[N:S_{p,u}]\,[S_{p,u}],
    \]
    where \([N:S_{p,u}]\) denotes the Jordan-H\"older multiplicity.
    If \(p\nmid m\), Proposition~\ref{prop:indecomposable-objects-separable} specializes the \(p\)-primary summand to
    \[
        K_0^\oplus(\cat C_{m,p})
        \cong
        \bigoplus_{u\in\mathcal C(m,p)}\ \bigoplus_{n\geq1}
        \Z\cdot[M_{u,n}],
    \]
    and \([M_{u,n}]\) maps to \(n[S_{p,u}]\).
\end{proposition}

\begin{proof}
    The category \(\cat C_m\) is Artinian and Jordan-H\"older, so Corollary~\ref{cor:Grothendieck-gps-nice-categories} identifies the canonical bases of its split and ordinary Grothendieck groups with, respectively, the indecomposable and simple isomorphism classes.
    The displayed direct sums follow from the primary decomposition and Proposition~\ref{prop:simple-objects-Cm}.
    The quotient homomorphism records the composition multiplicities.
    Finally, \(M_{u,n}\) has a filtration with \(n\) successive quotients isomorphic to \(S_{p,u}\), which proves the last assertion.
\end{proof}

Thus the split Grothendieck group is always free on the indecomposable isomorphism classes.
In a wild component these classes need not admit a manageable enumeration, but wildness is not the reason that the split group has infinite rank: the separable components already contain the pairwise non-isomorphic indecomposables \(M_{u,n}\) for all \(n\geq1\).

\begin{example}\label{ex:grothendieck-unipotent}
    Consider the indecomposable \(\Lambda(3,6)\)-module \(M=H_1(\Sigma_6(K))_3\) of Lemma~\ref{lemma:unipotent-module-dvr-quotient}.
    Its isomorphism class \([M]\) is a basis generator of \(K_0^\oplus(\cat C_6)\).

    Here \(g=2\), and the two simple objects of \(\cat C_{6,3}\) are \(S_{3,u_+}\) and \(S_{3,u_-}\), where \(u_+=[0]_{2,3}\) and \(u_-=[1]_{2,3}\); they are the trivial and sign representations, respectively.
    The module~\(M\) is supported on the factor
    \[
        \Lambda_{u_-}(3,6)
        \cong\ZZZ{3}[t]/\bigl((t+1)(t^2-t+1)\bigr),
    \]
    whose residue field is \(S_{3,u_-}\cong\F_3[t]/(t+1)\).
    The \(\pi\)-adic filtration gives a \(\Lambda(3,6)\)-stable composition series
    \[
        0\subset\pi^2M
        \subset\pi M
        \subset M.
    \]
    Each successive quotient is the residue field
    \(\mathcal O_F/(\pi)\cong\F_3\). Since \(t=\pi-1\), the generator~\(t\)
    acts by \(-1\) on every quotient. Thus all three quotients are
    isomorphic to \(S_{3,u_-}\).
    Consequently,
    \[
        [M]=3[S_{3,u_-}]
        \qquad\text{in }K_0(\cat C_6).
    \]
\end{example}

\subsubsection{Tate cohomology of the Grothendieck groups}

Finally, we compute the Tate cohomology groups \(\widehat H^i(\cat C_m)\) of the duality involution; in Section~\ref{sec:invariants-witt-group}, these groups will be identified with the ordinary Witt groups on regular blocks.
Recall that the duality on~\(\cat C_m\) is \(\ddual{M}=\Hom_{\Z}(M,\Q/\Z)\), with the \(C_m\)-action twisted by the involution \(t\mapsto t^{-1}\).

\begin{proposition}\label{prop:tate-cohomology-Grothendieck-Cm}
    For every \(j\in\Z\),
    \[
        \widehat H^{2j+1}(\cat C_m)=0,
        \qquad
        \widehat H^{2j}(\cat C_m)
        \cong
        \bigoplus_p
        \bigoplus_{\substack{u\in\mathcal C(g_p,p)\\u=-u}}
        \Z/2\Z\cdot[S_{p,u}].
    \]
    The same orbit-counting argument shows that \(\widehat H^{2j+1}_{\oplus}(\cat C_m)=0\), while \(\widehat H^{2j}_{\oplus}(\cat C_m)\) is free over~\(\Z/2\Z\) on the self-dual indecomposable isomorphism classes \([N]\), mapping to \((\operatorname{length}(N)\bmod 2)[S_{p,u}]\) in \(\widehat H^{2j}(\cat C_m)\).
\end{proposition}

\begin{proof}
    Duality preserves the \(p\)-primary decomposition and sends the block indexed by~\(u\) to the block indexed by~\(-u\).
    Since it is an exact contravariant equivalence, it preserves simple and indecomposable objects, giving \(\ddual{S_{p,u}}\cong S_{p,-u}\) and permuting the canonical bases of Proposition~\ref{prop:grothendieck-groups-Cm}.
    A two-element orbit spans a regular \(\Z[C_2]\)-module with vanishing Tate cohomology, whereas a fixed basis element contributes \(\Z/2\Z\) in even degrees and zero in odd degrees.
    Finally, a self-dual indecomposable~\(N\) is supported on a single fixed block~\(u=-u\) with all composition factors isomorphic to~\(S_{p,u}\), so Proposition~\ref{prop:grothendieck-groups-Cm} gives the image in \(\widehat H^{2j}(\cat C_m)\).
\end{proof}

Restricting the formula for \(\widehat H^{2j}(\cat C_m)\) to \(\mathcal I_{\mathrm{sing}}\) shows that the singular ordinary group in every even degree is \(\Z/2\Z\) when \(g_p\) is odd and \((\Z/2\Z)^2\) when \(g_p\) is even; all its odd groups vanish.


%% file: content/equivariant-linking-forms.tex
\section{Equivariant linking forms}
\label{sec:equivariant-linking-forms}

In this section, we apply the general theory of Hermitian categories to the specific category \(\cat{C}_{m}\) of finite \(\Z[C_{m}]\)-modules.
The resulting Hermitian forms are standard linking forms equipped with an isometric action of the cyclic group \(C_{m}\).

We first define equivariant linking forms and decompose them by primes and cyclotomic blocks into regular and singular parts (Subsections~\ref{sec:equivariant-linking-forms-defs}--\ref{sec:decomposition-ring-structure}).
We then establish when self-dual modules support nonsingular forms (Subsection~\ref{sec:existence-forms-separable}), classify forms up to isometry and identify their underlying ordinary linking-form invariants (Subsections~\ref{sec:classification-equivariant-linking}--\ref{sec:main-classification-theorem}), and compute the resulting hyperbolic and ordinary Witt groups (Subsection~\ref{sec:invariants-witt-group}).

\subsubsection*{Overview of the regular classification}
On the regular part of each \(p\)-primary subcategory \(\cat C_{m,p}\), the central element \(\mu\) with \(\mu+\bar\mu=1\) (Lemma~\ref{lemma:tate-cohomology-regular-decomposition}) identifies \(\epsilon\)-Hermitian forms with quadratic forms even at \(p=2\), allowing us to specialize the three-step strategy of Remark~\ref{rem:classification-strategy}:
\begin{enumerate}
    \item \emph{Duality orbits of indecomposables:} Every quadratic space decomposes orthogonally according to the duality orbits of indecomposable objects in \(\cat C_{m,p}\) (Theorem~\ref{thm:artinian-classification}).
    Indecomposable modules that are not self-dual occur in dual pairs with equal multiplicities and support a unique hyperbolic form.
    \item \emph{Transfer and reduction for self-dual types:} For each self-dual indecomposable module~\(P\), passing to \(\cat C_{m,p}^{\mathrm{reg}}/\Rad(\cat C_{m,p}^{\mathrm{reg}})\), constructing a reference form on its simple image, and applying the Reduction Theorem (Theorem~\ref{thm:reduction-thm}) reduces the classification on the \(P\)-isotypic component to forms over the finite residue division ring \(D_P=\End(P)/\Rad(\End(P))\).
    \item \emph{Classification over finite fields:} Because \(D_P\) is a finite field and the involution on the local block ring restricts nontrivially to its residue field, Hermitian forms over~\(D_P\) are classified solely by their dimension.
\end{enumerate}
Crucially, this orthogonal decomposition and reduction work uniformly without enumerating indecomposables, so regular rigidity holds even in the wild regime \(p^2\mid m\).

\begin{example}[A concrete cyclotomic block: \(m=3\), \(p=2\)]\label{ex:running-cyclotomic-block}
    To see the whole pipeline on a concrete topological example, take \(m=3\) and \(p=2\) (for instance, \(H_1(\Sigma_3(3_1);\Z)\cong\F_4\) for the trefoil knot~\(3_1\)).
    Over \(\ZZZ{2}[C_3]\), \(t^3-1=(t-1)(t^2+t+1)\) splits into the singular factor \(t-1\) and the regular cyclotomic block \(\Lambda_u(2,3)=\ZZZ{2}[t]/(t^2+t+1)\), which is fixed by \(t\mapsto t^{-1}\).
    The simple regular module \(S=\F_2[t]/(t^2+t+1)\cong\F_4\) is self-dual (\(S\cong\ddual S\)), and its residue field \(k_u=\F_4\) carries the nontrivial Frobenius involution \(\bar x=x^2\).
    By Theorem~\ref{thm:classification-regular-general}, \(S\) supports a unique equivariant \(1\)-linking form up to isometry, namely \(\ell(x,y)=\frac{1}{2}\operatorname{Tr}_{\F_4/\F_2}(x\bar y)\in\Q/\Z\) (which is automatically even, as \(\operatorname{Tr}_{\F_4/\F_2}(x^3)=0\) for \(x\ne0\)).
    In the ordinary Witt group \(\WH^1(\cat C_3)\), \([(S,\ell)]\) represents the generator \(1\in\Z/2\Z\) of the \(S\)-summand (Corollary~\ref{cor:witt-group-decomposition}), so \(S^{\oplus r}\) is metabolic if and only if \(r\) is even (Lemma~\ref{lemma:witt-trivial-implies-metabolic}).
\end{example}

\subsection{Definitions and basic properties}
\label{sec:equivariant-linking-forms-defs}

In this subsection, we translate the categorical definition of Hermitian spaces into explicit equivariant linking forms on finite \(\Z[C_m]\)-modules and show that they decompose prime by prime.
Let \(\cat{C}_{m} = \TTors_{\Z}(\Z[C_{m}])\) be the category defined in Section~\ref{sec:prim-decomp}, equipped with the duality functor \(\ddual{M} = \Hom_{\Z}(M, \Q/\Z)\) and the standard involution on the group ring \(\Z[C_m]\) given by \(\bar{t} = t^{-1}\), for \(t \in C_{m}\).

\begin{definition}\label{def:equivariant-linking-form}
    Fix \(\epsilon = \pm 1 \in \Z\).
    An \emph{equivariant \(\epsilon\)-linking form} is an object of the Hermitian category \(\Herm^{\epsilon}(\cat{C}_{m})\).
    Explicitly, it corresponds to a triple \((M, t_{M}, \LinkForm)\), where:
    \begin{enumerate}
        \item \((M, t_{M})\) is an object of \(\cat{C}_{m}\), i.e., a finite abelian group equipped with an automorphism \(t_{M}\) satisfying \(t_M^m=\id_M\);
        \item \(\LinkForm \colon M \times M \to \Q/\Z\) is a biadditive pairing whose adjoint \(M\to\ddual M\) is an isomorphism.
    \end{enumerate}
    The sesquilinearity and Hermitian symmetry conditions translate to:
    \begin{equation}\label{eq:equivariant-form-conditions}
        \LinkForm(t_{M}x, t_{M}y) = \LinkForm(x,y) \quad \text{and} \quad \LinkForm(y,x) = \epsilon \cdot \LinkForm(x,y),
    \end{equation}
    for all \(x,y \in M\).
\end{definition}

\begin{remark}\label{rem:deviation-from-categorical-def}
    Observe that Definition~\ref{def:equivariant-linking-form} is a specialization of abstract Hermitian spaces (Section~\ref{sec:Hermitian-forms}) to the category \(\cat{C}_m\).
    In this setting, the duality functor is \(\ddual{M} = \Hom_{\Z}(M, \Q/\Z)\), with \(\Z[C_m]\)-module structure
    \[
        (a\varphi)(y)=\varphi(\bar a y).
    \]
    The condition \(h(t_M x, t_M y) = h(x,y)\) ensures that the adjoint map \(h \colon M \to \ddual{M}\) is a \(\Z[C_m]\)-linear homomorphism.
    The symmetry condition \(h(y,x) = \epsilon \cdot h(x,y)\) corresponds to the categorical identity \(h = \epsilon \ddual{h}\); note that we omit the conjugation on the right-hand side because the involution on the target \(\Q/\Z\) is trivial.
\end{remark}

The classification of these forms begins with the primary decomposition of the underlying modules.
Recall from Section~\ref{sec:prim-decomp} that the category \(\cat{C}_{m}\) decomposes into a direct sum of subcategories \(\cat{C}_{m,p}\) consisting of \(p\)-primary modules.
This decomposition extends naturally to Hermitian and quadratic forms.

\begin{corollary}\label{cor:primary-decomposition-hermitian-quadratic-categories}
    Fix \(\epsilon = \pm 1\).
    The category~\(\Herm^{\epsilon}(\cat{C}_{m})\) admits a decomposition
    \[\Herm^{\epsilon}(\cat{C}_{m}) \cong \bigoplus_{p} \Herm^{\epsilon}(\cat{C}_{m,p}).\]
    Similarly, for any \(\epsilon\)-form parameter \(\Lambda\) on~\(\cat{C}_{m}\) with restrictions \(\Lambda_p\) to~\(\cat{C}_{m,p}\), the quadratic category \(\Quad^{\epsilon,\Lambda}(\cat{C}_{m})\) decomposes as
    \[\Quad^{\epsilon,\Lambda}(\cat{C}_{m}) \cong \bigoplus_{p} \Quad^{\epsilon,\Lambda_p}(\cat{C}_{m,p}).\]
\end{corollary}
\begin{proof}
    Let \((M,t) \in \cat{C}_{m}\). By the primary decomposition (Section~\ref{sec:prim-decomp}), we have a decomposition \((M,t) \cong \bigoplus_{p} (M_{p},t_{p})\).
    Recall that the duality functor is defined by \(\ddual{M} = \Hom_{\Z}(M, \Q/\Z)\).
    Since \(\Q/\Z \cong \bigoplus_{p} \QQQ{p}/\ZZZ{p}\) (where \(\QQQ{p}\) is the field of \(p\)-adic numbers), or simply by observing that maps between finite abelian groups of coprime order are zero, we have
    \[ \ddual{\left(\bigoplus_{p} M_{p}\right)} \cong \bigoplus_{p} \ddual{M_{p}}. \]
    Furthermore, for distinct primes \(p\) and \(q\), \(\Hom_{\cat{C}_{m}}((M_{p},t_{p}), \ddual{(M_{q},t_{q})}) = 0\).
    Consequently, the group of sesquilinear forms decomposes as
    \[ \Hom_{\cat{C}_{m}}(M, \ddual{M}) \cong \bigoplus_{p} \Hom_{\cat{C}_{m}}(M_{p}, \ddual{M_{p}}), \]
    where only finitely many summands are non-zero.
    This implies that any sesquilinear form \(h\) on \(M\) decomposes uniquely into a sum of forms \(h = \sum_{p} h_{p}\), where \(h_{p}\) is a form on \(M_{p}\).
    The condition that \(h\) is \(\epsilon\)-Hermitian (\(h = \epsilon \ddual{h}\)) holds if and only if \(h_{p} = \epsilon \ddual{h_{p}}\) for all primes \(p\), noting that the action of \(\epsilon\) preserves the primary components.
    Thus, an object in \(\Herm^{\epsilon}(\cat{C}_{m})\) corresponds uniquely to a collection of objects in \(\Herm^{\epsilon}(\cat{C}_{m,p})\), proving the first isomorphism.

    For the quadratic case, let \(\Lambda_p\) denote the restriction of \(\Lambda\) to \(\cat C_{m,p}\). If \(i_p\colon M_p\to M\) and \(r_p\colon M\to M_p\) are the canonical inclusion and projection, the pullback axiom for a form parameter gives
    \[
        \Lambda(M)=\bigoplus_p \ddual{r_p}\,\Lambda_p(M_p)\,r_p.
    \]
    Indeed, pullback along the maps \(i_p\) extracts the diagonal components of an element of \(\Lambda(M)\), while pullback along the maps \(r_p\) supplies the reverse inclusion.
    Hence both \(\Hom(M,\ddual M)\) and its subgroup \(\Lambda(M)\) split prime by prime.
    It follows that
    \[ \Quad^{\epsilon,\Lambda}(\cat{C}_{m}) \cong \bigoplus_{p} \Quad^{\epsilon,\Lambda_p}(\cat{C}_{m,p}). \]
\end{proof}

\subsection{Decomposition via the ring structure}
\label{sec:decomposition-ring-structure}

We next refine each \(p\)-primary category using the block decomposition of \(\Lambda(p,m)\), splitting equivariant linking forms into hyperbolic two-coset orbits, symmetric regular blocks, and singular blocks.

Fix a prime \(p\).
The structure of the Hermitian category \(\Herm^{\epsilon}(\cat{C}_{m,p})\) is governed by the ring-theoretic decomposition of \(\Lambda(p,m)\) established in Proposition~\ref{prop:ring-decomposition}.
Recall that
\[ \Lambda(p,m) \cong \prod_{u \in \mathcal{C}(g,p)} \Lambda_{u}(p,m), \]
where \(\mathcal{C}(g,p)\) is the set of \(p\)-cyclotomic cosets modulo \(g\) (where \(m=p^r g\) and \(\gcd(g,p)=1\)).
The involution \(I\) on \(\Lambda(p,m)\), defined by \(t \mapsto t^{-1}\), permutes these factors.
Specifically, \(I\) induces the involution
\[
    u\longmapsto -u\coloneq\{-a\bmod g\colon a\in u\}
\]
on \(\mathcal{C}(g,p)\).
For every \(u \in \mathcal{C}(g,p)\), the involution~\(I\) yields an isomorphism of rings
\[ I \colon \Lambda_{u}(p,m) \xrightarrow{\cong} \Lambda_{-u}(p,m). \]
(If \(u=-u\), this is an involution on \(\Lambda_{u}(p,m)\); if \(u \neq -u\), it exchanges the two factors.)

This action on the index set \(\mathcal{C}(g,p)\) determines the decomposition of the module category \(\cat{C}_{m,p}\) into Hermitian subcategories.
We partition the set \(\mathcal{C}(g,p)\) into orbits under the action \(u \mapsto -u\).
There are two types of orbits:
\begin{enumerate}
    \item \textbf{Symmetric (Type 1):} Orbits with a single element \(\{u\}\), where \(u = -u\). The ring \(\Lambda_{u}(p,m)\) carries an induced involution.
    \item \textbf{Non-symmetric (Type 2):} Orbits with two elements \(\{u, -u\}\) with \(u \neq -u\). The involution exchanges the rings \(\Lambda_{u}(p,m)\) and \(\Lambda_{-u}(p,m)\).
\end{enumerate}

For such an orbit \(\mathcal O\), write
\[
    \cat C_{\mathcal O}\coloneq
    \bigoplus_{u\in\mathcal O}\cat C_{m,p,u}.
\]

\begin{proposition}\label{prop:hermitian-ring-decomposition}
    The category of equivariant linking forms decomposes as
    \[ \Herm^{\epsilon}(\cat{C}_{m,p}) \cong \bigoplus_{\mathcal{O}} \Herm^{\epsilon}(\cat{C}_{\mathcal{O}}), \]
    where the sum runs over the orbits \(\mathcal{O}\) of the involution on \(\mathcal{C}(g,p)\).
    \begin{enumerate}
        \item If \(\mathcal{O} = \{u\}\) is symmetric, then \(\Herm^{\epsilon}(\cat{C}_{\mathcal{O}}) = \Herm^{\epsilon}(\cat{C}_{m,p,u})\), where \(\cat{C}_{m,p,u}\) is the category of torsion modules over the ring with involution \(\Lambda_{u}(p,m)\).
        \item If \(\mathcal{O} = \{u, -u\}\) is non-symmetric, then
        \[ \Herm^{\epsilon}(\cat{C}_{\mathcal{O}}) \cong \Herm^{\epsilon}(\cat{C}_{m,p,u} \times \cat{C}_{m,p,-u}). \]
        In this case, every object is hyperbolic, so \(\hypWH^{\epsilon}(\cat{C}_{\mathcal{O}}) = \WH^{\epsilon}(\cat{C}_{\mathcal{O}}) = 0\).
    \end{enumerate}
\end{proposition}
\begin{proof}
    The decomposition follows from the orthogonality of the idempotents generating the rings \(\Lambda_{u}(p,m)\).
    For the non-symmetric case, let \(R = \Lambda_{u}(p,m)\). The product ring \(R \times R^{\op}\) has the exchange involution \((x,y) \mapsto (y,x)\).
    A module over this ring is a pair \((M, N)\), where \(M\) is a left \(R\)-module and \(N\) is a left \(R^{\op}\)-module, equivalently a right \(R\)-module. In the present situation \(R\) is commutative, so left and right \(R\)-modules may be identified.
    A Hermitian form on \((M,N)\) defines a nonsingular pairing \(M \times N \to \Q/\Z\) identifying \(N \cong \ddual{M}\).
    Thus, every Hermitian object is isomorphic to the hyperbolic form \(\Hyp(M)\) on \(M \oplus \ddual{M}\), which represents zero in the Witt group (see Section~\ref{sec:Hermitian-forms}).
\end{proof}

We can now refine this decomposition using the regular decomposition of the ring defined in Definition~\ref{def:regular-decomposition-grouping}.
Recall that \(u_+=[0]_{g,p}\) is the coset corresponding to the root \(1\), and, when \(g\) is even, \(u_-=[g/2]_{g,p}\) is the coset corresponding to the root \(-1\). Thus
\[
    \mathcal I_{\mathrm{sing}}=
    \begin{cases}
        \{u_+\},&g\text{ odd},\\
        \{u_+,u_-\},&g\text{ even},
    \end{cases}
    \qquad
    \mathcal I_{\mathrm{reg}}=\mathcal C(g,p)\setminus\mathcal I_{\mathrm{sing}}.
\]
Both sets are invariant under \(u\mapsto-u\). Indeed, \(-u_+=u_+\) and, when it is defined, \(-u_-=u_-\), so the singular set consists of symmetric orbits.
Because the regular set is the complement of the singular set, it must also be a union of orbits.

\begin{definition}\label{def:singular-regular-subcategories}
    The \emph{singular subcategory} \(\cat{C}_{m,p}^{\mathrm{sing}}\) and the \emph{regular subcategory} \(\cat{C}_{m,p}^{\mathrm{reg}}\) are defined as the direct sum of the components associated with the corresponding cosets:
    \[ \cat{C}_{m,p}^{\mathrm{sing}} \coloneq \bigoplus_{u \in \mathcal{I}_{\mathrm{sing}}} \cat{C}_{m,p,u} \quad \text{and} \quad \cat{C}_{m,p}^{\mathrm{reg}} \coloneq \bigoplus_{u \in \mathcal{I}_{\mathrm{reg}}} \cat{C}_{m,p,u}. \]
    By Proposition~\ref{prop:ring-decomposition}, there is a canonical decomposition \(\cat{C}_{m,p} \cong \cat{C}_{m,p}^{\mathrm{sing}} \oplus \cat{C}_{m,p}^{\mathrm{reg}}\).
\end{definition}

Since the involution preserves these subcategories, the decomposition is orthogonal with respect to the duality.
We define the \emph{singular} and \emph{regular} polynomials by:
\begin{equation}\label{eq:singular-regular-polynomials}
    F_{\mathrm{sing}}(t) \coloneq \prod_{u \in \mathcal{I}_{\mathrm{sing}}} F_{u}(t), \quad \text{and} \quad F_{\mathrm{reg}}(t) \coloneq \prod_{u \in \mathcal{I}_{\mathrm{reg}}} F_{u}(t).
\end{equation}
By the canonical factorization~\eqref{eq:polynomial-factorization}, these polynomials are monic and comaximal in \(\ZZZ{p}[t]\), and satisfy \(t^m - 1 = F_{\mathrm{sing}}(t) F_{\mathrm{reg}}(t)\).
A module \(M \in \cat{C}_{m,p}\) lies in the regular (resp. singular) subcategory if and only if it is annihilated by \(F_{\mathrm{reg}}(t)\) (resp. \(F_{\mathrm{sing}}(t)\)).

\begin{corollary}\label{cor:hermitian-regular-decomposition}
    The category of equivariant linking forms admits a \emph{regular decomposition}:
    \[ \Herm^{\epsilon}(\cat{C}_{m,p}) \cong \Herm^{\epsilon}(\cat{C}_{m,p}^{\mathrm{sing}}) \oplus \Herm^{\epsilon}(\cat{C}_{m,p}^{\mathrm{reg}}). \]
    The regular part \(\Herm^{\epsilon}(\cat{C}_{m,p}^{\mathrm{reg}})\) corresponds to the subcategory of modules annihilated by the regular polynomial \(F_{\mathrm{reg}}(t)\).
\end{corollary}

For any symmetric factor \(u \in \mathcal{I}_{\mathrm{reg}}\), the induced involution on the residue field of \(\Lambda_{u}(p,m)\) is nontrivial. Indeed, a fixed image of \(t\) would satisfy \(t=t^{-1}\), and hence \(t^2=1\), forcing \(u\) to be one of the singular cosets. This is also proved in Lemma~\ref{lemma:tate-cohomology-regular-units}.
This property is crucial for the classification of forms in the regular case.

\subsection{Existence of Hermitian linking forms}
\label{sec:existence-forms-separable}

To apply the classification and Witt-group machinery, we must determine when a self-dual module in \(\cat C_{m,p}\) supports a nonsingular equivariant \(\epsilon\)-linking form.
This question splits cleanly along the regular--singular decomposition of Corollary~\ref{cor:hermitian-regular-decomposition}: on regular blocks, self-duality is both necessary and sufficient for either symmetry (Proposition~\ref{prop:existence-regular-general}), whereas on singular blocks self-duality need not suffice for a prescribed symmetry (Example~\ref{ex:self-dual-no-symmetric-form}), though at odd primes at least one symmetry always exists (Proposition~\ref{prop:existence-singular-odd}).

\subsubsection{Regular modules}
\label{sec:existence-equiv-linking-forms-regular-modules}

In the separable case (\(p\nmid m\)), every self-dual indecomposable module admits an explicit \(1\)-Hermitian trace form.
Recall from Section~\ref{sec:separable-case} that any indecomposable object \(M\) in \(\cat{C}_{m,p}\), for \(p \nmid m\), is isomorphic to a quotient
\[
    \mathcal O_u/p^k\mathcal O_u,
    \qquad \mathcal O_u\coloneq\Lambda_u(p,m),
\]
where \(\mathcal O_u\) is the ring of integers in a finite unramified extension of \(\QQQ{p}\).
Put \(S=\mathcal O_u/p^k\mathcal O_u\) and \(R=\ZZZ{p}/p^k\ZZZ{p}\cong\Z/p^k\Z\).
Then \(S\) is a finite \(R\)-algebra.

\begin{proposition}\label{prop:separable-trace-form}
    Every self-dual and indecomposable object in the separable category \(\cat{C}_{m,p}\) admits a nonsingular \(1\)-Hermitian linking form.
\end{proposition}
\begin{proof}
    Let \(M\) be self-dual and indecomposable, and identify it with \(S\).
    Self-duality forces \(u=-u\), since duality carries the factor indexed by \(u\) to the factor indexed by \(-u\).
    Hence the involution \(t\mapsto t^{-1}\) restricts to \(\mathcal O_u\) and descends to~\(S\).

    Since \(\mathcal O_u/\ZZZ{p}\) is unramified, \(S\) is finite \'etale over~\(R\), so its trace pairing
    \[ T \colon S \times S \to R, \quad T(x,y) = \tr_{S/R}(xy) \]
    is perfect and induces an isomorphism \(S \xrightarrow{\cong} \Hom_R(S,R)\)~\cite{januszSeparableAlgebras1966}.

    Define a pairing \(h \colon S \times S \to \Q/\Z\) by
    \[ h(x,y) \coloneq \frac{1}{p^{k}} \tr_{S/R}(x \cdot \bar{y}). \]
    Here the notation means that the value in \(R\cong\Z/p^k\Z\) is sent to \(\Q/\Z\) by \(a\mapsto a/p^k\).
    The map \(h\) is sesquilinear with respect to the involution.
    Furthermore, the chosen embedding \(R\hookrightarrow\Q/\Z\) identifies \(\Hom_R(S,R)\) with \(\Hom_{\Z}(S,\Q/\Z)\), so non-singularity of~\(T\) implies non-singularity of~\(h\).
    Finally, since the involution is an \(R\)-algebra automorphism of \(S\), it preserves the trace.
    Consequently,
    \[ h(y,x) = \frac{1}{p^k} \tr_{S/R}(y \bar{x}) = \frac{1}{p^k} \tr_{S/R}(\overline{y \bar{x}}) = \frac{1}{p^k} \tr_{S/R}(x\bar y) = h(x,y). \]
    Thus, \((M, h)\) is a nonsingular \(1\)-Hermitian linking form.
\end{proof}

When \(p\mid m\), the group ring \(\Lambda(p,m)\) has wild blocks for \(p^2\mid m\) and tame Dedekind-like blocks for \(p\mid m\), \(p^2\nmid m\) (Section~\ref{sec:non-separable-case}), so modules no longer admit a uniform cyclic presentation.
On the regular subcategory, however, Lemma~\ref{lemma:tate-cohomology-regular-decomposition} supplies an element \(\mu\) with \(\mu+\bar\mu=1\), which allows us to reduce modulo the Jacobson radical to semisimple modules over finite fields with nontrivial involution, construct forms there, and lift them back.
This yields general existence on regular modules for both symmetries \(\epsilon=\pm1\) and all~\(m>1\).

\begin{proposition}[Existence on regular modules]\label{prop:existence-regular-general}
    Fix \(\epsilon\in\{1,-1\}\), a prime \(p\), and an integer \(m>1\).
    A regular object \(M\in\cat C_{m,p}^{\mathrm{reg}}\) admits a nonsingular equivariant \(\epsilon\)-linking form if and only if \(M\cong\ddual M\).
\end{proposition}

\begin{proof}
    Necessity of self-duality follows from the adjoint isomorphism of a nonsingular form.
    If \(\cat C_{m,p}^{\mathrm{reg}}=0\), there is nothing more to prove.
    Otherwise put \(\cat C=\cat C_{m,p}^{\mathrm{reg}}\) and \(\overline{\cat C}=\cat C/\Rad(\cat C)\).
    The category \(\cat C\) is Artinian and Krull--Schmidt, its radical ideal is invariant under duality, and its endomorphism rings are finite; in particular, they are complete for the radical filtration.

    By Lemma~\ref{lemma:tate-cohomology-regular-decomposition}, the regular coefficient ring contains an element \(\mu\) satisfying \(\mu+\bar\mu=1\).
    Lemma~\ref{lemma:symmetrization-homomorphism} therefore identifies \(\epsilon\)-Hermitian spaces with quadratic spaces for the unique \(\epsilon\)-form parameter, both in \(\cat C\) and in \(\overline{\cat C}\).
    The Reduction Theorem~\ref{thm:reduction-thm}, applied to the invariant ideal \(\Rad(\cat C)\), consequently lifts nonsingular \(\epsilon\)-Hermitian forms from \(\overline{\cat C}\) to \(\cat C\).
    Thus it suffices to construct a nonsingular \(\epsilon\)-Hermitian form on the image \(\overline M\) of \(M\) in the semisimple category \(\overline{\cat C}\).

    Since \(M\cong\ddual M\), we have \(\overline M\cong\ddual{\overline M}\), so \(\overline M\) decomposes into a direct sum of two-element duality orbits \(S^{\oplus r}\oplus(\ddual S)^{\oplus r}\) and duality-fixed simple summands \(S^{\oplus r}\) with \(S\cong\ddual S\).
    Each two-element orbit summand \(S^{\oplus r}\oplus(\ddual S)^{\oplus r}\) supports the hyperbolic form \(\Hyp(S^{\oplus r})\).
    For a duality-fixed simple object \(S\cong\ddual S\), let \(P\) be an indecomposable lift in \(\cat C\) and put
    \[
        E=\End_{\cat C}(P),
        \qquad
        D=E/\Rad(E)\cong\End_{\overline{\cat C}}(S).
    \]
    The support of \(P\) is a symmetric regular coset~\(u\).
    Write \(R_u=\Lambda_u(p,m)\), let \(\mathfrak m_u\) be its maximal ideal, and put \(k_u=R_u/\mathfrak m_u\).
    The ring \(E\) is local: if an element of \(\mathfrak m_u\) acted invertibly on~\(P\), Nakayama's lemma would give \(P=0\), so the image of \(\mathfrak m_u\) lies in \(\Rad(E)\), whereas every element outside \(\mathfrak m_u\) is a unit of~\(R_u\) and acts invertibly.
    Since \(P\ne0\), the induced ring homomorphism \(R_u\to D\) is nonzero (it sends \(1\) to \(1\in D\)), and because \(\mathfrak m_u\) is maximal in \(R_u\) and maps to \(0\in D\), its kernel is exactly~\(\mathfrak m_u\).
    Since scalar endomorphisms are central, this yields a central field embedding \(k_u=R_u/\mathfrak m_u\hookrightarrow D\).

    Since \(S\cong\ddual S\), the \(k_u\)-vector space \(H=\Hom_{\overline{\cat C}}(S,\ddual S)\) is non-zero.
    Define the semilinear involution
    \[
        T_\epsilon(q)=\epsilon\,\ddual q\circ\varpi_S,
        \qquad
        T_\epsilon(aq)=\bar a\,T_\epsilon(q)
        \quad(a\in k_u),
    \]
    which satisfies \(T_\epsilon^2=1\) by the duality identities.
    Choose \(0\ne q\in H\).
    If \(q+T_\epsilon(q)\ne0\), use this element; otherwise \(T_\epsilon(q)=-q\), and since the involution on the regular residue field \(k_u\) is nontrivial (Lemma~\ref{lemma:tate-cohomology-regular-units}), choosing \(a\in k_u\) with \(a\ne\bar a\) gives
    \[
        aq+T_\epsilon(aq)=(a-\bar a)q\ne0.
    \]
    In either case we obtain a non-zero fixed point of~\(T_\epsilon\), which is an \(\epsilon\)-Hermitian morphism \(h_S\colon S\to\ddual S\), and hence an isomorphism because \(S\) is simple.
    Taking the orthogonal direct sum \(h_S^{\oplus r}\) gives a nonsingular \(\epsilon\)-Hermitian form on \(S^{\oplus r}\).
    Combining the orbit summands yields a nonsingular \(\epsilon\)-Hermitian form on \(\overline M\), which lifts to \(M\) via the Reduction Theorem.
\end{proof}

\subsubsection{Singular modules}
\label{sec:existence-singular-odd}

On a singular block, self-duality does not guarantee the existence of a linking form for a prescribed symmetry; in particular, one cannot apply the Reduction Theorem to an arbitrary self-duality without a compatible form parameter (Remark~\ref{rem:reduction-quadratic-not-hermitian}).

\begin{example}\label{ex:self-dual-no-symmetric-form}
    Let \(p=m=3\), let \(M=\F_3^2\), and let the generator \(t\) act by
    \[
        T=\begin{pmatrix}1&1\\0&1\end{pmatrix}.
    \]
    Then \(T^3=1\), and \(M\cong\F_3[u]/(u^2)\), with \(u=t-1\), is indecomposable.
    The matrix
    \[
        A=\begin{pmatrix}0&1\\-1&0\end{pmatrix}
    \]
    satisfies \(T^{\mathsf T}AT=A\).
    Consequently,
    \[
        h_A(x,y)=\frac{x^{\mathsf T}Ay}{3}\pmod{\Z}
    \]
    is a nonsingular equivariant \((-1)\)-linking form, and in particular \(M\) is self-dual.

    On the other hand, write a symmetric matrix as
    \(B=\left(\begin{smallmatrix}a&b\\b&c\end{smallmatrix}\right)\).
    The equation \(T^{\mathsf T}BT=B\) forces \(a=b=0\), so every invariant symmetric pairing on \(M\) is singular.
    Thus this self-dual indecomposable module admits no nonsingular equivariant \(1\)-linking form.
\end{example}

Nevertheless, at an odd prime, every self-dual indecomposable singular module still admits a nonsingular linking form for at least one of the two symmetries.

\begin{proposition}[Reference forms on singular indecomposables]\label{prop:existence-singular-odd}
    Let \(p\) be an odd prime, and let \(P\in\cat C_{m,p}^{\mathrm{sing}}\) be a self-dual indecomposable object.
    Then there exist a sign \(\eta_P\in\{1,-1\}\) and a nonsingular \(\eta_P\)-Hermitian linking form \(h_P\) on~\(P\).
\end{proposition}

\begin{proof}
    Put \(E=\End(P)\).
    This ring is local, and multiplication by \(1/2\) is central because \(p\) is odd.
    Choose an isomorphism \(f\colon P\to\ddual P\) and set
    \[
        f^\dagger=\ddual f\circ\varpi_P,
        \qquad
        h_+=\frac12(f+f^\dagger),
        \qquad
        h_-=\frac12(f-f^\dagger).
    \]
    Then \(h_+^\dagger=h_+\), \(h_-^\dagger=-h_-\), and \(f=h_++h_-\).
    The endomorphisms
    \[
        a_+=f^{-1}h_+,
        \qquad
        a_-=f^{-1}h_-
    \]
    satisfy \(a_++a_-=1\).
    They cannot both be non-units, because the non-units of the local ring~\(E\) form its Jacobson radical.
    Hence one \(a_{\eta_P}\) is invertible, and the corresponding \(h_{\eta_P}\) is a nonsingular \(\eta_P\)-Hermitian form on~\(P\), for some \(\eta_P\in\{1,-1\}\).
    This standard argument appears in~\cite[Chapter~7, Theorem~4.5(i)]{scharlauQuadraticHermitianForms1985} and~\cite[Chapter~II, Lemma~6.5.1]{knusQuadraticHermitianForms1991}.
\end{proof}
When \(p=2\) divides \(m\), nonseparable singular blocks are not needed for our applications to knot branched covers (see Remark~\ref{rem:nonseparable-singular-p2} and Lemma~\ref{lemma:knot-positive-singular-part}).

\subsection{Classification of equivariant linking forms}
\label{sec:classification-equivariant-linking}

In this section, we address the classification of equivariant linking forms.
Our goal is to determine the conditions under which two forms \((M,h)\) and \((N,k)\) of the same fixed symmetry are isometric.
The decomposition of the category of modules into regular and singular parts (see Corollary~\ref{cor:hermitian-regular-decomposition}) allows us to treat these two cases separately.
We begin with the classification of forms defined on regular modules, where the theory is particularly rigid.

\subsubsection{Linking forms on regular modules}
\label{sec:classification-regular}

The following theorem establishes that for regular modules, the metric structure is entirely determined by the algebraic structure of the underlying module.
This result unifies the separable and nonseparable cases.

\begin{theorem}\label{thm:classification-regular-general}
    Fix \(\epsilon\in\{1,-1\}\), a prime \(p\), and an integer \(m>1\).
    A regular object \(M\in\cat C_{m,p}^{\mathrm{reg}}\) admits a nonsingular equivariant \(\epsilon\)-linking form if and only if \(M\cong\ddual M\). When such a form exists, it is unique up to isometry. Consequently, two equivariant \(\epsilon\)-linking forms \((M,h)\) and \((N,k)\) on regular modules are isometric if and only if \(M\cong N\) as \(\ZZZ{p}[C_m]\)-modules.
\end{theorem}

\begin{proof}
    Existence is Proposition~\ref{prop:existence-regular-general}.
    To prove uniqueness up to isometry, we retain the notation \(\cat C=\cat C_{m,p}^{\mathrm{reg}}\) and \(\overline{\cat C}=\cat C/\Rad(\cat C)\) from the proof of Proposition~\ref{prop:existence-regular-general}.
    As shown there, the Reduction Theorem~\ref{thm:reduction-thm} gives a bijection on isometry classes of \(\epsilon\)-Hermitian spaces between \(\cat C\) and \(\overline{\cat C}\).
    In the semisimple category \(\overline{\cat C}\), any form decomposes orthogonally along the duality orbits of simple objects.
    A two-element orbit \(\{S,\ddual S\}\) supports only hyperbolic forms, which are determined up to isometry by the multiplicity of \(S\).
    On a duality-fixed simple type \(S\cong\ddual S\), the reference form \(h_S\) constructed in Proposition~\ref{prop:existence-regular-general} induces an involution on the finite division ring (hence finite field) \(D=\End_{\overline{\cat C}}(S)\) restricting to the nontrivial involution on \(k_u\).
    Transfer identifies \(\epsilon\)-Hermitian forms on \(S^{\oplus r}\) with \(1\)-Hermitian forms of dimension~\(r\) over \(D\).
    After diagonalization, uniqueness up to isometry follows from surjectivity of the norm from \(D\) onto its fixed field.
    Thus the isometry class in \(\overline{\cat C}\)—and hence in \(\cat C\)—is uniquely determined by the underlying module.
\end{proof}

By Theorem~\ref{thm:classification-regular-general}, the equivariant isometry class of a regular linking form is determined by its underlying \(\ZZZ{p}[C_m]\)-module.
For topological applications, it is equally important to identify the \emph{ordinary} linking form obtained by forgetting the \(C_m\)-action.
In the separable case (\(p\nmid m\)), every symmetric regular indecomposable \(M_{u,n}=\Lambda_u(p,m)/p^n\Lambda_u(p,m)\) supports the trace form \(h_{u,n}(x,y)=\frac{1}{p^n}\tr(x\bar y)\) from Proposition~\ref{prop:separable-trace-form}; we now determine its ordinary linking-form invariants.

Fix an odd prime \(p\) and \(m > 1\) such that \(\gcd(m,p)=1\).
Let \((M_{u,n}, h_{u,n})\) be the indecomposable equivariant linking form associated with a symmetric regular coset \(u\) (i.e., \(u = -u\)) and a polynomial \(F_u(t)\) of degree \(2d\).
Recall that the underlying module is the finite abelian group \(M_{u,n} \cong \Lambda_u / p^n \Lambda_u \cong (\Z/p^n\Z)^{2d}\).
Let \(A_{p,n}(r)\) denote the class of nonsingular symmetric linking forms on \((\Z/p^n\Z)^r\) with square discriminant, and let \(B_{p,n}(r)\) denote the class with non-square discriminant.
Equivalently, after fixing a quadratic non-residue \(\nu\bmod p\), these classes have numerator Gram matrices \(I_r\) and \(\operatorname{diag}(\nu,1,\ldots,1)\), respectively.

\begin{proposition}\label{prop:identification-linking-form-odd-p}
    Let \(p\) be an odd prime.
    Let \(u\) be a symmetric regular coset and let \(F_u\) have degree \(2d\).
    After forgetting the \(C_m\)-action, the underlying ordinary linking form of \((M_{u,n}, h_{u,n})\) is isometric to
    \[
    (M_{u,n}, h_{u,n}) \cong
    \begin{cases}
      ((\Z/p^n\Z)^{2d},B_{p,n}(2d)), & p \equiv 1 \pmod{4}, \\
      ((\Z/p^n\Z)^{2d},B_{p,n}(2d)), & p \equiv 3 \pmod{4} \text{ and } d \text{ even}, \\
      ((\Z/p^n\Z)^{2d},A_{p,n}(2d)), & \text{otherwise}.
    \end{cases}
    \]
\end{proposition}
\begin{proof}
    By Theorem~\ref{thm:odd-prime-linking-equivalence}, the isometry class of this homogeneous linking form is determined by the isometry class of its reduction modulo~\(p\).
    The reduced form is a nonsingular symmetric bilinear form on
    \[
        k\cong\F_p[t]/(\bar f_u(t))\cong\F_{p^{2d}},
    \]
    given by \(H(x,y)=\tr_{k/\F_p}(x\bar y)\).

    According to Theorem~\ref{thm:odd-prime-linking-equivalence}, the isometry class of such a form is uniquely determined by its rank (\(2d\)) and its discriminant \(\operatorname{disc}(H) \in \{1, -1\}\) (identified with the Legendre symbol).
    We compute this discriminant.
    Let \(N\) be the Vandermonde matrix of the roots of \(\bar f_u\) in a splitting field.
    Because \(u\) is regular (so its roots contain neither \(1\) nor \(-1\)), inversion has no fixed root and permutes the \(2d\) roots in \(d\) transpositions.
    If \(P\) is the corresponding permutation matrix, then the Gram matrix in the power basis is \(N^{\mathsf T}PN\).
    Hence
    \[ \det(H) = (-1)^d \det(N)^2 = (-1)^d \operatorname{disc}(\bar f_u). \]

    We evaluate the Legendre symbol using Swan's formula~\cite{swanFactorizationPolynomials1962}.
    Since \(\bar f_u\) is irreducible of even degree \(2d\), its discriminant is a non-square in \(\F_p\), so \(\left( \frac{\operatorname{disc}(\bar f_u)}{p} \right) = -1\).
    Thus, the discriminant of the form is
    \[ \operatorname{disc}(H) = \left(\frac{\det(H)}{p}\right) = \left( \frac{(-1)^d}{p} \right) \cdot (-1) = - \left( \frac{-1}{p} \right)^d. \]
    If \(p \equiv 1 \pmod 4\), then \(\left( \frac{-1}{p} \right) = 1\), so \(\operatorname{disc}(H) = -1\) and the form has class \(B_{p,n}(2d)\).
    If \(p \equiv 3 \pmod 4\), then \(\left( \frac{-1}{p} \right) = -1\), so \(\operatorname{disc}(H) = (-1)^{d+1}\), giving class \(B_{p,n}(2d)\) if \(d\) is even and \(A_{p,n}(2d)\) if \(d\) is odd.
\end{proof}

We now consider the case \(p=2\).
In the separable case, \(m\) is odd.
Let \(u=-u\) be a regular coset such that \(\deg F_u=2d\), where \(d\geq1\), and put
\[
    \mathcal O=\Lambda_u(2,m),\qquad M_{u,n}=S_n=\mathcal O/2^n\mathcal O,\qquad
    R_n=\ZZZ{2}/2^n\ZZZ{2}.
\]
The ring \(\mathcal O\) is the ring of integers in the unramified extension of \(\QQQ{2}\) of degree \(2d\), and the involution restricts to the unique automorphism of order two.
Let \(h_{u,n}\) be the trace form
\[
    h_{u,n}(x,y)=\frac{1}{2^n}\tr_{S_n/R_n}(x\bar y).
\]

\begin{proposition}\label{prop:identification-linking-form-even-p}
    Let \(p=2\) and \(m\) be an odd integer.
    Let \(u\) be a symmetric regular coset with \(\deg F_u = 2d\) (\(d \geq 1\)).
    The trace form \((M_{u,n},h_{u,n})\) is even.
    After forgetting the \(C_m\)-action, its underlying ordinary linking form has isometry class
    \[
        (M_{u,n},h_{u,n})\cong
        \begin{cases}
            dE_1^0,&n=1,\\
            E_n^1\perp(d-1)E_n^0,&n\geq2.
        \end{cases}
    \]
    In particular, for \(n\geq2\) its Arf invariant is \(1\).
    For \(n=1\), the isometry class is determined by the rank alone and there is no separate Arf invariant.
\end{proposition}

\begin{proof}
    Let \(\mathcal O_0=\mathcal O^I\).
    The involution is the \(d\)-th power of Frobenius and \(\mathcal O_0\) is the ring of integers in the unramified extension of \(\QQQ{2}\) of degree~\(d\); see Corollary~1 in~\cite[Chapter~I, Section~6]{serreLocalFields1979}.
    Put \(S_{0,n}=\mathcal O_0/2^n\mathcal O_0\).
    For \(x\in S_n\), the element \(x\bar x\) lies in \(S_{0,n}\).
    Since \([S_n:S_{0,n}]=2\), the intermediate trace on \(S_{0,n}\) is given by \(\tr_{S_n/S_{0,n}}(y)=y+\bar y=2y\), so transitivity of trace gives
    \[
        \tr_{S_n/R_n}(x\bar x)
        =\tr_{S_{0,n}/R_n}\bigl(\tr_{S_n/S_{0,n}}(x\bar x)\bigr)
        =2\tr_{S_{0,n}/R_n}(x\bar x).
    \]
    It follows that \(h_{u,n}(x,x)\in2^{1-n}\Z/\Z\), so the diagonal criterion in Definition~\ref{def:even-linking-form} shows that \(h_{u,n}\) is even.

    If \(n=1\), this also says that \(h_{u,1}\) is alternating.
    It is a nonsingular alternating form of rank \(2d\) over \(\F_2\), and hence is isometric to \(dE_1^0\).

    Suppose now that \(n\geq2\).
    The function
    \[
        Q_n(x)=\tr_{S_{0,n}/R_n}(x\bar x)
    \]
    is well-defined on \(S_n\), and its polar form is \((x,y)\mapsto\tr_{S_n/R_n}(x\bar y)\).
    By Theorem~\ref{thm:p2-linking-equivalence}, the isometry class is therefore determined by the Arf invariant of the reduction of \(Q_n\) modulo~\(2\).
    On \(k=S_n/2S_n\cong\F_{2^{2d}}\), with \(k_0\cong\F_{2^d}\) the residue field of \(\mathcal O_0\), this reduced quadratic form is
    \[
        \overline q(x)=\tr_{k_0/\F_2}(x\bar x)
        =\tr_{k_0/\F_2}\bigl(N_{k/k_0}(x)\bigr).
    \]

    To compute the Arf invariant \(a=\Arf(\overline{q})\), we calculate the Gaussian sum \(G(\overline{q})\):
    \[ G(\overline{q}) = \sum_{x \in k} (-1)^{\overline{q}(x)} = \sum_{x \in k} (-1)^{\tr_{k_0/\F_2}(N_{k/k_0}(x))}, \]
    where \(N_{k/k_0} \colon k \to k_0\) is the norm map \(x \mapsto x^{1+2^d}\).
    Since the norm map is a \((2^d+1)\)-to-\(1\) map from \(k^\times\) to \(k_0^\times\), and maps \(0\) to \(0\), we can rewrite the sum as:
    \[ G(\overline{q}) = 1 \cdot (-1)^0 + (2^d+1) \sum_{y \in k_0^\times} (-1)^{\tr_{k_0/\F_2}(y)}. \]
    Since the trace is a nontrivial linear functional on \(k_0\), we have \(\sum_{y \in k_0} (-1)^{\tr(y)} = 0\), which implies \(\sum_{y \in k_0^\times} (-1)^{\tr(y)} = -1\).
    Thus:
    \[ G(\overline{q}) = 1 + (2^d+1)(-1) = 1 - 2^d - 1 = -2^d. \]
    Comparing this with the Gaussian-sum formula in Remark~\ref{rem:arf-gauss-sum-p2}, we have \(G(\overline{q}) = (-1)^{a} \sqrt{|k|} = (-1)^{a} 2^d\).
    It follows that \((-1)^{a} = -1\), and thus the Arf invariant is \(a = 1\).

    Theorem~\ref{thm:wall-indecomposables-p2} now gives
    \((M_{u,n},h_{u,n})\cong E_n^1\perp(d-1)E_n^0\).
\end{proof}

\begin{corollary}\label{cor:classification-invariants-separable}
    Let \((M,h)\) be an equivariant \(1\)-linking form on a regular finite \(\ZZZ{p}[C_m]\)-module in the separable case (\(p \nmid m\)).
    For every symmetric regular coset \(u=-u\) and every \(n\geq1\), put
    \[
        M_{u,n}=\Lambda_u(p,m)/p^n\Lambda_u(p,m),
        \qquad
        \deg F_u=2d_u,
    \]
    and write the part of~\(M\) supported on symmetric regular cosets as
    \[
        M^{\mathrm{fix}}
        \cong
        \bigoplus_{\substack{u\in\mathcal I_{\mathrm{reg}}\\u=-u}}
        \ \bigoplus_{n\geq1}M_{u,n}^{\oplus r_{u,n}}.
    \]
    Components belonging to two-element coset orbits are hyperbolic and are omitted from the following list.

    By Theorem~\ref{thm:classification-regular-general}, these multiplicities, together with the components on the two-element orbits, determine the equivariant isometry class. The corresponding invariants of the underlying ordinary linking forms on the fixed-coset components are as follows:

    \begin{enumerate}
        \item \textbf{Case \(p\) odd:}
        For each symmetric type \((u,n)\), the discriminant \(\Delta_{u,n} \in \{1, -1\}\) of the underlying ordinary linking form on \(M_{u,n}^{\oplus r_{u,n}}\) is given by
        \[ \Delta_{u,n} = (\delta_u)^{r_{u,n}}, \]
        where \(\delta_u\) is the discriminant of the form on the single indecomposable module \(M_{u,n}\) (as calculated in Proposition~\ref{prop:identification-linking-form-odd-p}):
        \[
            \delta_u =
            \begin{cases}
                -1 & \text{if } p \equiv 1 \pmod 4, \\
                (-1)^{d_u + 1} & \text{if } p \equiv 3 \pmod 4.
            \end{cases}
        \]

        \item \textbf{Case \(p = 2\):}
        For each symmetric type \((u,n)\) with \(n\geq2\), the Arf invariant of the underlying ordinary linking form on \(M_{u,n}^{\oplus r_{u,n}}\) is congruent to \(r_{u,n}\) modulo~\(2\). This follows from Proposition~\ref{prop:identification-linking-form-even-p}. When \(n=1\), there is no separate Arf invariant: the underlying alternating form is determined by its rank and is isometric to \(d_ur_{u,1}E_1^0\).
    \end{enumerate}
\end{corollary}

\subsubsection{Linking forms on singular modules}
\label{sec:classification-singular}

We now turn to the classification of equivariant linking forms on singular modules.
When \(p\nmid m\), averaging over \(C_m\) reduces singular equivariant forms to ordinary linking forms on coinvariants (Theorem~\ref{thm:classification-singular}).
When \(p\mid m\), this averaging fails (Example~\ref{ex:degenerate-norm-pairing}), so for odd \(p\) we classify forms type by type via local endomorphism rings (Theorem~\ref{thm:classification-singular-odd-abstract}), while \(p=2\) is omitted as it does not arise in our knot applications (Remark~\ref{rem:nonseparable-singular-p2}).
Recall that each local factor \(\Lambda_u(p,m)\) has a maximal ideal~\(\mathfrak m_u\) and a residue field \(k_u=\Lambda_u(p,m)/\mathfrak m_u\). Write \(\alpha_u\) for the image of~\(t\) in~\(k_u\). The unique simple module over this local factor is~\(k_u\), on which \(t\) acts by multiplication by~\(\alpha_u\). Thus \(\alpha_u\) describes the action on every simple composition factor of a module in this block.
As in Definition~\ref{def:regular-decomposition-grouping}, the block is called \emph{singular} when \(\alpha_u=+1\), or, when \(g\) is even, \(\alpha_u=-1\). If \(p\mid m\), the element \(t-1\), or respectively \(t+1\), lies in~\(\mathfrak m_u\) and may act non-trivially, although nilpotently, on a finite module. Thus ``singular'' does not mean that \(t\) acts literally as \(\pm1\), even on the quotient of a module by~\(pM\).

\begin{definition}\label{def:quotient-functors-singular}
    Put \(s_+=t\). When \(m\) is even, also put \(s_-=-t\). For each available sign \(\delta\), define
    \[
        \pi_\delta(M)=M/(s_\delta-1)M,
        \qquad
        N_\delta=1+s_\delta+\cdots+s_\delta^{m-1}.
    \]
    Thus \(N_+=1+t+\cdots+t^{m-1}\), while, for even \(m\), \(N_-=1-t+\cdots-t^{m-1}\). Write
    \[
        M^{s_\delta}=\{x\in M\mid s_\delta x=x\}=\ker(s_\delta-1)
    \]
    for the subgroup fixed by~\(s_\delta\). In particular, \(M^{s_+}=\ker(t-1)\) and \(M^{s_-}=\ker(t+1)\). Since \((s_\delta-1)N_\delta=N_\delta(s_\delta-1)=0\), the operator \(N_\delta\) induces the norm map
    \[
        \overline N_\delta\colon
        \pi_\delta(M)\longrightarrow M^{s_\delta},
        \qquad [x]\longmapsto N_\delta x.
    \]
\end{definition}

\begin{remark}
    The passage to coinvariants in Definition~\ref{def:quotient-functors-singular} differs from the categorical quotient in the Reduction Theorem~\ref{thm:reduction-thm}. For an invariant ideal~\(J\), the category \(\cat C/J\) retains the objects of~\(\cat C\) and replaces each morphism group by \(\Hom_{\cat C}(M,N)/J(M,N)\). Here we instead replace~\(M\) by the quotient module \(M/(s_\delta-1)M\). Duality exchanges coinvariants with invariants, and the norm map supplies a comparison between them that need not be an isomorphism. As the following lemma shows, this distinction determines whether the induced pairing is nonsingular. On the negative singular block, the relevant operator is \(t+1\), since \(s_--1=-(t+1)\).
\end{remark}

If \((M,h)\) is an equivariant \(\epsilon\)-linking form, define a pairing on the coinvariants by
\[
    b_\delta(h)([x],[y])=h(x,N_\delta y).
\]

\begin{lemma}\label{lemma:reduction-well-defined}
    The pairing \(b_\delta(h)\) is well-defined and \(\epsilon\)-symmetric. The form \(h\) induces a natural isomorphism
    \[
        \beta_\delta\colon M^{s_\delta}\xrightarrow{\cong}\ddual{\pi_\delta(M)},
        \qquad
        \beta_\delta(z)([y])=h(z,y),
    \]
    under which the adjoint of \(b_\delta(h)\) is the composite
    \[
        \pi_\delta(M)\xrightarrow{\ \overline N_\delta\ }
        M^{s_\delta}\xrightarrow{\ \beta_\delta\ }
        \ddual{\pi_\delta(M)}.
    \]
    In particular,
    \[
        \Rad b_\delta(h)=\ker\overline N_\delta,
    \]
    and \(b_\delta(h)\) is nonsingular if and only if \(\overline N_\delta\) is an isomorphism.
\end{lemma}
\begin{proof}
    We check that the value \(h(x,N_\delta y)\in\Q/\Z\) is independent of the representatives~\(x\) and~\(y\). For \(z\in M\), the identity \(N_\delta(s_\delta-1)=0\) gives
    \[
        h(x,N_\delta(y+(s_\delta-1)z))-h(x,N_\delta y)
        =h(x,N_\delta(s_\delta-1)z)=0.
    \]
    The adjoint of~\(s_\delta\) with respect to~\(h\) is~\(s_\delta^{-1}\), and hence
    \[
        h(x+(s_\delta-1)z,N_\delta y)-h(x,N_\delta y)
        =h(z,(s_\delta^{-1}-1)N_\delta y)=0.
    \]
    Moreover, \(N_\delta\) is self-adjoint, and therefore
    \[
        b_\delta(h)([y],[x])
        =h(y,N_\delta x)
        =\epsilon h(N_\delta x,y)
        =\epsilon h(x,N_\delta y).
    \]
    This proves well-definedness and symmetry.

    The displayed formula for \(\beta_\delta\) is well-defined for the same reason. Under the adjoint isomorphism \(M\cong\ddual M\), the annihilator of \((s_\delta-1)M\) corresponds exactly to \(M^{s_\delta}\); hence \(\beta_\delta\) is an isomorphism. Finally,
    \[
        \beta_\delta(N_\delta x)([y])
        =h(N_\delta x,y)=h(x,N_\delta y)
        =b_\delta(h)([x],[y]),
    \]
    which identifies the adjoint and proves the last assertions.
\end{proof}

If \(p\nmid m\), multiplication by \(m\) is invertible on every \(p\)-primary module. Averaging then shows that each available norm map \(\overline N_\delta\) is an isomorphism. The preceding lemma does not have this consequence when \(p\mid m\).

\begin{example}\label{ex:degenerate-norm-pairing}
    Let \(p=m=3\), let \(M=\Z/3\Z\), and let \(t\) act trivially. The two pairings
    \[
        h_a(x,y)=\frac{axy}{3}\pmod\Z,
        \qquad a\in\{1,2\},
    \]
    are nonsingular equivariant symmetric linking forms, and they are not isometric because \(1\) and \(2\) lie in different square classes in \(\F_3^\times\). Nevertheless, \(\pi_+(M)=M\) and \(N_+=3\) acts as zero, so \(b_+(h_a)=0\) for both values of~\(a\). Thus the norm pairing can be degenerate and cannot classify nonseparable singular forms.
\end{example}

The norm construction does give a complete invariant in the separable singular case.

\begin{theorem}\label{thm:classification-singular}
    Fix \(\epsilon\in\{1,-1\}\) and suppose that \(p\nmid m\). If \(m\) is odd, the functor
    \[
        (M,h)\longmapsto(\pi_+(M),b_+(h))
    \]
    is an equivalence from \(\Herm^\epsilon(\cat C_{m,p}^{\mathrm{sing}})\) to the groupoid of ordinary \(\epsilon\)-linking forms on finite \(p\)-groups. If \(m\) is even, then \(p\) is odd and the pair of functors associated with \(+\) and \(-\) gives an equivalence with two copies of that groupoid.
\end{theorem}

\begin{proof}
    In the separable case, the factor at \(u_+\) is \(\ZZZ{p}\) with \(t=1\). When \(m\) is even, the factor at \(u_-\) is another copy of \(\ZZZ{p}\), now with \(t=-1\); when \(m\) is odd, this factor is absent. Thus the corresponding module categories are literally one or two copies of the category of finite \(p\)-groups. On the relevant factor, \(\pi_\delta(M)=M\), \(N_\delta=m\), and
    \[
        b_\delta(h)=m h.
    \]
    Since \(m\in\ZZZ{p}^\times\), scaling by \(m\) is invertible and neither loses nor adds isometry information. On the other singular factor, when present, \(s_\delta-1\) is a unit and the corresponding quotient is zero. The asserted equivalences follow.
\end{proof}

For odd \(p\), the nonseparable singular category still admits a complete abstract classification, although wildness can prevent the input data from being enumerated.

\begin{theorem}\label{thm:classification-singular-odd-abstract}
    Let \(p\) be odd and fix \(\epsilon\in\{1,-1\}\). Decompose the indecomposable isomorphism classes in \(\cat C_{m,p}^{\mathrm{sing}}\) into orbits under duality.
    \begin{enumerate}
        \item An object \(P^{\oplus r}\oplus(\ddual P)^{\oplus s}\) belonging to a two-element orbit \(\{P,\ddual P\}\) supports a nonsingular form if and only if \(r=s\). In that case the form is hyperbolic and its isometry class is determined by this common multiplicity.
        \item Let \(P\cong\ddual P\) be indecomposable, and let \(\eta_P\in\{1,-1\}\) and \(h_P\) be the sign and nonsingular \(\eta_P\)-Hermitian reference form on~\(P\) given by Proposition~\ref{prop:existence-singular-odd}.
        Put
        \[
            D_P=\End(P)/\Rad(\End(P))
        \]
        and equip \(D_P\) with the adjoint involution induced by~\(h_P\). Isometry classes of equivariant \(\epsilon\)-linking forms on \(P^{\oplus r}\) correspond to isometry classes of \((\epsilon\eta_P^{-1})\)-Hermitian forms of dimension \(r\) over~\(D_P\). Hence:
        \begin{enumerate}
            \item if the involution on \(D_P\) is nontrivial, there is one class for every~\(r\);
            \item if it is trivial and \(\epsilon\eta_P^{-1}=1\), there are two classes for every \(r\geq1\), distinguished by discriminant;
            \item if it is trivial and \(\epsilon\eta_P^{-1}=-1\), a form exists precisely when \(r\) is even, and it is then unique.
        \end{enumerate}
    \end{enumerate}
\end{theorem}

\begin{proof}
    Since \(2\) is invertible, Lemma~\ref{lemma:symmetrization-homomorphism} permits us to pass between Hermitian spaces and quadratic spaces for the unique form parameter.
    Under this identification, the assertion for a two-element orbit is the hyperbolic case of Theorem~\ref{thm:artinian-classification}.

    For a duality-fixed indecomposable~\(P\), Proposition~\ref{prop:existence-singular-odd} provides the sign \(\eta_P\in\{1,-1\}\) and the nonsingular \(\eta_P\)-Hermitian reference form \(h_P\).

    Theorem~\ref{thm:artinian-classification} and the Transfer Lemma now identify the type generated by~\(P\) with projective modules over \(\End(P)^{\op}\), changing the symmetry by the factor \(\eta_P^{-1}\). Reduction gives forms over \(D_P^{\op}=D_P\). The ring \(D_P\) is a finite division ring and hence a finite field. The three alternatives are the standard classifications of unitary, symmetric, and alternating forms over a finite field.
\end{proof}

\begin{remark}\label{rem:nonseparable-singular-p2}
    When \(p=2\) divides \(m\), the Reduction Theorem directly classifies quadratic spaces only after the induced form parameter has been specified. In particular, it can be applied to suitable even subcategories, but it does not by itself classify all Hermitian linking forms. Moreover, in characteristic two one has \(1=-1\), so the two signs determine the same singular factor. We therefore make no complete isometry-classification claim for arbitrary forms in this block.

    This omission causes no gap in the applications to cyclic branched covers of knots: multiplication by \(t-1\) is invertible on \(H_1(\Sigma_m(K);\Z)\), which implies that the singular block at \(p=2\) vanishes identically (Lemma~\ref{lemma:knot-positive-singular-part}).
\end{remark}

\subsection{Classification by primary and duality blocks}
\label{sec:main-classification-theorem}

We now assemble the block-by-block results of the preceding subsections into a single global classification theorem, recording both the cases completely classified by module or local invariants and the sole remaining nonseparable \(2\)-primary singular block.

\begin{theorem}[Classification by blocks]\label{thm:main-classification}
    Fix \(\epsilon\in\{1,-1\}\). Equivariant \(\epsilon\)-linking forms decompose orthogonally first by primes and then by the orbits of \(u\mapsto-u\). On these components:
    \begin{enumerate}
        \item every form on a two-element coset orbit is hyperbolic and is determined by its underlying module;
        \item every form on a duality-fixed regular block is determined by its underlying module, as in Theorem~\ref{thm:classification-regular-general};
        \item a separable singular component is identified with one of the ordinary linking-form categories in Theorem~\ref{thm:classification-singular};
        \item a nonseparable singular component at an odd prime is classified type by type by Theorem~\ref{thm:classification-singular-odd-abstract}.
    \end{enumerate}
    The only case not classified here at the level of arbitrary Hermitian isometry classes is the nonseparable singular block at \(p=2\).
\end{theorem}

\begin{proof}
    The primary decomposition is Corollary~\ref{cor:primary-decomposition-hermitian-quadratic-categories}, and the orbit decomposition is Proposition~\ref{prop:hermitian-ring-decomposition}. The four assertions are precisely Proposition~\ref{prop:hermitian-ring-decomposition}, Theorems~\ref{thm:classification-regular-general}, \ref{thm:classification-singular}, and~\ref{thm:classification-singular-odd-abstract}, respectively. The final qualification is Remark~\ref{rem:nonseparable-singular-p2}.
\end{proof}

\subsection{Witt groups}
\label{sec:invariants-witt-group}

Fix \(\epsilon\in\{1,-1\}\).
In this subsection we compute the ordinary Witt group \(\WH^\epsilon(\cat C_m)\) across primary and duality blocks via sublagrangian reduction to semisimple modules (and briefly contrast this with the hyperbolic Witt group \(\hypWH^\epsilon\) in Remark~\ref{rem:regular-witt-vs-tate}).

For each prime \(p\), write \(m=p^{r_p}g_p\), with \(\gcd(g_p,p)=1\), and let
\[
    \Omega_p=\mathcal C(g_p,p)/(u\sim-u).
\]
The primary and orbit decompositions give, for \(\mathsf W=\hypWH\) or \(\mathsf W=\WH\),
\begin{equation}\label{eq:witt-primary-orbit-decomposition}
    \mathsf W^\epsilon(\cat C_m)
    \cong
    \bigoplus_p\bigoplus_{\mathcal O\in\Omega_p}
    \mathsf W^\epsilon(\cat C_{\mathcal O}).
\end{equation}
If \(\mathcal O=\{u,-u\}\) has two elements, every form in \(\cat C_{\mathcal O}\) is actually hyperbolic by Proposition~\ref{prop:hermitian-ring-decomposition}; hence this orbit contributes zero to both Witt groups.

The fundamental mechanism for computing the ordinary Witt group is sublagrangian reduction.

\begin{theorem}[Reduction to Semisimple Modules]\label{thm:reduction-to-semisimple}
    Let \((M,h)\) be an \(\epsilon\)-Hermitian space in \(\cat C_{m,p}\). Then \((M,h)\) is equivalent in the ordinary Witt group to a space \((M_{\mathrm{an}},h_{\mathrm{an}})\) having no non-zero sublagrangian. Every such \(M_{\mathrm{an}}\) is semisimple.
\end{theorem}
\begin{proof}
    Recall from Section~\ref{sec:grothendieck-groups-Cm} that every module in \(\cat{C}_{m,p}\) has a finite composition length.
    If \(M\) contains a non-zero sublagrangian \(K \subseteq K^\perp\), Lemma~\ref{lemma:sublagrangian-reduction} asserts that \((M, h)\) is Witt equivalent to the induced form on the quotient \(K^\perp / K\).
    Non-singularity gives an exact sequence \(0\to K^\perp\to M\to\ddual K\to0\), and therefore
    \[ \operatorname{length}(K^\perp / K) = \operatorname{length}(K^\perp) - \operatorname{length}(K) = \operatorname{length}(M) - 2 \operatorname{length}(K). \]
    Since \(K \neq 0\), the length strictly decreases. Because lengths are finite and non-negative, this process must terminate after finitely many steps. 
    The resulting space \((M_{\mathrm{an}}, h_{\mathrm{an}})\) contains no non-zero sublagrangians and is therefore anisotropic.

    To prove semisimplicity, choose a simple submodule \(i\colon S\hookrightarrow M_{\mathrm{an}}\). The restriction of the form is the morphism
    \[
        \ddual i\,h_{\mathrm{an}}i\colon S\longrightarrow\ddual S.
    \]
    Between simple objects this morphism is either zero or an isomorphism. If it were zero, then \(S\subseteq S^\perp\), contradicting anisotropy. It is therefore an isomorphism, so \(S\) is a nonsingular subspace. The map \(M_{\mathrm{an}}\to\ddual S\) induced by the form splits along \(S\), and hence
    \[
        M_{\mathrm{an}}\cong S\perp S^\perp.
    \]
    The orthogonal complement is again anisotropic. Induction on composition length now expresses \(M_{\mathrm{an}}\) as an orthogonal direct sum of simple modules.
\end{proof}

\begin{corollary}[Structure of the Witt Group]\label{cor:witt-group-decomposition}
    Fix a prime~\(p\). For \(u\in\mathcal C(g_p,p)\), put
    \[
        k_{p,u}=\F_p[t]/(\bar f_u(t)),
    \]
    and, when \(u=-u\), let \(\iota_u\) be the involution induced by \(t\mapsto t^{-1}\). If \(\bar\epsilon\) denotes the image of \(\epsilon\) in \(\F_p\), then
    \begin{equation}\label{eq:ordinary-witt-fixed-cosets}
        \WH^\epsilon(\cat C_{m,p})
        \cong
        \bigoplus_{\substack{u\in\mathcal C(g_p,p)\\u=-u}}
        \WH^{\bar\epsilon}(k_{p,u},\iota_u).
    \end{equation}
    In particular, the regular--singular decomposition gives
    \[
        \WH^\epsilon(\cat C_{m,p})
        \cong
        \WH^\epsilon(\cat C_{m,p}^{\mathrm{reg}})
        \oplus
        \WH^\epsilon(\cat C_{m,p}^{\mathrm{sing}}),
    \]
    with
    \begin{enumerate}
        \item
        \[
            \WH^\epsilon(\cat C_{m,p}^{\mathrm{reg}})
            \cong \widehat H^0(\cat C_{m,p}^{\mathrm{reg}})
            \cong(\Z/2\Z)^{r_p^{\mathrm{reg}}},
        \]
        where \(r_p^{\mathrm{reg}}\) is the number of symmetric regular cosets;
        \item
        \[
            \WH^\epsilon(\cat C_{m,p}^{\mathrm{sing}})
            \cong
            \bigoplus_{u\in\mathcal I_{\mathrm{sing}}(p)}
            \WH^{\bar\epsilon}(\F_p).
        \]
    \end{enumerate}
    Thus the singular part has one summand when \(g_p\) is odd and two when \(g_p\) is even. For odd \(p\), \(\WH^1(\F_p)\) is \(\Z/2\Z\oplus\Z/2\Z\) if \(p\equiv1\pmod4\) and \(\Z/4\Z\) if \(p\equiv3\pmod4\), while \(\WH^{-1}(\F_p)=0\). For \(p=2\), both signs reduce to \(1\) and \(\WH^1(\F_2)\cong\Z/2\Z\).
\end{corollary}

\begin{proof}
    Let \(\cat C_{m,p}^{\mathrm{ss}}\) be the full subcategory of semisimple objects. Every object of~\(\cat C_{m,p}\) has a finite underlying abelian group, so every strictly increasing or decreasing chain of submodules terminates and every object has finite composition length. Thus \(\cat C_{m,p}\) is a Jordan-H\"older abelian category in the terminology of Section~\ref{sec:grothendieck-groups}. Since Pontryagin duality is exact, Hermitian d\'evissage gives an isomorphism
    \[
        \WH^\epsilon(\cat C_{m,p}^{\mathrm{ss}})
        \xrightarrow{\cong}
        \WH^\epsilon(\cat C_{m,p});
    \]
    see~\cite[Corollary~6.9 and Theorem~6.10]{quebbemannQuadraticHermitianForms1979}. Theorem~\ref{thm:reduction-to-semisimple} gives the corresponding reduction on representatives; the cited d\'evissage theorem also supplies the independence and injectivity that are needed at the level of Witt groups.

    The simple objects of \(\cat C_{m,p}\) are the fields \(k_{p,u}\). Duality carries the simple indexed by \(u\) to the one indexed by \(-u\). A two-element orbit contributes zero, while for \(u=-u\) the trace form gives a symmetric reference form and transfer identifies the corresponding Witt group with \(\WH^{\bar\epsilon}(k_{p,u},\iota_u)\). This proves Equation~\eqref{eq:ordinary-witt-fixed-cosets}.

    On a symmetric regular coset the involution is nontrivial, and the Witt group of Hermitian forms over a finite field with nontrivial involution is \(\Z/2\Z\), detected by dimension modulo two. The forgetful map to \(\widehat H^0\) has the same description on each simple orbit and is therefore an isomorphism. On a singular coset one has \(k_{p,u}=\F_p\) with trivial involution. The remaining assertions are the standard computations of the Witt groups of symmetric and alternating bilinear forms over finite fields.
\end{proof}

\begin{lemma}[Witt-triviality and metabolicity]\label{lemma:witt-trivial-implies-metabolic}
    Let \((M,h)\) be an \(\epsilon\)-Hermitian space in \(\cat C_{m,p}\).
    Then \([M,h]=0\) in \(\WH^\epsilon(\cat C_{m,p})\) if and only if \((M,h)\) is metabolic.
\end{lemma}

\begin{proof}
    If \((M,h)\) is metabolic, its class in \(\WH^\epsilon(\cat C_{m,p})\) is zero by definition.
    Conversely, suppose that \([M,h]=0\) in \(\WH^\epsilon(\cat C_{m,p})\).
    First observe that if \(K\subseteq K^\perp\subseteq M\) is a sublagrangian and \(L'\subseteq K^\perp/K\) is a metabolizer for the induced form on \(K^\perp/K\), then its preimage \(L\subseteq K^\perp\subseteq M\) under \(K^\perp\twoheadrightarrow K^\perp/K\) is a metabolizer for \((M,h)\): indeed, \(h(L,L)=0\), and exactness of \(0\to K\to L\to L'\to 0\) and \(0\to K^\perp\to M\to\ddual K\to 0\) gives
    \[
        \operatorname{length}(L)
        =\operatorname{length}(K)+\operatorname{length}(L')
        =\operatorname{length}(K)+\tfrac{1}{2}\operatorname{length}(K^\perp/K)
        =\tfrac{1}{2}\operatorname{length}(M),
    \]
    so \(L=L^\perp\).

    By Theorem~\ref{thm:reduction-to-semisimple}, \((M,h)\) is obtained from an anisotropic semisimple space \((M_{\mathrm{an}},h_{\mathrm{an}})\) by finitely many sublagrangian reductions.
    Decomposing \((M_{\mathrm{an}},h_{\mathrm{an}})\) along the duality orbits of simple objects, any two-element orbit summand is hyperbolic and hence zero by anisotropy, while each fixed-coset summand transfers to an anisotropic \(\bar\epsilon\)-Hermitian space over the finite field \((k_{p,u},\iota_u)\).
    By Corollary~\ref{cor:witt-group-decomposition}, \([M_{\mathrm{an}},h_{\mathrm{an}}]=0\) in \(\WH^\epsilon(\cat C_{m,p}^{\mathrm{ss}})\) means that each fixed-coset summand is Witt-trivial in \(\WH^{\bar\epsilon}(k_{p,u},\iota_u)\).
    Over a finite field, every anisotropic Hermitian, symmetric, or alternating space that is Witt-trivial is zero (by Witt cancellation, or because nonzero anisotropic spaces have dimension \(1\) or \(2\) and represent nonzero Witt classes).
    Hence \(M_{\mathrm{an}}=0\), so the final sublagrangian reduction reaches \(0\), meaning its sublagrangian is a metabolizer; lifting it step-by-step yields a metabolizer of \((M,h)\).
\end{proof}

\begin{remark}[Hyperbolic Witt groups]\label{rem:regular-witt-vs-tate}
    In contrast to \(\WH^\epsilon\), the hyperbolic Witt group \(\hypWH^\epsilon\) does not admit sublagrangian reduction.
    On regular blocks, Theorem~\ref{thm:classification-regular-general} identifies \(\hypWH^\epsilon(\cat C_{m,p}^{\mathrm{reg}})\) with the split Tate cohomology \(\widehat H^0_\oplus(\cat C_{m,p}^{\mathrm{reg}})\), which is free over~\(\Z/2\Z\) on self-dual indecomposable isomorphism classes (whereas in wild nonseparable blocks those classes cannot be enumerated).
    On separable singular blocks, Theorem~\ref{thm:classification-singular} reduces \(\hypWH^\epsilon\) to the hyperbolic Witt group of ordinary linking forms on finite \(p\)-groups.
    The kernel of the natural projection \(\hypWH^\epsilon(\cat C_{m,p}^{\mathrm{reg}})\twoheadrightarrow\WH^\epsilon(\cat C_{m,p}^{\mathrm{reg}})\) is generated by strong Witt classes of metabolic spaces with non-split metabolizers (Corollary~\ref{cor:hyp-to-witt-hom}), such as even-length separable indecomposables \(M_{u,2k}\) carrying the half-length invariant metabolizer \(p^k M_{u,2k}\).
    As noted in Remark~\ref{rem:double-null-concordance-hyperbolic}, \(\hypWH^1(\cat C_n)\) is relevant to double-null concordance, while the remainder of this paper focuses on \(\WH^1(\cat C_n)\).
\end{remark}

\begin{corollary}
    Combining the preceding corollary over all primes gives
    \[
        \WH^\epsilon(\cat C_m)
        \cong
        \bigoplus_p
        \bigoplus_{\substack{u\in\mathcal C(g_p,p)\\u=-u}}
        \WH^{\bar\epsilon}(k_{p,u},\iota_u).
    \]
\end{corollary}


%% file: content/top-applications.tex
\section{Topological applications}
\label{sec:topological-applications}

In this section we apply results from Section~\ref{sec:equivariant-linking-forms} to linking forms of branched covers of knots and links.
We start by recalling the construction of the linking form in Section~\ref{sec:equivariant-linking-forms-topology}.
In Section~\ref{sec:plans-theorem} we prove the main result expressing the rigidity of linking forms of odd-degree branched covers of knots, describe the additional data required in even degree when first homology is finite, and briefly note why the statement fails for links (Remark~\ref{rem:links-rigidity-failure}).

In the remainder of this section we explore the consequences of the rigidity theorem.
Section~\ref{sec:unknotting-one-linking-forms} explains the limits of higher-cover linking forms as obstructions to algebraic unknotting number one.
Section~\ref{sec:sliceness-obstructions} develops the ordinary Witt invariants of algebraic concordance, establishes local vanishing criteria, and constructs an infinite-rank free direct summand in their kernel (while briefly noting how hyperbolic Witt classes relate to double-null concordance).
Finally, Section~\ref{sec:fixed-prime-power-computation} collects the computations at a fixed covering degree and specifies the data needed for isometry and metabolicity.

\subsection{Equivariant linking forms in topology}
\label{sec:equivariant-linking-forms-topology}

For a closed, oriented \((2k-1)\)-dimensional manifold~\(M\), the classical middle-dimensional linking form
\[
    \ell_M \colon \Tors H_{k-1}(M; \Z) \times \Tors H_{k-1}(M; \Z) \longrightarrow \Q/\Z
\]
is the nonsingular, \((-1)^k\)-symmetric pairing defined via the Bockstein homomorphism
\[
    \beta\colon H^{k-1}(M;\Q/\Z)\to H^k(M;\Z)
\]
by \(\ell_M(x,y)=\langle\alpha_x,y\rangle\), where \(\beta(\alpha_x)=\operatorname{PD}^{-1}(x)\)~\cite{seifertTextbookTopology1980, wallClassificationProblemsDifferential1967, kawauchiAlgebraicClassificationLinking1980}.
By naturality of Poincar\'e duality, \(\beta\), and evaluation, any orientation-preserving action of \(C_n\) on~\(M\) satisfies \(\ell_M(gx,gy)=\ell_M(x,y)\) and thus endows \(\Tors H_{k-1}(M;\Z)\) with the structure of an object in~\(\Herm^{(-1)^k}(\cat{C}_{n})\) (Definition~\ref{def:equivariant-linking-form}).
In particular, for an oriented link \(L\subset S^3\) and \(n\geq2\) with chosen generator \(t\in C_n\), let \(\Sigma_n(L)\to S^3\) be the \(n\)-fold cyclic branched cover associated with the meridian-to-\(t\) epimorphism \(\pi_1(S^3\setminus L)\to C_n\)~\cite{seifertVerschlingungsinvariantenZyklischenKnotenueberlagerungen1935, burdeKnots2003}, and let \(\tau\) be the deck transformation corresponding to~\(t\).
Its orientation-preserving action yields the equivariant \(1\)-linking form
\begin{equation}\label{eq:equivariant-linking-form}
    \mathcal L_n(L)
    =\bigl(\Tors H_1(\Sigma_n(L);\Z),\tau_*,\ell_{\Sigma_n(L)}\bigr)\in\Herm^1(\cat C_n).
\end{equation}

\subsection{Equivariant rigidity for cyclic branched covers of knots}
\label{sec:plans-theorem}

As in Section~\ref{sec:classification-singular}, write \(\alpha_u\) for the image of~\(t\) in the residue field of the local factor~\(\Lambda_u(p,n)\).
Thus \(t\) acts by multiplication by~\(\alpha_u\) on every simple composition factor of a module in this block.
We first record the knot-theoretic reason that the singular blocks with \(\alpha_u=+1\) do not occur.

\begin{lemma}\label{lemma:knot-positive-singular-part}
Let \(K\subset S^3\) be a knot and let \(n\geq2\).
Multiplication by \(t-1\) is an automorphism of \(H_1(\Sigma_n(K);\Z)\), and hence also of its torsion subgroup.
Consequently, every singular block with \(\alpha_u=+1\) is zero.
If \(n\) is odd, every primary component of \(\Tors H_1(\Sigma_n(K);\Z)\) is regular.
\end{lemma}
\begin{proof}
Let \(A_K(t)\) be a square Alexander matrix presenting \(H_1(\Sigma_n(K);\Z)\) as a \(\Z[C_n]\)-module, as in \cite[Propositions~8.11, 8.12(d), and~8.20(d)]{burdeKnots2003}, and put \(\Delta_K(t)=\det A_K(t)\).
The adjugate identity shows that \(\Delta_K(t)\) annihilates this module.
Since \(\epsilon\coloneq\Delta_K(1)\in\{1,-1\}\), we may write \(\Delta_K(t)=\epsilon+(t-1)q(t)\), and hence
    \[
        (t-1)(-\epsilon q(t))
        =1-\epsilon\Delta_K(t)
        =\id
    \]
on \(H_1(\Sigma_n(K);\Z)\).

Fix a prime~\(p\), write \(n=p^r g\) with \(p\nmid g\), and consider the decomposition of the \(p\)-primary torsion subgroup from Definition~\ref{def:regular-decomposition-grouping}.
On the block with \(\alpha_u=+1\), the element \(t-1\) belongs to the maximal ideal of the corresponding local factor.
Since it also acts surjectively, Nakayama's lemma implies that this block is zero.
If \(n\) is odd, then \(g\) is odd for every~\(p\), so there is no negative singular block.
Thus only regular blocks remain.
\end{proof}

For an even branching index, the negative singular part is related to the double branched cover.
The following lemma makes the relation precise in the case needed below.

\begin{lemma}\label{lemma:double-cover-reduction}
Let \(K\subset S^3\) be a knot, let \(n=2d\geq2\), and suppose that \(H_1(\Sigma_n(K);\Z)\) is finite.
Put
    \[
        M_n(K)=H_1(\Sigma_n(K);\Z),
        \qquad
        M_2(K)=H_1(\Sigma_2(K);\Z),
    \]
and let \(\pi\colon M_n(K)\to M_2(K)\) be induced by the canonical map \(\Sigma_n(K)\to\Sigma_2(K)\).
Then \(\pi\) induces an isomorphism
    \[
        M_n(K)/(t+1)M_n(K)\xrightarrow{\cong}M_2(K).
    \]
There is a transfer homomorphism \(\operatorname{tr}\colon M_2(K)\to M_n(K)\) for which
    \[
        0\longrightarrow M_2(K)
        \xrightarrow{\ \operatorname{tr}\ }M_n(K)
        \xrightarrow{\ t+1\ }M_n(K)
        \xrightarrow{\ \pi\ }M_2(K)
        \longrightarrow0
    \]
is exact and
    \begin{equation}\label{eq:transfer-linking-forms}
        \ell_{\Sigma_n(K)}(\operatorname{tr}x,y)
        =\ell_{\Sigma_2(K)}(x,\pi y).
    \end{equation}
\end{lemma}
\begin{proof}
Let \(\mathcal A_K\) be the integral Alexander module and set \(\nu_j(t)=1+t+\cdots+t^{j-1}\).
Since \(t-1\) is invertible on~\(\mathcal A_K\), the standard branched-cover presentation gives
    \[
        H_1(\Sigma_j(K);\Z)\cong\mathcal A_K/\nu_j(t)\mathcal A_K;
    \]
see~\cite[Proposition~8.20]{burdeKnots2003}.
For \(n=2d\), put
    \[
        c_n(t)=1+t^2+\cdots+t^{n-2}.
    \]
The identity \(\nu_n(t)=(t+1)c_n(t)\) shows that the quotient map is precisely~\(\pi\) and proves the first assertion.

Let \(q\colon\Sigma_n(K)\to\Sigma_2(K)\) denote the \(d\)-fold cyclic branched covering, branched along the preimage~\(B=q^{-1}(K_2)\) of the branch knot~\(K_2\subset\Sigma_2(K)\).
Let \(U_2\subset\Sigma_2(K)\) be an open tubular neighborhood of~\(K_2\), put \(U_n=q^{-1}(U_2)\), and set \(X_2=\Sigma_2(K)\setminus U_2\) and \(X_n=\Sigma_n(K)\setminus U_n\).
Then \(q|_{X_n}\colon X_n\to X_2\) is an unbranched \(d\)-fold cyclic covering of compact oriented \(3\)-manifolds with boundary, with deck group \(\langle t^2\rangle\cong C_d\).
Since \(K_2\) and~\(B\) have codimension~\(2\), the inclusion-induced maps \(i_{2*}\colon H_1(X_2;\Z)\to H_1(\Sigma_2(K);\Z)\) and \(i_{n*}\colon H_1(X_n;\Z)\to H_1(\Sigma_n(K);\Z)\) are surjective, with kernels generated by the meridians \(\mu_2\) of~\(K_2\) and \(\mu_n\) of~\(B\).
Under the unbranched covering \(q|_{\partial X_n}\colon\partial X_n\to\partial X_2\), the preimage of~\(\mu_2\) is the single meridian~\(\mu_n\), so the covering transfer \(\operatorname{tr}_X\colon H_1(X_2;\Z)\to H_1(X_n;\Z)\) satisfies \(\operatorname{tr}_X(\mu_2)=\mu_n\in\ker(i_{n*})\) and therefore descends to a well-defined homomorphism \(\operatorname{tr}\colon M_2(K)\to M_n(K)\).
Because \(\operatorname{tr}_X\circ (q|_{X_n})_*=\sum_{j=0}^{d-1}t^{2j}\) on \(H_1(X_n;\Z)\) and \(i_{n*}\) is surjective, we obtain
    \[
        \operatorname{tr}\circ\pi
        =\sum_{j=0}^{d-1}t^{2j}=c_n(t).
    \]
Since \(\pi\) is surjective, this identifies \(\operatorname{tr}\) in the Alexander-module presentations above with multiplication by~\(c_n(t)\), and in particular \((t+1)\operatorname{tr}=0\).

To verify Equation~\eqref{eq:transfer-linking-forms}, let \(x\in M_2(K)\) and \(y\in M_n(K)\), and choose \(\alpha_x\in H^1(\Sigma_2(K);\Q/\Z)\) with \(\beta(\alpha_x)=\operatorname{PD}_{\Sigma_2(K)}^{-1}(x)\eqcolon u\in H^2(\Sigma_2(K);\Z)\).
Since \(H^2(\overline{U_2};\Z)=0\), the long exact sequence of the pair \((\Sigma_2(K),\overline{U_2})\) and excision \(H^2(\Sigma_2(K),\overline{U_2};\Z)\cong H^2(X_2,\partial X_2;\Z)\) lift~\(u\) to a class \(\tilde u\in H^2(X_2,\partial X_2;\Z)\), whose Lefschetz dual \(\tilde x=\tilde u\frown[X_2,\partial X_2]\in H_1(X_2;\Z)\) satisfies \(i_{2*}(\tilde x)=x\).
For the unbranched covering \(q|_{X_n}\), the transfer of the fundamental class \([X_2,\partial X_2]\) is \([X_n,\partial X_n]\), so \(\operatorname{tr}_X(\tilde x)=(q|_{X_n}^*\tilde u)\frown[X_n,\partial X_n]\).
Pushing forward along~\(i_{n*}\) gives \(\operatorname{tr}x=(q^*u)\frown[\Sigma_n(K)]=\operatorname{PD}_{\Sigma_n(K)}(q^*u)=\operatorname{PD}_{\Sigma_n(K)}(\beta(q^*\alpha_x))\).
Hence
    \[
        \ell_{\Sigma_n(K)}(\operatorname{tr}x,y)
        =\langle q^*\alpha_x,y\rangle
        =\langle\alpha_x,q_*y\rangle
        =\ell_{\Sigma_2(K)}(x,\pi y).
    \]
Since \(\pi\) is surjective and both linking forms are nonsingular, this identity implies that \(\operatorname{tr}\) is injective.
Finally, for an endomorphism of a finite abelian group, the kernel and cokernel have the same order.
The cokernel of multiplication by \(t+1\) is \(M_2(K)\), while the image of the injective transfer has order \(\lvert M_2(K)\rvert\) and is contained in the kernel.
The displayed sequence is therefore exact.
\end{proof}

\begin{remark}[The norm pairing and the double cover]
    \label{rem:double-cover-norm-pairing}
Under the hypotheses of Lemma~\ref{lemma:double-cover-reduction}, the negative norm from Definition~\ref{def:quotient-functors-singular} satisfies
    \[
        N_-=1-t+\cdots-t^{n-1}=(1-t)c_n(t).
    \]
Since \(c_n(t)=\operatorname{tr}\circ\pi\) and \((t+1)\operatorname{tr}=0\), the induced norm map becomes
    \[
        \overline N_-=2\operatorname{tr}\colon
        M_2(K)\longrightarrow\ker(t+1)
    \]
under the identification \(\pi_-(M_n(K))=M_n(K)/(t+1)M_n(K)\cong M_2(K)\).
Equation~\eqref{eq:transfer-linking-forms} and symmetry therefore give, for \(x,y\in M_n(K)\),
    \[
        b_-(\ell_{\Sigma_n(K)})([x],[y])
        =\ell_{\Sigma_n(K)}(x,N_-y)
        =2\ell_{\Sigma_2(K)}(\pi x,\pi y).
    \]
Thus the norm pairing is twice the double-cover linking form.
On \(M_2(K)\), the element \(t-1\) acts as \(-2\) and is invertible by Lemma~\ref{lemma:knot-positive-singular-part}, so multiplication by~\(2\) is an automorphism.
Since the transfer identifies \(M_2(K)\) with \(\ker(t+1)\), the norm map~\(\overline N_-\) is an isomorphism and the norm pairing is nonsingular.
This applies also to the negative singular blocks at odd primes dividing~\(n\).
\end{remark}

The classical theorem of Plans concerns the abelian group underlying the homology, rather than its linking form.
It states that, if \(n\) is odd, then
\[
    H_1(\Sigma_n(K);\Z)\cong G\oplus G
\]
for some finitely generated abelian group~\(G\); see~\cite{plansHomologiaRecubrimientosCiclicos1953,gordonShortProofTheorem1971}.
The result below is a linking-form analogue of Plans' theorem.
For odd prime branching index, it was proved by Feller and Lewark~\cite[Theorem~1.2]{fellerBalancedAlgebraicUnknotting2023}.

We first isolate the standard nilpotent-lifting step used in the even-degree case.

\begin{lemma}[Nilpotent lifting of isometries]\label{lemma:nilpotent-isometry-lifting}
    Let \(p\) be an odd prime, let \((P_0,h_0)\) and \((P_1,h_1)\) be \(\epsilon\)-Hermitian spaces in \(\cat C_{n,p}\), and let \(f\colon P_0\xrightarrow{\cong} P_1\) be an isomorphism.
    If \(a\coloneq h_0^{-1}(h_0-\ddual f h_1 f)\in\End(P_0)\) is nilpotent, then \(v\coloneq (1-a)^{-1/2}\in\End(P_0)\) is well-defined and \(fv\colon (P_0,h_0)\xrightarrow{\cong}(P_1,h_1)\) is an isometry.
\end{lemma}

\begin{proof}
    Because \(p\) is odd, every power of \(2\) is invertible in \(\End(P_0)\).
    Choose \(N\ge1\) with \(a^N=0\), and define
    \[
        v\coloneq(1-a)^{-1/2}=\sum_{k=0}^{N-1}\binom{2k}{k}\frac{a^k}{4^k}\in\End(P_0).
    \]
    Since \(4^k\) is invertible in \(\End(P_0)\) and every term is a polynomial in the single endomorphism~\(a\), noncommutativity of \(\End(P_0)\) causes no difficulty: \(v\) commutes with~\(a\) and satisfies \(v^2(1-a)=1\).
    Both \(h_0\) and \(h_1\) are \(\epsilon\)-Hermitian, so \(h_0 a = \ddual a h_0\); hence \(a\) (and therefore \(v\)) is self-adjoint with respect to \(h_0\), meaning \(h_0 v = \ddual v h_0\).
    Consequently,
    \[
        \ddual{(fv)} h_1 (fv)
        = \ddual v (\ddual f h_1 f) v
        = \ddual v h_0 (1-a) v
        = h_0 v^2 (1-a)
        = h_0.
    \]
\end{proof}

\begin{theorem}[Equivariant rigidity for knot covers]\label{thm:plans-generalization}
Let \(K_0,K_1\subset S^3\) be knots, let \(n\geq2\), and put
    \[
        M_i=\Tors H_1(\Sigma_n(K_i);\Z),
        \qquad i\in\{0,1\}.
    \]
    \begin{enumerate}
        \item If \(n\) is odd and \(M_0\cong M_1\) as
\(\Z[C_n]\)-modules, then \(\mathcal L_n(K_0)\) and \(\mathcal L_n(K_1)\) are equivariantly isometric.
        \item Suppose that \(n\) is even and that both
\(H_1(\Sigma_n(K_i);\Z)\) are finite.
Under the identifications of Lemma~\ref{lemma:double-cover-reduction}, let
        \[
            f\colon M_0\xrightarrow{\cong}M_1
        \]
be a \(\Z[C_n]\)-module isomorphism and let \(\bar f\colon M_2(K_0)\to M_2(K_1)\) be its induced map modulo \(t+1\).
If \(\bar f\) is an isometry of the ordinary linking forms, then \(\mathcal L_n(K_0)\) and \(\mathcal L_n(K_1)\) are equivariantly isometric.
Conversely, every equivariant isometry of the forms on the \(n\)-fold covers induces an isometry of the forms on the double covers.
    \end{enumerate}
Thus, in the even case with finite first homology, the required invariant is the isomorphism class of the \emph{decorated module} consisting of \(M_i\) together with the double-cover linking form transported to \(M_i/(t+1)M_i\); isomorphisms of decorated modules are required to respect this quotient form.
\end{theorem}
\begin{proof}
Suppose first that \(n\) is odd.
By Lemma~\ref{lemma:knot-positive-singular-part}, every primary component of each~\(M_i\) is regular.
Theorem~\ref{thm:classification-regular-general}, applied prime by prime, shows that the equivariant form is determined by the underlying \(\Z[C_n]\)-module.

Now suppose that \(n\) is even.
Decompose each~\(M_i\) first into its primary components and then into the regular and singular blocks of Corollary~\ref{cor:hermitian-regular-decomposition}.
The singular blocks with \(\alpha_u=+1\) vanish by Lemma~\ref{lemma:knot-positive-singular-part}.
At \(p=2\) this eliminates the entire singular block, because \(+1=-1\) in the residue field, so the two signs determine the same local factor.
For an odd prime~\(p\), the only possible singular block has \(\alpha_u=-1\); on this block \(t+1\) need not vanish, but it acts nilpotently.
The regular forms are determined by their modules by Theorem~\ref{thm:classification-regular-general}, so it remains to treat these odd-primary singular blocks.

Fix an odd prime~\(p\), let \(P_i\) be the negative singular block of the \(p\)-primary part of~\(M_i\), and restrict~\(f\) to an isomorphism \(f_p\colon P_0\to P_1\).
Write
    \[
        h_i\colon P_i\longrightarrow\ddual{P_i}
    \]
for the adjoint of the restricted linking form.
Because \(t+1\) is invertible on every regular block, Lemma~\ref{lemma:double-cover-reduction} identifies \(P_i/(t+1)P_i\) with the \(p\)-primary part of~\(M_2(K_i)\).
The transfer is multiplication by the polynomial~\(c_n(t)\), and hence
    \[
        f_p\operatorname{tr}_0=\operatorname{tr}_1\bar f.
    \]
Using Equation~\eqref{eq:transfer-linking-forms} and the assumption that \(\bar f\) is an isometry, we obtain
    \[
        \ddual{\operatorname{tr}_0}
        \bigl(h_0-\ddual{f_p}h_1f_p\bigr)=0.
    \]
The dual of the exact sequence in Lemma~\ref{lemma:double-cover-reduction} gives
    \[
        \ker\ddual{\operatorname{tr}_0}
        =(t^{-1}+1)\ddual{P_0}
        =(t+1)\ddual{P_0}.
    \]
Consequently, if
    \[
        a=h_0^{-1}\bigl(h_0-\ddual{f_p}h_1f_p\bigr),
    \]
then \(a(P_0)\subseteq(t+1)P_0\).
Since \(t+1\) acts nilpotently on \(P_0\), the endomorphism~\(a\) is nilpotent.
By Lemma~\ref{lemma:nilpotent-isometry-lifting}, \(f_p v\) is an isometry of the two singular forms, where \(v=(1-a)^{-1/2}\).
Combining these isometries with those on the regular blocks proves the forward implication.

Conversely, let \(f\) be an equivariant isometry on the \(n\)-fold covers.
It commutes with \(\pi\) and with the transfer, so for \(x,y\in M_0\), Equation~\eqref{eq:transfer-linking-forms} gives
    \begin{align*}
        \ell_{\Sigma_2(K_1)}(\bar f\pi_0x,\bar f\pi_0y)
        &=\ell_{\Sigma_n(K_1)}(\operatorname{tr}_1\pi_1f(x),f(y))\\
        &=\ell_{\Sigma_n(K_0)}(\operatorname{tr}_0\pi_0x,y)\\
        &=\ell_{\Sigma_2(K_0)}(\pi_0x,\pi_0y).
    \end{align*}
Since \(\pi_0\) is surjective, \(\bar f\) is an isometry.
\end{proof}

\begin{example}
    \label{ex:trefoil-infinite-homology}
The finiteness hypothesis in the even case of Theorem~\ref{thm:plans-generalization} is essential for recovering the double-cover data from the torsion module.
Let \(K\) be a trefoil and put \(\Lambda=\Z[t^{\pm1}]\).
A Seifert matrix \(V=\left(\begin{smallmatrix}1&0\\-1&1\end{smallmatrix}\right)\) gives the Alexander presentation
    \[
        tV-V^{\mathsf T}
        =\begin{pmatrix}t-1&1\\-t&t-1\end{pmatrix}.
    \]
Since this matrix has a unit entry and determinant \(t^2-t+1\), \(\mathcal A_K\cong\Lambda/(t^2-t+1)\).
The factorization
    \[
        \nu_6(t)=(t+1)(t^2+t+1)(t^2-t+1)
    \]
and the branched-cover presentation used in Lemma~\ref{lemma:double-cover-reduction} therefore give
    \[
        H_1(\Sigma_6(K);\Z)
        \cong\mathcal A_K/\nu_6(t)\mathcal A_K
        =\mathcal A_K\cong\Z^2
    \]
as abelian groups, whereas
    \[
        H_1(\Sigma_2(K);\Z)
        \cong\Lambda/(t^2-t+1,t+1)\cong\Z/3\Z.
    \]
Thus \(T=\Tors H_1(\Sigma_6(K);\Z)=0\), so \(T/(t+1)T=0\) cannot be identified with the double-cover homology.
The quotient of the full group \(H_1(\Sigma_6(K);\Z)\) by \(t+1\) is still \(\Z/3\Z\): the failure comes from taking torsion before passing to the quotient.
\end{example}

\begin{remark}
Theorem~\ref{thm:plans-generalization} raises the question of realizability: for a fixed \(n \geq 3\), which objects of the category~\(\cat{C}_{n}\) can be realized as torsion subgroups of the first homology of \(n\)-fold cyclic branched covers of knots?
When \(n=p\) is an odd prime, Davis answered this question in~\cite[Theorem~A]{davisHomologyCyclicBranched1995}.
\end{remark}

As an immediate consequence of regularity and the existence of the equivariant linking form, we recover the torsion part of Plans' theorem.

\begin{corollary}[Torsion part of Plans' theorem]
    \label{cor:plans-torsion}
Let \(K\subset S^3\) be a knot and let \(n\geq 3\) be an odd integer.
Then there exists a finite abelian group~\(B\) such that
    \[
        \Tors H_1(\Sigma_n(K);\Z)\cong B\oplus B.
    \]
\end{corollary}
\begin{proof}
Set \(T=\Tors H_1(\Sigma_n(K);\Z)\) and write \(\ell=\ell_{\Sigma_n(K)}\) for its equivariant \(1\)-linking form.
By Lemma~\ref{lemma:knot-positive-singular-part}, every primary component of~\(T\) is regular, so both \(t-1\) and \(t+1\) act as automorphisms of~\(T\).
Hence \(t-t^{-1}=t^{-1}(t-1)(t+1)\) is also an automorphism of~\(T\).
Define a pairing \(b\colon T\times T\to\Q/\Z\) by
    \[
        b(x,y)=\ell\bigl(x,(t-t^{-1})y\bigr).
    \]
Since \(\ell\) is nonsingular and \(t-t^{-1}\) is an automorphism, \(b\) is nonsingular.
Using the symmetry and \(t\)-invariance of~\(\ell\), we have
    \[
        b(x,x)=\ell(x,tx)-\ell(x,t^{-1}x)=\ell(x,tx)-\ell(tx,x)=0
    \]
for all \(x\in T\), so \(b\) is alternating.

Any finite abelian group admitting a nonsingular alternating linking pairing is a direct double \(B\oplus B\) (see Wall~\cite{wallQuadraticFormsFinite1963a}), which completes the proof.
\end{proof}

\begin{remark}[The case of links]\label{rem:links-rigidity-failure}
    Theorem~\ref{thm:plans-generalization} does not extend verbatim to links \(L\subset S^3\), and the classical homological analogues are correspondingly weaker~\cite{przytyckiPlansTheoremLinks1988,delvalPlansTheoremLinks1990}.
    The main technical obstruction is that \(t-1\) need not act invertibly on \(H_1(\Sigma_n(L);\Z)\) at primes dividing~\(n\), allowing nonseparable positive singular blocks to survive (and, when \(2\mid n\), bringing in the nonseparable singular \(2\)-primary block excluded from Theorem~\ref{thm:main-classification}).
    For example, the \(n\)-fold cyclic branched covers of the positive Hopf link \(H\) and its mirror \(m(H)\) both have \(H_1(\Sigma_n;\Z)\cong\Z/n\Z\) with trivial \(C_n\)-action and self-linkings \(\pm a_n/n\pmod\Z\) (\(a_n\in(\Z/n\Z)^\times\)), which are non-isometric for \(n=3\) and also for \(n=4\) (even though they induce isometric double-cover forms on \(\Z/2\Z\)).
    For odd~\(n\), Bredon's transfer identity \(1+t+\cdots+t^{n-1}=0\) on \(H_1(\Sigma_n(L);\Z)\)~\cite[Chapter~III, Section~2]{bredonIntroductionCompactTransformationGroups1972} still kills the positive singular block at every prime \(p\nmid n\), so rigidity holds away from primes dividing~\(n\) and at \(p\mid n\) whenever \(t-1\) acts as an automorphism.
\end{remark}

\subsection{Algebraic unknotting number one}
\label{sec:unknotting-one-linking-forms}

The algebraic unknotting number~\(u_a(K)\) is the minimum number of crossing changes needed to turn~\(K\) into a knot with Alexander polynomial one.
Lickorish gave the following necessary condition for \(u(K)=1\)~\cite{LickorishUnknotting}.
The same condition holds when \(u_a(K)=1\); see~\cite[Theorems~4.4--4.6]{borodzikUnknottingNumberClassical2015}.
It asserts that there exists a generator~\(x\) of~\(H_1(\Sigma_2(K);\Z)\) such that
\begin{equation}\label{eq:lickorish-double-cover-condition}
    \ell_{\Sigma_2(K)}(x,x)
    =\frac{2\epsilon}{\det(K)}\pmod\Z,
    \qquad \epsilon\in\{1,-1\},
    \qquad \det(K)=|\Delta_K(-1)|.
\end{equation}
For knots with cyclic Alexander module, the following consequence of Theorem~\ref{thm:plans-generalization} shows that higher-cover linking forms give no additional obstruction at degrees with finite first homology.

\begin{corollary}
    \label{cor:cyclic-alexander-unknotting-one}
Let~\(K\) be a knot whose integral Alexander module is cyclic and whose double-cover linking form satisfies Equation~\eqref{eq:lickorish-double-cover-condition}.
There is a knot~\(J\) with~\(u(J)=1\) and~\(\Delta_J=\Delta_K\) such that~\(\mathcal L_n(K)\) and~\(\mathcal L_n(J)\) are equivariantly isometric for every odd~\(n\geq3\) and every even~\(n\geq2\) for which~\(H_1(\Sigma_n(K);\Z)\) is finite.
In particular, they are isometric at every prime-power degree.
If~\(\Delta_K\neq1\), then~\(u_a(J)=1\).
\end{corollary}
\begin{proof}
Put~\(\Lambda=\Z[t^{\pm1}]\) and choose the normalized Alexander polynomial~\(\Delta=\Delta_K\), with~\(\Delta(t^{-1})=\Delta(t)\) and~\(\Delta(1)=1\).
Kondo's realization theorem \cite[Theorem~3]{kondoKnotsUnknottingNumber1979} supplies a knot~\(J\) with~\(u(J)=1\) and~\(\Delta_J=\Delta\).
Its Alexander module is cyclic by~\cite[Theorem~4.4]{borodzikUnknottingNumberClassical2015}.
Both double-cover forms satisfy Equation~\eqref{eq:lickorish-double-cover-condition}; replacing~\(J\) by its mirror if necessary, we may therefore assume that they are isometric.

A cyclic Alexander module with order polynomial~\(\Delta\) is isomorphic to~\(\Lambda/(\Delta)\): its annihilator is its zeroth Fitting ideal, generated by the determinant of a square Alexander presentation matrix.
Thus~\(\mathcal A_K\cong\mathcal A_J\), and the branched-cover presentations identify both full homology modules with
    \[
        S_n=\Lambda/(\Delta,t^n-1).
    \]
For odd~\(n\), Theorem~\ref{thm:plans-generalization} identifies their torsion linking forms, without a finiteness assumption on~\(S_n\).

Suppose that~\(n\) is even and~\(S_n\) is finite.
The quotient maps to the double covers are identified with
    \[
        S_n\longrightarrow S_n/(t+1)S_n
        \cong\Z/(\Delta(-1)).
    \]
The chosen double-cover isometry is multiplication by a unit of this quotient.
Units lift through every quotient of a finite commutative ring: decompose the ring into Artinian local factors, lift a unit on each nonzero quotient factor, and choose~\(1\) on any discarded factor.
Consequently, the isometry lifts to a~\(\Z[C_n]\)-module isomorphism between the full homology modules.
The even case of Theorem~\ref{thm:plans-generalization} now gives the required equivariant isometry.

Prime-power covers have finite first homology by Lemma~\ref{lemma:prime-power-cover-rational-homology-sphere}.
Finally,~\(u_a(J)\leq u(J)=1\), and~\(\Delta\neq1\) excludes \(u_a(J)=0\).
\end{proof}

Thus, for knots with cyclic Alexander module and~\(\Delta_K\neq1\), the collection of equivariant isometry classes at all finite-homology degrees contains no more obstruction information than Lickorish's double-cover condition: necessity is already detected at~\(n=2\), and the corollary supplies a single knot~\(J\) with \(u(J)=1\) realizing the entire collection whenever that condition holds.

\subsection{Sliceness obstructions and concordance}
\label{sec:sliceness-obstructions}

In this subsection we study obstructions to sliceness and algebraic concordance coming from equivariant linking forms of prime-power branched covers.
Throughout, slice disks are properly embedded and locally flat.
Let~\(\AlgConcGp\) denote Levine's algebraic concordance group of integral Seifert matrices, and write~\([K]\) for the class of a Seifert matrix for~\(K\).
As recalled in Remark~\ref{rem:slice-prime-power-metabolizer}, a slice disk supplies an invariant metabolizer for \(\mathcal L_n(K)\), yielding a homomorphism from \(\AlgConcGp\) into the ordinary Witt groups \(\WH^1(\cat C_n)\).

\subsubsection{Seifert matrices and branched-cover linking forms}

Let \(V\) be a \(2h\times2h\) integral Seifert matrix for~\(K\), and put
\[
    \Lambda=\Z[t^{\pm1}],
    \qquad
    A_V(t)=tV-V^{\mathsf T},
    \qquad
    \Delta_V(t)=\det A_V(t).
\]
The matrix \(V-V^{\mathsf T}\) is unimodular, so \(\Delta_V(1)=\pm1\).
For \(n\geq2\), the Seifert-matrix presentation of the Alexander module and its branched-cover quotients gives
\begin{equation}\label{eq:seifert-cover-module}
    \begin{aligned}
        M_n(V)&:=\coker\bigl(A_V(t)\colon\Z[C_n]^{2h}\to\Z[C_n]^{2h}\bigr)\\
        &\cong H_1(\Sigma_n(K);\Z)=:M_n(K);
    \end{aligned}
\end{equation}
see~\cite[Theorem~8.8 and Proposition~8.20(d)]{burdeKnots2003}.
The generators are lifts of curves dual to a basis of the Seifert surface.
For \(d\mid n\), these presentations identify the map induced by \(\Sigma_n(K)\to\Sigma_d(K)\) with the quotient obtained by imposing \(t^d=1\).

For a prime power \(n=q^r\geq2\), also put
\[
    \rho_n(t)=1+t+\cdots+t^{n-1},
    \qquad
    R_n=\Lambda/(\rho_n(t)),
\]
with involution induced by \(t\mapsto t^{-1}\).
Since \(t-1\) is invertible on the Alexander module, \(\rho_n(t)\) annihilates~\(M_n(V)\), and
\[
    M_n(V)\cong\coker\bigl(A_V(t)\colon R_n^{2h}\to R_n^{2h}\bigr).
\]
Thus the covering module is computed directly from~\(V\).

\begin{lemma}\label{lemma:prime-power-cover-rational-homology-sphere}
Let~\(n=q^r\), where~\(q\) is prime and~\(r\geq1\).
Then \(\Sigma_n(K)\) is a rational homology sphere for every knot~\(K\), and \(q\) does not divide \(|M_n(K)|\).
\end{lemma}
\begin{proof}
Choose a polynomial representative of~\(\Delta_K\).
The homology order formula identifies \(|M_n(K)|\), when finite, with
    \[
        \left|\operatorname{Res}(\rho_n,\Delta_K)\right|;
    \]
a zero resultant means that the homology is infinite; see \cite[Theorem~3.1]{livingstonSeifertFormsConcordance2002}.
Over~\(\F_q\), we have \(\rho_n(t)=(t-1)^{n-1}\).
Hence
    \[
        \operatorname{Res}(\rho_n,\Delta_K)
        \equiv\Delta_K(1)^{n-1}\not\equiv0\pmod q,
    \]
because \(\Delta_K(1)=\pm1\).
This proves both assertions.
\end{proof}

\begin{remark}[Separable components of prime-power covers]
    \label{rem:prime-power-covers-separable}
Let \(n=q^r\geq2\).
By Lemma~\ref{lemma:prime-power-cover-rational-homology-sphere}, the \(q\)-primary component of~\(M_n(K)\) is zero.
Every nonzero \(p\)-primary component therefore has \(p\neq q\), so \(p\nmid n\) and \(\cat C_{n,p}\) is in the separable case.
Its indecomposable objects are the modules \(\Lambda_u(p,n)/p^s\Lambda_u(p,n)\), with \(s\geq1\), classified in Proposition~\ref{prop:indecomposable-objects-separable}.
Consequently, the equivariant homology modules of prime-power knot covers, and their equivariant submodules and quotients, involve only separable components: the wild nonseparable categories of Proposition~\ref{prop:wild-representation-type} do not occur in this realization problem.
This does not assert that the ambient category \(\cat C_n\) itself is tame.

Separability should not be confused with regularity.
For odd~\(n\), all the nonzero components are also regular by Lemma~\ref{lemma:knot-positive-singular-part}.
For \(n=2^r\), negative singular blocks at odd primes may remain, but these are separable singular components, not wild ones.
\end{remark}

The Seifert matrix also determines the equivariant linking forms of all prime-power cyclic branched covers.

\begin{proposition}[Independence of the knot realization {\cite[Theorem~3]{trotterHomologyGroupSystems1962}}]
    \label{prop:seifert-matrix-determines-linking}
For every prime power~\(n\geq2\), a Seifert matrix~\(V\) determines the equivariant isometry class of~\(\mathcal L_n(K)\) for every knot realizing~\(V\).
We denote this form, up to equivariant isometry, by~\(\mathcal L_n(V)\).
\end{proposition}
The proof (via Trotter's unreduced Seifert-matrix presentation~\cite{trotterHomologyGroupSystems1962}) is given in Appendix~\ref{app:seifert-matrix-proofs}.

\begin{example}[Double-cover data from a Seifert matrix {\cite[Theorem~3 and the discussion on p.~496]{trotterHomologyGroupSystems1962}}]
    \label{ex:seifert-double-cover-data}
Put \(S_V=V+V^{\mathsf T}\) and \(D_V=\Z^{2h}/S_V\Z^{2h}\).
Trotter shows that under the standard identification \(M_2(K)\cong D_V\), the double-cover linking form is given by the formula
    \[
        \lambda_V([x],[y])=-x^{\mathsf T}S_V^{-1}y\pmod\Z.
    \]
Here \(\Sigma_2(K)\) has the boundary orientation of the double cover of~\(B^4\) branched along a pushed-in Seifert surface, and the minus sign is the boundary sign for the Bockstein convention in Section~\ref{sec:equivariant-linking-forms-topology}.
For even~\(n\), specialization of Equation~\eqref{eq:seifert-cover-module} at \(t=-1\), where \(A_V(-1)=-S_V\), represents the quotient map to the double cover as
    \[
        M_n(V)/(t+1)M_n(V)\xrightarrow{\cong}D_V,
        \qquad [x(t)]\longmapsto[x(-1)].
    \]
\end{example}

\subsubsection{Metabolizers and concordance homomorphisms}

Recall that a \(2h\times2h\) Seifert matrix is metabolic if its bilinear form vanishes on a rank-\(h\) direct summand of~\(\Z^{2h}\).
Two Seifert matrices \(V_0,V_1\) represent the same element of \(\AlgConcGp\) if and only if \(V_0\oplus(-V_1)\) is metabolic; see \cite{levine1969knot,levine1969invariants}.
The target groups \(\WH^1(\cat C_n)\) likewise impose metabolic relations.


\begin{lemma}\label{lemma:seifert-specialization-metabolizers}
For every prime power~\(n\geq2\), the assignment \(V\longmapsto\mathcal L_n(V)\) preserves orthogonal sums and negatives, and sends metabolic Seifert matrices to metabolic equivariant linking forms.
\end{lemma}
The matrix proof is given in Appendix~\ref{app:seifert-matrix-proofs}.

\begin{proposition}\label{prop:prime-power-specialization-witt}
For every prime power \(n\geq2\), the assignment \(V\longmapsto\mathcal L_n(V)\) induces a homomorphism
    \[
        \Psi_n\colon\AlgConcGp\longrightarrow\WH^1(\cat{C}_n),
        \qquad [V]\longmapsto[\mathcal L_n(V)].
    \]
In particular, for any knot~\(K\) realizing~\(V\), we have \(\Psi_n([K])=[\mathcal L_n(K)]\).
\end{proposition}
\begin{proof}
The preservation statements follow from Lemma~\ref{lemma:seifert-specialization-metabolizers}.
If \(V_0\oplus(-V_1)\) is metabolic, that lemma gives
    \[
        [\mathcal L_n(V_0)]-[\mathcal L_n(V_1)]
        =[\mathcal L_n(V_0\oplus(-V_1))]=0
        \quad\text{in }\WH^1(\cat C_n).
    \]
Hence the assignment descends to~\(\AlgConcGp\), and preservation of orthogonal sums makes~\(\Psi_n\) a homomorphism.
The last assertion follows from Proposition~\ref{prop:seifert-matrix-determines-linking}.
\end{proof}

\begin{remark}\label{rem:slice-prime-power-metabolizer}
Let~\(D\subset B^4\) be a locally flat slice disk for~\(K\), and let~\(W_n(D)\) be the cyclic cover of~\(B^4\) branched along~\(D\).
For prime-power~\(n\), this cover is a rational homology ball, and
    \[
        P=\ker\bigl(H_1(\Sigma_n(K);\Z)
        \longrightarrow H_1(W_n(D);\Z)\bigr)
    \]
is a metabolizer; see~\cite[Lemma~2.3 and Corollary~2.4(3)]{friedlEtaInvariantsSliceness2004}.
The inclusion commutes with the deck action, so~\(P\) is invariant.
Thus~\(\mathcal L_n(K)\) is equivariantly metabolic, as is also explicit in Friedl's requirement that metabolizers be \(\Lambda\)-submodules.
For the underlying boundary-linking-form argument, formulated on the character group, see \cite[Lemma~1]{gilmerSliceGenusKnots1982}.
\end{remark}

\begin{remark}[Hyperbolic Witt groups and double-null concordance]\label{rem:double-null-concordance-hyperbolic}
    The relevance of the hyperbolic Witt groups \(\hypWH^1(\cat C_n)\) comes from double-null concordance (doubly slice knots).
    A knot \(K\) is \emph{doubly slice} if it bounds locally flat disks \(D_{\pm}\subset B^4_{\pm}\) whose union is an unknotted sphere in~\(S^4\)~\cite{FoxDoubleSliceness}.
    The branched covers of \(B^4_{\pm}\) along \(D_{\pm}\) then glue along \(\Sigma_n(K)\) to the cover \(S^4\) of the unknotted sphere, so Mayer--Vietoris gives two complementary invariant metabolizers \(P_+\oplus P_-=H_1(\Sigma_n(K);\Z)\) and hence \(\mathcal L_n(K)\cong\Hyp(P_+)\) (mirroring hyperbolic Seifert forms~\cite{SumnersDoublySlice,StoltzfusDoubleNullConcordance,bayerfluckigerStoltzfusStablyHyperbolic1986}; see also~\cite[Theorem~2.2]{Meier}).
    Hence, by additivity under connected sum and behavior under orientation reversal, the assignment \(K\mapsto([\mathcal L_n(K)]_{\mathrm{hyp}})_n\) provides a natural obstruction in \(\hypWH^1(\cat C_n)\) for double-null concordance (see~\cite[Section~1.1 and Definition~4.10]{orsonDoubleLGroups2017} and~\cite{orsonDoubleWittGroups2015} for the hyperbolic Witt-group framework on the double knot-concordance group~\(\mathcal{DC}\)), refining \(\Psi_{\mathrm{pp}}\) via the natural quotient \(\hypWH^1(\cat C_n)\twoheadrightarrow\WH^1(\cat C_n)\) (Remark~\ref{rem:regular-witt-vs-tate}).
\end{remark}

\subsubsection{Local criteria for the obstruction maps}

Let \(\mathcal N_{\mathrm{pp}}=\{q^r\mid q\ \text{is prime and }r\geq1\}\).
Taking all prime-power specializations gives a homomorphism
\begin{equation}\label{eq:prime-power-obstruction-map}
    \Psi_{\mathrm{pp}}
    =\prod_{n\in\mathcal N_{\mathrm{pp}}}\Psi_n
    \colon
    \AlgConcGp
    \longrightarrow
    \prod_{n\in\mathcal N_{\mathrm{pp}}}\WH^1(\cat{C}_n).
\end{equation}

Using Seifert matrices as representatives, the kernel is
\[
    \ker\Psi_{\mathrm{pp}}
    =
    \left\{
        [V]\in\AlgConcGp\
        \middle|\
        \begin{gathered}
            [\mathcal L_n(V)]=0\text{ in }\WH^1(\cat{C}_n)\\
            \text{for every }n\in\mathcal N_{\mathrm{pp}}
        \end{gathered}
    \right\}.
\]
Thus \([V]\) belongs to the kernel precisely when \(\mathcal L_n(V)\) is Witt-trivial in~\(\WH^1(\cat C_n)\) for every prime power~\(n\); by Lemma~\ref{lemma:witt-trivial-implies-metabolic} (applied on each primary part), this is equivalent to \(\mathcal L_n(V)\) itself being metabolic for every prime power~\(n\).

This condition admits a local formulation.
The order of the covering module computed from~\(V\) is
\begin{equation}\label{eq:specialization-module-order}
    N_n(V):=|M_n(V)|
    =\left|\operatorname{Res}\bigl(\rho_n(t),\Delta_V(t)\bigr)\right|,
\end{equation}
see~\cite[Theorem~3.1]{livingstonSeifertFormsConcordance2002}.
The absolute value is unchanged by multiplication of \(\Delta_V(t)\) by a unit \(\pm t^k\).
Only primes~\(p\) dividing~\(N_n(V)\) can contribute nonzero local Witt classes.
For \(n=q^r\), the prime~\(q\) is absent by Lemma~\ref{lemma:prime-power-cover-rational-homology-sphere}, and all remaining components are separable.

For \(n=q^r\), a prime \(p\neq q\), and a symmetric regular \(p\)-cyclotomic coset~\(u=-u\) modulo~\(n\), put \(\mathcal O_u=\Lambda_u(p,n)\).
Let \(\theta_u\) be the image of~\(t\) in this unramified discrete valuation ring, and normalize its valuation by \(v_u(p)=1\).
Write \(M_n(V)_{p,u}\) for the summand of~\(M_n(V)\) supported on this block, and define
\begin{equation}\label{eq:prime-power-local-length}
    \ell_{n,p,u}(V)
    :=\operatorname{length}_{\mathcal O_u}M_n(V)_{p,u}
    =v_u\bigl(\Delta_V(\theta_u)\bigr).
\end{equation}
Thus a simple module over the residue field of~\(\mathcal O_u\) has length~\(1\), irrespective of its dimension over~\(\F_p\).

\begin{proposition}[Local criterion for the kernel]
    \label{prop:prime-power-kernel-local-criterion}
Let \(V\) be an integral Seifert matrix.
Then \([V]\in\ker\Psi_{\mathrm{pp}}\) if and only if both of the following conditions hold:
    \begin{enumerate}
        \item \(\ell_{n,p,u}(V)\) is even for every prime power
\(n=q^r\), every prime \(p\neq q\), and every symmetric regular \(p\)-cyclotomic coset~\(u\) modulo~\(n\);
        \item the ordinary double-cover linking form
\((D_V,\lambda_V)\) from Example~\ref{ex:seifert-double-cover-data} is metabolic.
    \end{enumerate}
For a fixed odd prime power~\(n\), vanishing of~\(\Psi_n([V])\) is equivalent to the first condition at that~\(n\).
For \(n=2^r\), it is equivalent to the first condition at~\(n\) together with the second condition.
\end{proposition}
\begin{proof}
Projecting the presentation in Equation~\eqref{eq:seifert-cover-module} to~\(\mathcal O_u\) gives the matrix \(A_V(\theta_u)\).
Its cokernel is finite, so its determinant is nonzero.
Smith normal form over~\(\mathcal O_u\) proves the length formula in Equation~\eqref{eq:prime-power-local-length}.

On a symmetric regular block, Corollary~\ref{cor:witt-group-decomposition} identifies the Witt class with the composition length modulo~\(2\); see also Proposition~\ref{prop:tate-cohomology-Grothendieck-Cm}.
Two-element duality orbits contribute only hyperbolic forms.
The positive singular blocks vanish by Lemma~\ref{lemma:knot-positive-singular-part}, so this proves the criterion for odd prime powers.

If \(n=2^r\), the remaining singular part~\(S\) occurs at odd primes and has \(t=-1\).
By Lemma~\ref{lemma:double-cover-reduction} (with \(d=n/2\)), \(\pi\colon S\xrightarrow{\cong} M_2(K)\cong D_V\) satisfies \(\lambda_V(\pi x,\pi y)=d\,\ell_{\Sigma_n(K)}(x,y)\) for \(x,y\in S\), since \(\operatorname{tr}\pi=\sum_{j=0}^{d-1}t^{2j}\) acts as multiplication by~\(d\) on~\(S\).
Because \(D_V\) has odd order (as \(\det(V+V^{\mathsf T})=\Delta_V(-1)\equiv\Delta_V(1)=\pm1\pmod2\)), \(d\) is a unit modulo the exponent of~\(D_V\), so \(\mathcal L_n(V)|_S\) and \(\lambda_V\) have the exact same metabolizers and Witt triviality.
Combining this with the regular criterion proves the assertion for powers of two and hence for the product~\(\Psi_{\mathrm{pp}}\).
\end{proof}

Observe that the product \(\prod_{n \in \mathcal{N}_{\mathrm{pp}}} \WH^{1}(\cat{C}_{n})\) is annihilated by~\(4\), hence
\[4 \AlgConcGp \subset \ker \Psi_{\mathrm{pp}}.\]
For doubles of algebraic concordance classes, the kernel criterion depends only on the determinant of a representative.

\begin{proposition}[Doubles and the knot determinant]
    \label{prop:prime-power-kernel-doubles}
Let \(x=[V]\in\AlgConcGp\), and put
    \[
        d(V)=\bigl|\det(V+V^{\mathsf T})\bigr|
        =|\Delta_V(-1)|.
    \]
The following conditions are equivalent:
    \begin{enumerate}
        \item \(\Psi_{\mathrm{pp}}(2x)=0\).
        \item \(\Psi_2(2x)=0\).
        \item For every prime \(p\equiv3\pmod4\), the valuation
\(v_p(d(V))\) is even.
    \end{enumerate}
\end{proposition}
\begin{proof}
By Corollary~\ref{cor:witt-group-decomposition}, every regular Witt summand is killed by~\(2\).
The positive singular blocks vanish by Lemma~\ref{lemma:knot-positive-singular-part}.
Thus \(\Psi_n(2x)=0\) for every odd prime power~\(n\).

Suppose that \(n=2^r\).
The \(2\)-primary component is zero by Lemma~\ref{lemma:prime-power-cover-rational-homology-sphere}, so only odd primes~\(p\) occur.
On the negative singular block, separability implies that \(t=-1\), while \(t+1\) is invertible on every regular block.
Lemma~\ref{lemma:double-cover-reduction} therefore identifies the underlying negative singular module with the \(p\)-primary part of~\(M_2(V)\).
Its composition length is \(v_p(d(V))\).

Sublagrangian reduction changes this length by an even integer.
Hence the corresponding class in~\(\WH^1(\F_p)\) has dimension congruent to \(v_p(d(V))\) modulo~\(2\).
For \(p\equiv1\pmod4\), this Witt group is killed by~\(2\).
For \(p\equiv3\pmod4\), it is cyclic of order~\(4\), generated by a one-dimensional form, so the double of a class vanishes exactly when its dimension is even.
Consequently, for every \(r\geq1\), \(\Psi_{2^r}(2x)=0\) is equivalent to condition~(3).
Together with the odd prime-power case, this proves the equivalence of conditions (1)--(3).
\end{proof}

In particular, if \(x\) has order~\(4\), this criterion determines whether its nonzero double~\(2x\) lies in~\(\ker\Psi_{\mathrm{pp}}\).
No assumption on the order of~\(x\) is needed for the proposition.

\subsubsection{Cyclotomic classes in the kernel}
\label{sec:cyclotomic-prime-power-kernel}

Livingston's criterion for the vanishing of branched-cover homology provides a family of classes in~\(\ker\Psi_{\mathrm{pp}}\) on which all the prime-power equivariant linking forms are zero, even before passage to Witt groups.
Let
\[
    \mathcal S=\{m\geq1\mid m\text{ has at least three distinct prime divisors}\},
\]
and write \(\Phi_m(t)\) for the \(m\)-th cyclotomic polynomial.
Throughout this subsubsection, \(\Delta_K(t)\) denotes the polynomial representative of the Alexander polynomial with nonzero constant term and~\(\Delta_K(1)=1\).
This fixes the ambiguity of multiplication by~\(\pm t^k\) in the polynomial identities below.

\begin{theorem}[Livingston]\label{thm:livingston-prime-power-homology-spheres}
For a knot~\(K\), the following conditions are equivalent:
    \begin{enumerate}
        \item \(\Sigma_n(K)\) is an integral homology sphere for every
\(n\in\mathcal N_{\mathrm{pp}}\).
        \item There are nonnegative integers \(a_m\), only finitely many
of which are nonzero, such that
        \[
            \Delta_K(t)=\prod_{m\in\mathcal S}\Phi_m(t)^{a_m}.
        \]
    \end{enumerate}
If these conditions hold, then \(\mathcal L_n(K)\) is the form on the zero module for every \(n\in\mathcal N_{\mathrm{pp}}\), and hence \([K]\in\ker\Psi_{\mathrm{pp}}\).
\end{theorem}
\begin{proof}
The equivalence is \cite[Theorem~1.2]{livingstonSeifertFormsConcordance2002}.
The final assertion follows from \(H_1(\Sigma_n(K);\Z)=0\).
\end{proof}

The next proposition uses Theorem~\ref{thm:livingston-prime-power-homology-spheres} to construct an infinite family of primitive classes generating a free direct summand of both~\(\AlgConcGp\) and~\(\ker\Psi_{\mathrm{pp}}\).

\begin{proposition}[Primitive cyclotomic classes]\label{prop:prime-power-kernel-free-summand}
For each \(m\in\mathcal S\), there is a knot~\(K_m\) with \(\Delta_{K_m}(t)=\Phi_m(t)\) such that the homomorphism
    \[
        s\colon\bigoplus_{m\in\mathcal S}\Z\longrightarrow\AlgConcGp,
        \qquad e_m\longmapsto[K_m],
    \]
is a split injection with image contained in~\(\ker\Psi_{\mathrm{pp}}\).
In particular, its image~\(H\) is an infinite-rank free direct summand of~\(\AlgConcGp\), and each \([K_m]\) is primitive in~\(\AlgConcGp\).
Every element of~\(H\) has a knot representative all of whose prime-power cyclic branched covers are integral homology spheres.
\end{proposition}
\begin{proof}
For \(m\in\mathcal S\), the polynomial \(\Phi_m(t)\) is reciprocal and satisfies \(\Phi_m(1)=1\).
Choose a knot~\(K_m\) realizing this Alexander polynomial, using \cite[Theorem~3]{kondoKnotsUnknottingNumber1979}.
Theorem~\ref{thm:livingston-prime-power-homology-spheres} gives \([K_m]\in\ker\Psi_{\mathrm{pp}}\).

A retraction can be constructed with the aid of Levine--Tristram signature jumps.
For a Seifert matrix~\(V\), write
    \[
        \sigma_V(\omega)
        =\sign\bigl((1-\omega)V+(1-\bar\omega)V^{\mathsf T}\bigr),
        \qquad \omega\in S^1\setminus\{1\}.
    \]
For \(m\in\mathcal S\), put \(\theta_m=2\pi/m\), and define
    \begin{equation}\label{eq:cyclotomic-half-signature-jump}
        j_m([V])
        =\frac12\left(
        \lim_{\epsilon\downarrow0}\sigma_V(e^{i(\theta_m+\epsilon)})
        -\lim_{\epsilon\downarrow0}\sigma_V(e^{i(\theta_m-\epsilon)})
        \right).
    \end{equation}
These limits are taken away from Alexander roots, where the Hermitian matrices are nonsingular and have even size.
Their signatures are therefore even, so \(j_m\) is integer-valued.
Congruence preserves signatures, and orthogonal sums add them.
A metabolic Seifert matrix gives signature zero away from its Alexander roots, since its complexified metabolizer is a half-dimensional isotropic subspace.
Thus \(j_m\) is a well-defined homomorphism \(\AlgConcGp\to\Z\).

The signature is locally constant away from Alexander roots, and its jump at a simple root on the unit circle is \(\pm2\); see \cite[Theorem~2.2]{livingstonAlgebraicConcordanceOrder2010}.
More explicitly, for a \(2h\times2h\) Seifert matrix~\(V\),
    \[
        \det\bigl((1-\omega)V+(1-\bar\omega)V^{\mathsf T}\bigr)
        =(\bar\omega-1)^{2h}\Delta_V(\omega).
    \]
Since \(\omega\neq1\), a simple Alexander root gives a simple zero of this real-valued determinant as a function of~\(\omega\).
Exactly one eigenvalue therefore vanishes and crosses zero, giving a jump of magnitude~\(2\).
Since distinct cyclotomic polynomials have disjoint root sets and their roots are simple, we have
    \[
        j_m([K_k])=0\quad(m\neq k),
        \qquad j_m([K_m])=\pm1.
    \]
Replacing \(K_m\), if necessary, by its concordance inverse changes the sign of its signatures and preserves its Alexander polynomial.
We may therefore assume that \(j_m([K_m])=1\) for every~\(m\).

Every Alexander polynomial has finitely many roots.
Consequently,
    \begin{equation}\label{eq:cyclotomic-signature-retraction}
        J\colon\AlgConcGp\longrightarrow\bigoplus_{m\in\mathcal S}\Z,
        \qquad x\longmapsto(j_m(x))_{m\in\mathcal S},
    \end{equation}
is well-defined and satisfies \(J\circ s=\id\).
Hence
    \[
        \AlgConcGp=H\oplus\ker J,
        \qquad
        \ker\Psi_{\mathrm{pp}}
        =H\oplus(\ker\Psi_{\mathrm{pp}}\cap\ker J).
    \]
The set~\(\mathcal S\) is infinite, for example because it contains \(6p\) for every prime~\(p>3\).
This proves the infinite-rank assertion.
If \([K_m]=d x\) for an integer \(d>1\), applying \(j_m\) would give \(1=d j_m(x)\), a contradiction; thus each \([K_m]\) is primitive.

Finally, represent a finite sum \(\sum_m c_m[K_m]\) by a connected sum~\(L\) of the \(K_m\) and their concordance inverses.
Its Alexander polynomial is
    \[
        \Delta_L(t)=\prod_{m\in\mathcal S}\Phi_m(t)^{|c_m|}.
    \]
Theorem~\ref{thm:livingston-prime-power-homology-spheres} applies again.
\end{proof}

\begin{remark}[Levine's polynomial-parity invariants]\label{rem:levine-polynomial-parity}
In Levine's classification of~\(\AlgConcGp\)~\cite[\S18(a), \S19, and Theorem~21]{levine1969invariants}, each reciprocal irreducible polynomial \(\delta\in\Q[t]\) yields a well-defined parity homomorphism \(\varepsilon_\delta([K])=v_\delta(\Delta_K)\bmod2\).
For the knots \(K_m\) (\(m\in\mathcal S\)) in Proposition~\ref{prop:prime-power-kernel-free-summand}, one has \(\varepsilon_{\Phi_k}([K_m])=\delta_{k,m}\bmod 2\), so the combined parity map \(\varepsilon_{\mathcal S}\colon\AlgConcGp\to\bigoplus_{m\in\mathcal S}\Z/2\Z\) maps \(\ker\Psi_{\mathrm{pp}}\) surjectively onto its target.
In particular, \(\Psi_{\mathrm{pp}}\) does not detect all of Levine's classical polynomial-parity invariants.
\end{remark}

\begin{remark}[Scope of the obstructions]
    \label{rem:livingston-kernel-scope}
    \label{rem:topological-invariants-scope}
For prime-power knot covers, the local criteria identify zero ordinary Witt class with an invariant metabolizer.
Isometry implies equality in~\(\WH^1(\cat C_n)\), but a hyperbolic form on a nonzero module already shows that the converse fails.

These algebraic conditions do not characterize geometric sliceness.
Each~\(K_m\) has nonzero algebraic concordance class despite all its prime-power linking forms being zero, so it is not slice.
Conversely, Livingston's homology-vanishing criterion is stronger than Witt vanishing: for a trefoil~\(T\), the slice knot~\(T\mathbin{\#}(-T)\) has~\(\Delta=\Phi_6^2\), outside that criterion.
We do not claim that every kernel class has a representative satisfying Livingston's condition, or that the free summand constructed in Proposition~\ref{prop:prime-power-kernel-free-summand} exhausts~\(\ker\Psi_{\mathrm{pp}}\).
In particular, this free summand does not determine the obstructions on the torsion subgroup.
\end{remark}

\subsection{Computing a fixed prime-power specialization}
\label{sec:fixed-prime-power-computation}

Let~\(V\) be a Seifert matrix for a knot~\(K\), and fix a prime power \(n=q^r\geq2\).
By Equation~\eqref{eq:specialization-module-order}, only primes \(p\mid N_n(V)=|\operatorname{Res}(\rho_n,\Delta_V)|\) occur in~\(M_n(K)\) (and \(q\nmid N_n(V)\)).
For each such~\(p\), factoring~\(\rho_n(t)\) modulo~\(p\) and Hensel-lifting determines the regular factors \(\mathcal O_u=\Lambda_u(p,n)\).
Since \(|M_n(K)|=N_n(V)\), the \(p\)-primary part of~\(M_n(K)\) is annihilated by~\(p^{v_p(N_n(V))}\), so every elementary-divisor exponent on each regular factor~\(\mathcal O_u\) is at most~\(v_p(N_n(V))\).
Consequently, the elementary divisors of~\(A_V(\theta_u)\) computed modulo~\(p^{v_p(N_n(V))+1}\) determine the equivariant isometry class by Theorem~\ref{thm:classification-regular-general}, while two-element duality orbits are always hyperbolic.
For ordinary Witt vanishing on symmetric regular blocks, it suffices to check \(v_u(\Delta_V(\theta_u))\equiv0\pmod2\) (Proposition~\ref{prop:prime-power-kernel-local-criterion}).
When \(n=2^r\), the remaining odd-primary singular form on \(D_V=\coker(V+V^{\mathsf T})\) is~\(d^{-1}\lambda_V\) with \(d=n/2\) (Remark~\ref{rem:double-cover-norm-pairing}), and its metabolicity reduces to finite-field Witt tests on \(\lambda_V\) (Corollary~\ref{cor:odd-prime-witt-groups}).
The table below summarizes the data required for each question; membership in~\(\ker\Psi_{\mathrm{pp}}\) requires vanishing at every prime-power degree.

\begin{center}
\small \renewcommand{\arraystretch}{1.3}
    \begin{tabular}{@{}p{0.23\linewidth}p{0.39\linewidth}p{0.30\linewidth}@{}}
        \hline
        Question & Regular part & Singular part, if~\(n=2^r\)\\
        \hline
        Equivariant isometry class
        & All elementary divisors, including two-element coset orbits
        & The form~\(d^{-1}\lambda_V\)\\[0.5em]
        Ordinary Witt vanishing
        & \(v_u(\Delta_V(\theta_u))\equiv0\pmod2\)
        & \(\lambda_V\) is metabolic\\
        \hline
    \end{tabular}
\end{center}


%% file: content/appendix.tex
\section{Representation type of the nonseparable blocks}
\label{app:non-separable-blocks}

This appendix proves Propositions~\ref{prop:wild-representation-type}
and~\ref{prop:dedekind-like-squarefree-blocks}. We first establish the
ring-theoretic properties common to both arguments.

\subsection{Structure of the block rings}
\label{app:block-ring-structure}

Write \(m=p^r g\), where \(p\nmid g\) and \(r\geq1\), and fix
\(u\in\mathcal C(g,p)\). Put
\[
    \mathcal O_u\coloneq\Lambda_u(p,g),\qquad
    K_u\coloneq\operatorname{Frac}(\mathcal O_u),\qquad
    k_u\coloneq\mathcal O_u/p\mathcal O_u.
\]
By Corollary~\ref{cor:separable-case-dvr}, \(\mathcal O_u\) is the ring
of integers in an unramified extension \(K_u/\QQQ{p}\). The
decomposition \(C_m\cong C_g\times C_{p^r}\) identifies the block
indexed by~\(u\) with
\begin{equation}\label{eq:appendix-block-ring}
    R_u\coloneq\Lambda_u(p,m)
    \cong\mathcal O_u[C_{p^r}]
    \cong\mathcal O_u[x]/(x^{p^r}-1).
\end{equation}

The ring \(R_u\) is free over~\(\mathcal O_u\), with basis \(1,x,\ldots,x^{p^r-1}\).
In particular, it is finite over the Noetherian ring~\(\mathcal O_u\), hence Noetherian and integral over~\(\mathcal O_u\)~\cite[Propositions~2.4 and~5.1]{atiyahMacdonaldIntroductionCommutativeAlgebra1969}.

Reduction modulo~\(p\) gives
\[
    R_u/pR_u
    \cong k_u[x]/(x^{p^r}-1)
    =k_u[x]/\bigl((x-1)^{p^r}\bigr),
\]
which is local. Since \(\mathcal O_u\subseteq R_u\) is integral, every
maximal ideal of~\(R_u\) contracts to the maximal ideal~\((p)\) of
\(\mathcal O_u\), by
\cite[Corollary~5.8]{atiyahMacdonaldIntroductionCommutativeAlgebra1969}.
Consequently, \(R_u\) is local with maximal ideal
\(\mathfrak m_u=(p,x-1)\).
It is complete and separated for the \(p\)-adic topology because it
is finite free over the complete DVR~\(\mathcal O_u\).
Moreover, \(pR_u\subseteq\mathfrak m_u\), and
\(\mathfrak m_u/pR_u\) is nilpotent, so
\(\mathfrak m_u^e\subseteq pR_u\) for some~\(e\).
The \(p\)-adic and \(\mathfrak m_u\)-adic topologies therefore agree,
and \(R_u\) is a complete local ring.

Since \(\mathcal O_u\subseteq R_u\) is an integral extension, it preserves Krull dimension~\cite[Corollary~5.9 and Theorems~5.10--5.11]{atiyahMacdonaldIntroductionCommutativeAlgebra1969}, so
\[
    \dim R_u=\dim\mathcal O_u=1.
\]

Since \(R_u\) is free over~\(\mathcal O_u\), it embeds into the ring
obtained by inverting~\(p\):
\begin{equation}\label{eq:appendix-block-fields}
    \begin{aligned}
        A_u\coloneq R_u[1/p]
        &\cong K_u\otimes_{\mathcal O_u}R_u\\
        &\cong K_u[x]/(x^{p^r}-1)
        \cong\prod_{j=0}^{r}K_u[x]/\bigl(\Phi_{p^j}(x)\bigr).
    \end{aligned}
\end{equation}
Here \(\Phi_{p^0}(x)=x-1\). For \(j\geq1\), the polynomial
\(\Phi_{p^j}(1+y)\) is Eisenstein at~\(p\). Since \(K_u/\QQQ{p}\) is
unramified, \(p\) remains a uniformizer of~\(\mathcal O_u\), so the
same polynomial is Eisenstein over~\(\mathcal O_u\). Hence
\(\Phi_{p^j}\) is irreducible over~\(K_u\), and adjoining a primitive
\(p^j\)-th root of unity gives an extension of degree \(\varphi(p^j)\)
that is totally ramified for \(\varphi(p^j)>1\) (and the trivial degree-\(1\)
extension \(K_u/K_u\) when \(p=2, j=1\)). In all cases, its ring of
integers is \(\mathcal O_u[\zeta_{p^j}]\), with uniformizer
\(\zeta_{p^j}-1\) (which equals \(-2\) when \(p=2, j=1\)) and residue
field~\(k_u\); see \cite[Chapter~I, \S~6 and Chapter~IV, \S~4]{serreLocalFields1979}.

Thus \(A_u\) is a product of exactly \(r+1\) fields.
In particular, it is reduced, and its subring~\(R_u\) is reduced as well.
The kernels \(\mathfrak p_0,\ldots,\mathfrak p_r\) of the coordinate projections from~\(R_u\) to these fields are prime ideals.
After inverting~\(p\), they become the distinct minimal primes of~\(A_u\), so they are pairwise incomparable.
Since \(\prod_{j=0}^{r}\mathfrak p_j\subseteq\bigcap_{j=0}^{r}\mathfrak p_j=0\), every minimal prime of~\(R_u\) contains some~\(\mathfrak p_j\), and by minimality and incomparability the ideals \(\mathfrak p_0,\ldots,\mathfrak p_r\) are precisely the minimal primes of~\(R_u\).
Therefore \(R_u\) has exactly \(r+1\) minimal primes.

The ring \(A_u\) is also the total ring of fractions of~\(R_u\): since \(p\) is a non-zero-divisor in~\(R_u\), we have \(A_u=R_u[1/p]\subseteq Q(R_u)\), and conversely every non-zero-divisor of~\(R_u\) has nonzero image in each field factor and is therefore invertible in~\(A_u\).
The normalization of~\(R_u\), namely its integral closure in this
ring, is
\begin{equation}\label{eq:appendix-block-normalization}
    \widetilde R_u
    =\mathcal O_u\times\prod_{j=1}^{r}\mathcal O_u[\zeta_{p^j}].
\end{equation}
To justify the formula, note that an element of~\(A_u\) is integral
over~\(R_u\) if and only if it is integral over~\(\mathcal O_u\).
One implication follows from transitivity of integral dependence,
since \(R_u\) is integral over~\(\mathcal O_u\); the other follows from
the inclusion \(\mathcal O_u\subseteq R_u\).
In a finite product, integrality can be checked coordinatewise.
The integral closures in the field factors are exactly the rings of
integers identified above. This also illustrates the general
decomposition of normalization over the minimal primes of a reduced
Noetherian ring; see~\cite[Tag~035P]{stacks-project}.

\subsection{The wild case}
\label{app:wild-blocks}

\begin{proof}[Proof of Proposition~\ref{prop:wild-representation-type}]
    Suppose that \(r\geq2\). By Subsection~\ref{app:block-ring-structure},
    \(R_u\) is a complete reduced local ring of dimension~\(1\), with
    \(r+1\geq3\) minimal primes.

    The main wildness theorem of Klingler and Levy states that a
    complete local ring which is not finite-length wild must be either
    a Klein ring or a homomorphic image of a strictly split or unsplit
    Dedekind-like ring~\cite[Theorem~2.10]{klinglerLevyLocalWildness2001}.
    A Klein ring has a nonzero maximal ideal whose cube is zero
    \cite[Definition~2.8]{klinglerLevyLocalWildness2001}, so it is not
    reduced. Thus \(R_u\) is not a Klein ring.

    A Dedekind-like ring is one-dimensional and its normalization
    has at most two domain factors; in particular, it has at most
    two minimal primes~\cite[Definition~2.5]{klinglerLevyLocalWildness2001}.
    If a Dedekind-like ring~\(S\) admitted a surjection \(f\colon S\twoheadrightarrow R_u\), the preimages \(f^{-1}(\mathfrak p)\) of the \(r+1\geq3\) minimal primes \(\mathfrak p\subsetneq\mathfrak m_u\) of~\(R_u\) would be distinct non-maximal—and hence minimal—primes of the one-dimensional ring~\(S\), contradicting that \(S\) has at most two minimal primes.
    The theorem therefore implies that \(R_u\) is finite-length wild.

    The finite-length \(R_u\)-modules are exactly the objects of
    \(\cat C_{m,p,u}\). Indeed, each composition factor is the finite
    residue field~\(k_u\), so a finite-length module has finite
    underlying abelian \(p\)-group; conversely, a finite underlying
    group admits a composition series. Extension by zero along the
    product decomposition of~\(\Lambda(p,m)\) identifies this block
    with a full subcategory of~\(\cat C_{m,p}\), proving the categorical
    assertion.
\end{proof}

\subsection{The tame case}
\label{app:tame-blocks}

The following technical proposition provides the pullback description used to prove Proposition~\ref{prop:dedekind-like-squarefree-blocks}.

\begin{proposition}\label{prop:tame-blocks-pullback}
    Suppose that \(m=pg\), where \(p\nmid g\), and let \(u\in\mathcal C(g,p)\).
    Put \(\mathcal O_u\coloneq\Lambda_u(p,g)\), \(K_u\coloneq\operatorname{Frac}(\mathcal O_u)\), and \(k_u\coloneq\mathcal O_u/p\mathcal O_u\).
    Let \(\zeta_p\) be a primitive \(p\)-th root of unity in an algebraic closure of~\(K_u\), and put \(\mathcal O'_u\coloneq\mathcal O_u[\zeta_p]\).
    Then \(\Lambda_u(p,m)\) is a complete strictly split Dedekind-like ring with normalization
    \[
        \Gamma_u=\mathcal O_u\times\mathcal O'_u
    \]
    and pullback description
    \begin{equation}\label{eq:dedekind-like-block-pullback}
        \Lambda_u(p,m)
        \cong \mathcal O_u\times_{k_u}\mathcal O'_u,
    \end{equation}
    where both maps to~\(k_u\) are the residue maps.
\end{proposition}

\begin{proof}[Proof of Propositions~\ref{prop:dedekind-like-squarefree-blocks} and~\ref{prop:tame-blocks-pullback}]
    Now \(r=1\), and Equation~\eqref{eq:appendix-block-ring} gives
    \(R_u\cong\mathcal O_u[x]/(x^p-1)\).
    Put \(\mathcal O'_u=\mathcal O_u[\zeta_p]\) and
    \(\varpi=\zeta_p-1\). By Subsection~\ref{app:block-ring-structure},
    \(\mathcal O'_u\) is a DVR with uniformizer~\(\varpi\) and residue
    field~\(k_u\), and the normalization of~\(R_u\) is
    \(\Gamma_u=\mathcal O_u\times\mathcal O'_u\).
    When \(p=2\), these assertions read
    \(\mathcal O'_u=\mathcal O_u\) and \(\varpi=-2\).

    Evaluation at the two roots defines an injective homomorphism
    \[
        R_u\longrightarrow\mathcal O_u\times\mathcal O'_u,
        \qquad h(x)\longmapsto\bigl(h(1),h(\zeta_p)\bigr).
    \]
    After tensoring with~\(K_u\), it becomes the Chinese-remainder
    isomorphism
    \[
        K_u[x]/(x^p-1)\cong K_u\times K_u(\zeta_p),
    \]
    and injectivity follows because \(R_u\) is free over~\(\mathcal O_u\).
    Since \(\zeta_p\equiv1\pmod\varpi\), the image is contained in
    \(\mathcal O_u\times_{k_u}\mathcal O'_u\).
    Conversely, suppose that \(a\in\mathcal O_u\) and
    \(b\in\mathcal O'_u\) have the same residue. Then
    \[
        b-a=(\zeta_p-1)c
    \]
    for some \(c\in\mathcal O'_u\). Write \(c=q(\zeta_p)\) with
    \(q\in\mathcal O_u[x]\). The polynomial \(h(x)=a+(x-1)q(x)\)
    maps to~\((a,b)\), proving
    Equation~\eqref{eq:dedekind-like-block-pullback}.

    In this pullback description, \(\operatorname{rad}(\Gamma_u)=p\mathcal O_u\times\varpi\mathcal O'_u=\mathfrak m_u\), so the pullback criterion of~\cite[Lemma~2.15]{klinglerLevyLocalWildness2001} identifies \(R_u\) as strictly split Dedekind-like.
    Completeness was proved in Subsection~\ref{app:block-ring-structure}.
    Finally,~\cite[Theorem~3.5]{klinglerLevyLocalTameness2001} classifies the indecomposable finitely generated \(R_u\)-modules, and Krull--Schmidt~\cite[Lemma~1.3]{klinglerLevyLocalTameness2001} yields the classification of all finitely generated \(R_u\)-modules.
\end{proof}

\section{Matrix proofs for Seifert-matrix specializations}
\label{app:seifert-matrix-proofs}

This appendix supplies the matrix proofs of Proposition~\ref{prop:seifert-matrix-determines-linking} and Lemma~\ref{lemma:seifert-specialization-metabolizers}.

\begin{proof}[Proof of Proposition~\ref{prop:seifert-matrix-determines-linking}]
We use the unreduced presentation of \cite[pp.~492--494]{trotterHomologyGroupSystems1962}.
Put \(D=V^{\mathsf T}-V\) (which is unimodular) and \(N=2hn\), and let \(P_n\) be the \(n\times n\) cyclic permutation matrix with ones immediately below the diagonal and in the upper-right corner.
With sheet blocks numbered by \(j\in\Z/n\Z\) so that \(t\) sends block \(j\) to \(j-1\), set
    \[
        A_n=P_n\otimes V^{\mathsf T}-I_n\otimes V,
        \qquad
        B_n=I_n\otimes VD^{-1}.
    \]
Using row vectors, \(M=\Z^{N}/\Z^{N}A_n\) is isomorphic to~\(M_n(K)\), and Trotter defines the pairing
    \[
        \ell^{\mathrm{Tr}}_{V,n}([\xi],[\eta])
        =\xi A_n^{-1}B_n\eta^{\mathsf T}\pmod\Z,
    \]
identifying it with the branched-cover linking form up to the fundamental-class sign.
Because Trotter's sheet-gluing and Alexander-duality sign convention is uniform across all covering degrees~\(n\geq2\) (and our Bockstein convention for \(\ell_{\Sigma_n(K)}\) is likewise independent of~\(n\)), the sign relating \(\ell_{V,n}\) and \(\ell^{\mathrm{Tr}}_{V,n}\) is independent of~\(n\) and is determined by the degree-two check: putting \(S=V+V^{\mathsf T}\) and letting~\(C\) be the upper-left block of \(A_2^{-1}B_2\), we have \(4C=S^{-1}+D^{-1}SD^{-1}-2D^{-1}\equiv S^{-1}\pmod{M_{2h}(\Z)}\), so under \([x]\mapsto[(2x^{\mathsf T},0)]\) the form \(\ell_{V,2}\) is represented by~\(-S^{-1}\), giving \(\ell_{V,n}=-\ell^{\mathrm{Tr}}_{V,n}\) for all~\(n\geq2\).
Finally, with \(\mathsf P=P_n\otimes I_{2h}\) representing \(t[\xi]=[\xi\mathsf P]\), the identities \(\mathsf P A_n=A_n\mathsf P\) and \(\mathsf P B_n\mathsf P^{\mathsf T}=B_n\) show that the deck action descends to~\(M\) and preserves the pairing.
Thus the module, deck action, and linking form depend only on~\(V\) and~\(n\).
\end{proof}

\begin{proof}[Proof of Lemma~\ref{lemma:seifert-specialization-metabolizers}]
Use the matrices~\(A_n,B_n\) and the row-vector convention from the proof of Proposition~\ref{prop:seifert-matrix-determines-linking}.
After a permutation of coordinates, a direct sum of Seifert matrices gives direct sums of the presentation matrices, pairing matrices, and deck actions.
Replacing~\(V\) by~\(-V\) negates~\(A_n\) and leaves~\(B_n\) unchanged.
Hence
    \[
        \mathcal L_n(V\oplus W)\cong
        \mathcal L_n(V)\perp\mathcal L_n(W),
        \qquad
        \mathcal L_n(-V)\cong-\mathcal L_n(V).
    \]

Suppose that~\(V\) is metabolic.
Choose a basis adapted to a metabolizer and write
    \[
        V=\begin{pmatrix}0&E\\F&G\end{pmatrix},
        \qquad J=F^{\mathsf T}-E.
    \]
Since \(D=V^{\mathsf T}-V\) is unimodular, so is~\(J\).
Block multiplication gives
    \[
        VD^{-1}=
        \begin{pmatrix}
            EJ^{-1}&0\\
            *&-FJ^{-\mathsf T}
        \end{pmatrix}.
    \]
Put \(m=hn\).
Grouping together the first \(h\) coordinates of every sheet, followed by the remaining coordinates, gives
    \[
        A_n=\begin{pmatrix}0&X\\Y&Z\end{pmatrix},
        \qquad
        \begin{aligned}
            X&=P_n\otimes F^{\mathsf T}-I_n\otimes E,\\
            Y&=P_n\otimes E^{\mathsf T}-I_n\otimes F,\\
            Z&=P_n\otimes G^{\mathsf T}-I_n\otimes G.
        \end{aligned}
    \]
Here \(X,Y,Z\) are \(m\times m\) matrices, and \(Y=-(P_n\otimes I_h)X^{\mathsf T}\).
In these coordinates, \(B_n\) is block lower triangular and the deck action preserves both coordinate summands.
Since~\(A_n\) is nonsingular, so are~\(X\) and~\(Y\), and
    \[
        A_n^{-1}=
        \begin{pmatrix}
            -Y^{-1}ZX^{-1}&Y^{-1}\\
            X^{-1}&0
        \end{pmatrix}.
    \]
Thus the lower-right block of~\(A_n^{-1}B_n\) is zero.

Let~\(L\) be the image of the second coordinate summand \(\{0\}\oplus\Z^m\) in \(M=\Z^{2m}/\Z^{2m}A_n\).
The preceding calculation shows that~\(L\) is isotropic and invariant under the deck action.
A relation \((a,b)A_n=(bY,aX+bZ)\) lies in the second coordinate summand precisely when~\(b=0\).
Consequently,
    \[
        L\cong\Z^m/\Z^mX,
        \qquad
        |M|=|\det X\det Y|=|\det X|^2=|L|^2.
    \]
Nonsingularity of the linking form now gives~\(L=L^\perp\), so \(\mathcal L_n(V)\) is equivariantly metabolic.
\end{proof}
